\documentclass[11pt,reqno]{amsart}
\usepackage[T1]{fontenc}
\usepackage{graphicx, amsmath, amssymb, stmaryrd,  nccmath}
\usepackage{cite}

\usepackage{color}
\definecolor{MyLinkColor}{rgb}{0,0,0.4}

\newcommand{\R}{{\mathbb R}}

\newcommand{\bA}{{\mathbb A}}
\newcommand{\bB}{\mathbb{B}}

\newcommand{\N}{{\mathbb N}}

\newcommand{\cO}{\mathcal{O}}

\newcommand{\kL}{\mathcal{L}}

\newcommand{\sfa}{\mathsf{a}}
\newcommand{\sfB}{\mathsf{B}}
\newcommand{\sfH}{\mathsf{H}}

\newcommand{\wt}{\widetilde}

\newcommand{\re}{\mathop{\rm Re}\nolimits}

\newcommand{\PV}{\mathop{\rm PV}\nolimits}
\newcommand{\ov}{\overline}
\newcommand{\p}{\partial}

\newcommand{\e}{\varepsilon}

\newcommand{\spsq}{s_{p^{\scalebox{0.7}{$\scriptscriptstyle 2$}}}}

\newcommand{\supp}{\mathop{\rm supp}\nolimits}
\newtheorem{thm}{Theorem}[section]
\newtheorem{prop}[thm]{Proposition}
\newtheorem{lemma}[thm]{Lemma}
\newtheorem{cor}[thm]{Corollary}
\theoremstyle{remark} 

\numberwithin{equation}{section} 

\title[Muskat problem in the critical Besov  space  $B^{1+1/p}_{p,1}(\mathbb{R})$]{Well-posedness of the  gravity-driven  Muskat problem  in the critical Besov  space  $B^{1+1/p}_{p,1}(\mathbb{R})$}

  \author[H. Abels]{Helmut Abels}
\address{Fakult\"at f\"ur Mathematik, Universit\"at Regensburg,   93040 Regensburg,  Germany.}
\email{helmut.abels@ur.de}
\email{bogdan.matioc@ur.de}

\author[B.--V. Matioc]{Bogdan--Vasile Matioc}

\author[Ch. Walker]{Christoph Walker}
\address{Leibniz Universit\"at Hannover,
	Institut f\"ur Angewandte Mathematik,
	Welfengarten 1,
	30167 Hannover,
	Germany.}
\email{walker@ifam.uni-hannover.de}

\subjclass[2020]{35R37; 35K55;  35Q35; 46E35; 76S05}
\keywords{Muskat problem; Rayleigh-Taylor condition;  Local well-posedness; Critical Besov space.}

\usepackage[colorlinks=true,linkcolor=MyLinkColor,citecolor=MyLinkColor]{hyperref} 

\begin{document}

\begin{abstract}
	We establish for each $p\in(1,\infty)$ local well-posedness of the gravity-driven Muskat problem
  in the class of classical solutions for general initial data in the scaling-invariant critical Besov space~$B^{1+1/p}_{p,1}(\mathbb{R})$
  satisfying the Rayleigh-Taylor condition.  
	The analysis is based on a reformulation of the mathematical model as a fully nonlinear and nonlocal evolution problem, 
	which is shown to be of parabolic type in the Rayleigh-Taylor stable regime. 
	As a consequence, the solution map generates a smooth semiflow on the corresponding phase space. 
\end{abstract}

\maketitle

\section{Introduction}\label {Sec:1a}

The Muskat problem is a classical model for the motion of  two immiscible and incompressible Newtonian fluids 
in a homogeneous porous medium~\cite{Muskat1934}.
In this paper we consider the two-dimensional setting in which the two fluids, with possibly different constant densities and viscosities, 
occupy the entire space $\R^2$.
The  fluid phases are separated at each time instant $t\geq 0$ by a sharp interface~$\{y=f(t,x)\}$, which is the graph of an unknown function  $f$.  
In the bulk, the fluid motion is governed by Darcy's law \cite{Darcy1856}, gravity is the sole driving force,  
and surface tension effects are neglected.  
Using potential-theoretic methods, the velocity and the pressure in each fluid phase can be represented  by explicit integrals over the  interface. We refer to  \cite{MBV18, CCG11, MP26} for a detailed account. 
In fact, upon a suitable  rescaling of  time,  these representations lead to the equivalent  evolution problem
\begin{subequations}\label{P}
	\begin{equation}\label{Pe}
		\left.
		\arraycolsep=1.4pt
		\begin{array}{rlll}
			\cfrac{{\rm d} f}{{\rm d}t}&=& -\bB(f)[\beta],\\[2ex]
			\displaystyle  f' &=& (1+\sfa \bA(f))[\beta],
		\end{array}
		\right\}\qquad t\geq 0,
	\end{equation}
	with initial condition 
	\begin{equation}\label{Pc}
		f(0)=f_0.
	\end{equation}
\end{subequations}
In \eqref{Pe}, the constant $\sfa\in(-1,1)$ is determined by the  (possibly different) viscosity constants of the fluids,~$(\cdot)'$ denotes differentiation with respect to the spatial variable~$x$, and~$\bA(f)$ and~$\bB(f)$ are the singular  integral operators defined by
\begin{align}
\bA(f)[\beta](x)
	&:=\frac{1}{\pi}\PV\int_\R\frac{ y f'(x)-(f(x)-f(x-y)) }{ y^2+(f(x)-f(x-y))^2 }\beta(x-y)\, {\rm d}y,\label{OpA}\\
\bB(f)[\beta](x)
	&:=\frac{1}{\pi}\PV\int_\R\frac{y+ f'(x)(f(x)-f(x-y))}{ y^2+(f(x)-f(x-y))^2 }\beta(x-y)\, {\rm d}y\label{OpB}
\end{align}
for $x\in\R$.
Here, $\PV$ denotes the principal value. 
Moreover, $\bA(f)$  is the $L_2$-adjoint of the  double-layer potential for the Laplacian associated with the graph of~$f$.
We emphasize that the density function $\beta$ in~\eqref{Pe} is not an independent unknown as it can be identified in terms of $f$ by inverting the linear operator~$1+\sfa \bA(f)$ in~\eqref{Pe}$_2$, see Section~\ref{Sec:3}.

A scaling-invariance argument identifies several critical spaces
 for problem~\eqref{Pe} including~$W^1_\infty(\R)$, ${\rm C}^1(\R)$, $H^{3/2}(\R)$, 
 the Wiener algebra $\mathcal{F}^{1,1}(\R)$, and the Besov spaces $B^{1+1/p}_{p,q}(\R)$ with $p,q\in[1,\infty]$, 
 as well as their  homogeneous counterparts, see, e.g.,~\cite{HuN22}.

Analytic studies of the gravity-driven Muskat problem in critical spaces were first carried out  in the simpler case of fluids with equal viscosities, for which~$\sfa=0$ and the equation~\eqref{Pe}$_2$ reduces to $\beta=f'$.
In this setting, several existence results have been established under various assumptions on the initial interface.
The authors of \cite{CCGS13,CCGRS16} established the existence of global weak solutions for
initial data in $W^1_\infty(\R^n)$ with sufficiently small gradient in dimension~$n\in\{1,2\}$. 
The smallness condition was removed in \cite{DLL17} in the one-dimensional setting, 
where monotone initial data are considered instead.
Moreover, the authors of~\cite{CCGRS16} proved global existence and uniqueness of strong solutions for initial data 
in~$\dot{\mathcal{F}}^{1,1}(\R^n)\cap L_2(\R^n)$, $n\in\{1,2\}$, assuming that the~$\dot{\mathcal{F}}^{1,1}$-seminorm of the data is sufficiently small.
Subsequent works established local existence and uniqueness in several critical settings: \cite{AN2021} considered initial data in $\dot W^1_\infty(\R)\cap H^{3/2}(\R)$, \cite{CNX22} treated data in $L_2(\R^n)\cap\dot{\rm C}^1(\R^n)$ for $n\geq1$, and \cite{AN23}
 considered initial data in~$H^{3/2}(\R)$.
The solutions obtained in~\cite{AN2021,AN23} exist globally in time if the corresponding homogeneous seminorms are sufficiently small.
Using modulus of continuity techniques, \cite{CCHQ26} recently proved local existence and uniqueness of 
classical solutions for suitable initial data in \mbox{$W^1_\infty (\R^n)$, $n\geq 1$}. 
Their results extend to higher dimensions the one-dimensional analysis of~\cite{Cam19}, where global existence of classical solutions was shown.
For the three-dimensional problem, \cite{GL22} and \cite{AN22} established global existence and uniqueness of strong solutions 
for initial data in~$\dot{H}^2(\R^2)\cap \dot{W}^1_\infty(\R^2)$ and~$\dot{H}^2(\R^2)\cap W^1_\infty(\R^2)$, respectively, 
under the assumption of a small $\dot{H}^2$-seminorm, while allowing arbitrarily large gradients. 
In addition, \cite{AN22} provided a local existence and uniqueness result for general initial data in~$\dot{H}^2(\R^2)\cap W^1_\infty(\R^2)$.
We also mention~\cite{Shi23}, which proved the analyticity of sufficiently regular solutions 
to the Muskat problem away from points where the interface undergoes a turnover.
For local and global existence results for initial data that are not Lipschitz continuous 
but lie in fractional logarithmic spaces we refer to~\cite{AN22, ANg21}.  

A related line of research concerns the one-phase Muskat  (or Hele-Shaw) problem. 
We refer here to the papers \cite{DGN23,DGN26x} which established the existence of global-in-time Lipschitz solutions 
for periodic Lipschitz-continuous initial interfaces in two and three space dimensions. 
These solutions also coincide with the unique viscosity solution and are stable in $L_\infty$. 
Results in arbitrary space dimensions for merely bounded uniformly continuous initial data are provided in \cite{AK25x,STT27}.
The authors of~\cite{AK25x} obtained global well-posedness for weak solutions  by formulating the problem as an obstacle problem,
while~\cite{STT27} established global existence and uniqueness in the setting of viscosity solutions. 

We also mention several works on the Muskat problem with specific geometric singularities. 
These works established the existence and uniqueness of suitable solutions for interfaces featuring corners~\cite{Va25, BV14, GGHP24, APW23}, cusps~\cite{APW23}, or contact between the free interface and a fixed impermeable boundary~\cite{Z26}. 
Finally, in the unstable regime in which the upper fluid is  denser than the lower one (in the case of equal viscosities),  or more generally when the Rayleigh-Taylor condition (see the discussion below) holds with reverse inequality sign, the Muskat problem  is ill-posed, see, e.g.~\cite{SCH04, EM11a, CG07}. 
	In this setting mixing solutions can be constructed  by means of convex integration techniques, see~\cite{CFM19, Men22, CCF21} and the references therein.

For fluids with general viscosities, the analysis is considerably more involved since equation~\eqref{Pe}$_2$  introduces additional nonlinear and nonlocal terms into the governing equations. 
Consequently, only a limited number of results are available for the gravity-driven Muskat problem~\eqref{P} 
with general initial data in critical spaces. 
We refer here to~\cite{GGPS2019}, which  extended the results of~\cite{CCGRS16} by proving global existence and uniqueness of strong solutions
 for initial data in~${\dot{\mathcal{F}}^{1,1}(\R^n)\cap L_2(\R^n)}$, $n\in\{1,2\}$, 
 under a smallness assumption on the $\dot{\mathcal{F}}^{1,1}$-seminorm. 
Subsequently,~\cite{HuN22} established global well-posedness of strong solutions for initial data that are small in the homogeneous Besov space $\dot{B}^{1}_{\infty,1}(\R^n)$, $n\geq 1$.

Here we instead establish local well-posedness of~\eqref{P} in the class of classical solutions for arbitrarily large initial data in the critical Besov space~$B^{1+1/p}_{p,1}(\mathbb{R})$ satisfying the Rayleigh-Taylor condition. 
 More precisely, in Theorem~\ref{MT1} we prove the existence and uniqueness of maximal classical solutions and show that the solution map defines for each  $p\in(1,\infty)$  a semiflow on the open subset of~$B^{1+1/p}_{p,1}(\mathbb{R})$ determined by the Rayleigh-Taylor condition.
 Our approach relies on a two-step strategy  extending that of~\cite{AM22, MBV18} in subcritical settings. 
 First, we establish for each $f\in B^{1+1/p}_{p,1}(\mathbb{R})$ the existence of a unique solution $\beta=\beta(f)\in B^{1/p}_{p,1}(\mathbb{R})$ to the equation
\[
f'=(1+\sfa\bA(f))[\beta].
\]
This allows us to reformulate~\eqref{P} as the evolution problem
\begin{equation}\label{CP}
\frac{\mathrm{d}f}{\mathrm{d}t}=\Phi(f):=-\bB(f)[\beta(f)],\quad t\geq 0,\qquad f(0)=f_0,
\end{equation}
where $\Phi:B^{1+1/p}_{p,1}(\mathbb{R})\to B^{1/p}_{p,1}(\mathbb{R})$ is a smooth mapping for each $p\in(1,\infty)$, see Section~\ref{Sec:3}.
Subsequently, we show that the classical Rayleigh-Taylor condition -- which is a jump condition on the pressure gradient at the interface between the fluids, see, e.g.,~\cite{ST58,AM22,MBV18} -- is precisely the condition that ensures parabolicity of the evolution problem. 
More precisely, this condition singles out the  nonempty open set 
\[
\cO_p:=\big\{f\in B^{1+1/p}_{p,1}(\mathbb{R})\,:\, 1+\sfa\Phi(f)>0\big\}\subset B^{1+1/p}_{p,1}(\mathbb{R}),
\]
 on which the evolution problem~\eqref{CP} is parabolic. 
 Relying on this, we shall establish  our main result, stated in Theorem~\ref{MT1}.
 Throughout the remainder of the paper we write
 	\begin{equation}\label{sp}
 		s_p:=1+\frac{1}{p},\qquad p\in(1,\infty).
 \end{equation}
 
 \begin{thm}\label{MT1}  Let $p\in(1,\infty)$ and $\alpha\in(0,1)$ be fixed. Then, given $f_0\in\cO_p$, problem~\eqref{P} has a maximal classical solution
 	\begin{equation}\label{regsol}
 		f=f(\cdot;f_0)\in {\rm C}\big([0,t^+), \cO_p\big)\cap {\rm C}^1\big([0,t^+), B^{s_p-1}_{p,1}(\mathbb{R})\big)
 	\end{equation}
 	such that 
 	\[
 	f\in{\rm C}^\alpha_\alpha\big((0,T], B^{s_p}_{p,1}(\mathbb{R})\big)  \qquad\text{for each $T\in(0,t^+)$,}
 	\]
 	where $t^+=t^+(f_0)\in(0,\infty]$ denotes the maximal existence time of the solution. 
 	The solution is unique within the class of functions satisfying~\eqref{regsol} and 
 	\[
 	f\in\bigcup_{\gamma\in(0,1)}{\rm C}^\gamma_\gamma\big((0,T], B^{s_p}_{p,1}(\mathbb{R})\big)  \qquad\text{for each $T\in(0,t^+)$.}
 	\]
 	Moreover, the solution operator 
 	\[
 	[(t,f_0)\mapsto f(t;f_0)]:\mathcal{D}_p:=\{(t,f_0)\in [0,\infty)\times\cO_p\,:\, t<t^+(f_0)\}\to\cO_p
 	\]
 	defines a semiflow and is smooth on the open subset $\{(t,f_0)\in (0,\infty)\times\cO_p\,:\, t<t^+(f_0)\}$ of~$(0,\infty)\times\cO_p$.
 \end{thm}
 
A precise definition of the singular H\"older spaces ${\rm C}^\gamma_\gamma\big((0,T], B^{s_p}_{p,1}(\R)\big)$, $\gamma\in(0,1)$, is given in Section~\ref{Sec:1b}.
 We remark that, since~\eqref{P} is autonomous, the maximal solution $f=f(\cdot;f_0)$ belongs to~${\rm C}^\gamma_\gamma\big((0,T], B^{s_p}_{p,1}(\R)\big)$ for each~${T\in(0,t^+)}$ and~$\gamma\in(0,1)$, cf.~\cite[Chapter~8]{L95}. 
 Therefore, the choice of the regularity exponent $\alpha$ appearing in Theorem~\ref{MT1} is not essential.
 
 Theorem~\ref{MT1} yields local classical well-posedness and continuous dependence on the initial data in $\mathcal{O}_p$. 
It follows by applying the theory for fully nonlinear parabolic problems from~\cite[Chapter 8]{L95} to~\eqref{CP}.

 Compared with previous approaches in subcritical settings, such as~\cite{AM22,MBV18}, 
 the critical regularity framework considered here gives rise to several additional difficulties. 
 A fundamental issue is that the endpoint embedding $ B^{1/p}_{p,1}(\mathbb{R})\hookrightarrow {\rm C}_0(\R)$, 
 see~\eqref{critembe} below, 
 ensures continuity but provides no H\"older regularity of positive order, which played an essential role in~\cite{AM22,MBV18}. 
 We overcome this difficulty by exploiting the characterization of the Besov norm in terms of differences (see~\eqref{BS12}-\eqref{BS32}). 
 This characterization is used to establish both the mapping properties of the nonlinear operators $f\mapsto\bA(f)$ and $f\mapsto\bB(f)$ 
 in Lemma~\ref{L:RMP1} 
 and the resolvent estimates and   isomorphism property for $\lambda-\bA(f)$, $ \lambda\in\R\setminus(-1,1)$, in Proposition~\ref{P:Inv}.

 A further difficulty arises in proving the parabolicity of \eqref{CP} on $\cO_p$, see Corollary~\ref{C:GPR}, where it is shown that the Fr\'echet derivative $\p\Phi(f_0)$ generates a strongly continuous and analytic semigroup on $B^{1/p}_{p,1}(\mathbb{R})$ for each~$f_0\in\cO_p$. 
  To establish this property at the critical regularity, we use an abstract perturbation result stated in Proposition~\ref{Prop:PR}, 
  which is tailored to the present critical setting. 
We first prove the generator property  for more regular functions~${f\in W^2_p(\R)\cap \overline{\bB}_{B^{1+1/p}_{p,1}(\mathbb{R})}(f_0,\delta)}$, $\delta\in(0,1)$, see Proposition~\ref{P:GPR}.
The proof relies on the localization results established in Appendix~\ref{Sec:A} and Proposition~\ref{P:Loc}. 
A central issue throughout the argument is to keep precise track of the dependence of the constants on $\delta$ and $f$. 
 The leading order terms are estimated uniformly  in the above $B^{1+1/p}_{p,1}$-ball, while  the lower-order constants are allowed
  to depend on the $W^2_p$-norm of~$f$.
 Proposition~\ref{Prop:PR} then allows us to pass from these more regular functions to the critical interface $f_0$ by density and continuity.

\subsection*{Outline} 
In Section~\ref{Sec:1b}  we provide the necessary background on Besov spaces, analytic semigroups,
 and singular H\"older spaces. 
 Section~\ref{Sec:2} is devoted to the mapping properties of  a family of singular integral operators -- defined in~\eqref{bnm} -- which constitute the building blocks  of the operators in~\eqref{P},  and to the solvability of equation~\eqref{Pe}$_2$. 
 In Section~\ref{Sec:3}  we reformulate the Muskat problem as a fully nonlinear evolution problem, establish its parabolicity, 
 and prove Theorem~\ref{MT1}. 
 The localization results required for the parabolicity analysis are postponed to Appendix~\ref{Sec:A}. 
 Finally, Appendix~\ref{Sec:B} is devoted to the invertibility of translations of the $L_2$-adjoint of the double-layer potential in the $L_p$-setting, which is used  when solving~\eqref{Pe}$_2$.

\section{Preliminaries} \label{Sec:1b}

We  introduce the notation and gather several results that will be used repeatedly throughout the paper.
Moreover,  Lemma~\ref{L:pm} and Proposition~\ref{Prop:PR} provide  auxiliary results which  play a crucial role for the subsequent analysis.

\subsection*{Besov spaces} The Besov space $B_{p,1}^s(\R)$, $s\in(0,1)$ and $1\leq p\leq \infty$, consists of those functions~${f\in L_p(\R)}$ for which the norm
\begin{equation}\label{BS12}
\|f\|_{B^s_{p,1}}:=\|f\|_p+ [f]_{B^s_{p,1}},\qquad \text{with}\qquad 
[f]_{B^s_{p,1}}:=\int_\R\frac{\|\tau_\xi f-f\|_p}{|\xi|^{1+s}}\, {\rm d} \xi,
\end{equation}
is finite. Here, $\tau_\xi f$ denotes the translation
\[
\tau_\xi f(x)=f(x+\xi),\qquad x\in\R,
\]
and the norm~\eqref{BS12}   is equivalent to the standard Besov space norm, see~\cite[Theorem~2.5.12]{Tr83}.
Similarly, if $s\in(1,2)$, the Besov space $B_{p,1}^s(\R)$,  $1\leq p\leq \infty$, consists of those functions~${f\in L_p(\R)}$ with finite  norm
\begin{equation}\label{BS32}
	\|f\|_{B^s_{p,1}}:=\|f\|_p+ \|f'\|_p+[f']_{B^{s-1}_{p,1}},
\end{equation}
see~\cite[Remark~2.5.12.2]{Tr83}. 
For a general definition of $B^s_{p,q}(\R)$ with $1\le p,q\le\infty$ and~$s\in\R$ we refer to~\cite{Tr83}.

For  general $1<p<\infty$, $1\leq q<\infty$, and $s\in\R$, 
the  smooth functions with compact support~${\rm C}^\infty_c(\R)$ are dense in $B^s_{p,q}(\R)$ and
\begin{equation}\label{embed1}
B^{s}_{p,q_1}(\R)\hookrightarrow B^{t}_{p,1}(\R) \hookrightarrow  B^{t}_{p,q_2}(\R)\qquad\text{for $t<s$, $1\leq q_1, \,q_2\leq \infty$, $1<p<\infty$,}
\end{equation}
see~\cite[Theorem~2.3.2]{Tr78}.
Moreover, for $1\leq p_1\leq p_2<\infty$, $1\leq q\leq \infty$, and $0\leq s_2\leq s_1<\infty$ we have by~\cite[Theorem~2.7.1]{Tr83}
\begin{equation}\label{embed2}
B^{s_1}_{p_1,q}(\R)\hookrightarrow B^{s_2}_{p_2,q}(\R)\qquad\text{if $s_1-\frac{1}{p_1}=s_2-\frac{1}{p_2}$.}
\end{equation}

A distinctive property of the Besov spaces  $B^s_{p,1}(\R)$ is the critical (or endpoint) embedding
\begin{equation}\label{critembe}
B^{s+\frac1p}_{p,1}(\R)\hookrightarrow {\rm C}_0^s(\R)\qquad\text{for  $1<p<\infty$ and $s\geq 0$},
\end{equation}
 see~\cite[Theorem~2.8.1]{Tr78}. Here, ${\rm C}_0^s(\R)$ is the Banach space of functions whose derivatives of order $k\leq[s]$ are  continuous and vanish at infinity, and whose   derivative  of order $[s]$  is uniformly 
 $\{s\}$-H\"older continuous whenever $s\not\in\N$. 
 We use the notation  
 \[
 [s]:=\max\{k\in\N:k\leq s\}\qquad\text{and}\qquad  \{s\}:=s-[s].
 \]

An important feature of Besov spaces is their stability under complex interpolation $[\cdot,\cdot]_\theta$, a property that is used repeatedly throughout our analysis. 
More precisely, if $\theta\in(0,1)$,
\[ 1<p_1,p_2<\infty,\qquad 1\le q_1,q_2<\infty, \qquad -\infty<s_1,s_2<\infty,\qquad s=(1-\theta)s_1+\theta s_2, \] 
then, by \cite[Theorem~2.4.1]{Tr78},
\begin{equation}\label{comint} 
	[B^{s_1}_{p_1,q_1}(\R), B^{s_2}_{p_2,q_2}(\R)]_\theta = B^{s}_{p,q}(\R), \qquad 
	\text{where\quad  $\frac1p=\frac{1-\theta}{p_1}+\frac{\theta}{p_2}$,\quad $\frac1q=\frac{1-\theta}{q_1}+\frac{\theta}{q_2}$}. 
	\end{equation}
	
	We also recall that
	\begin{equation}\label{embed3}
		B^{s}_{p,\min\{p,q\}}(\R)\hookrightarrow F^{s}_{p,q}(\R)\hookrightarrow B^{s}_{p,\max\{p,q\}}(\R)
		\qquad\text{$1\leq q, p<\infty$,\quad $s\in\R$,}
	\end{equation}
	see~\cite[Proposition~2.3.2.2]{Tr83},  where $F^{s}_{p,q}(\R)$ are the Triebel-Lizorkin spaces.
For~${p\in(1,\infty)}$, it holds that $F^s_{p,2}(\R)=H^s_{p}(\R),\, s\in\R$,  and~$W^k_p(\R)=H^k_{p}(\R)$, $k\in\N$, while for $0<s\not\in\N$ we have  $W^s_p(\R)=B^s_{p,p}(\R)$, see~\cite[Section~2.3.1]{Tr78}.

Furthermore, by \cite[Theorem~2.8.3]{Tr83}, pointwise multiplication induces for $1\leq p,q\leq \infty$ a continuous bilinear map  
\begin{equation} \label{pointmult}
	[(a,b)\mapsto ab]: B^s_{p,q}(\R)\times B^s_{p,q}(\R) \to B^s_{p,q}(\R),
	\qquad  \text{ if $s>\frac1p$,  or  $s=\frac1p$  and  $q=1$}.
	\end{equation}
	
	The next lemma provides a refined   estimate for the product of two functions $h\in B^{s_p-1}_{p,1}(\R)$ and~$a\in W^1_p(\R)$. 
	The full $B^{s_p-1}_{p,1}$-norm is weighted by the $L_\infty$-norm of $a$, while its $W^1_p$-norm appears solely in a lower-order term.
	This estimate is used in Lemma~\ref{L:LOC}.
	\begin{lemma}\label{L:pm}
		Let $p\in(1,\infty)$. Then there exists a constant $C=C(p)>0$ such that for all~$h\in B^{s_p-1}_{p,1}(\R)$ and $a\in W^1_p(\R)$ we have
		\begin{equation}\label{prod}
			\|ah\|_{B^{s_p-1}_{p,1}}\leq \|a\|_\infty\|h\|_{B^{s_p-1}_{p,1}}
			+C\|a\|_{W^1_p}\|h\|_{B^{\spsq-1}_{p,1}} .
		\end{equation}
	\end{lemma}
	\begin{proof}	Clearly,
		\[
		\|ah\|_p\leq \|a\|_\infty\|h\|_p. 
		\]
		Moreover, since  $W^1_p(\R)\hookrightarrow B^{1/p}_{p^2,1}(\R)$ and $B^{\spsq-1}_{p,1}(\R)\hookrightarrow L_{p^2/(p-1)}(\R)$  by~\eqref{embed1}, \eqref{embed2}, and \eqref{embed3}, H\"older's inequality leads us to
		\begin{align*}
			[ah]_{B^{s_p-1}_{p,1}}
			&=\int_\R\frac{\|\tau_\xi (ah)-ah\|_p}{|\xi|^{s_p}}\,{\rm d}\xi
			\le \int_\R\frac{\|(\tau_\xi a)(\tau_\xi h-h)\|_p}{|\xi|^{s_p}}\,{\rm d}\xi
			+\int_\R\frac{\|h(\tau_\xi a-a)\|_p}{|\xi|^{s_p}}\,{\rm d}\xi\\
			&\leq \|a\|_\infty[h]_{B^{s_p-1}_{p,1}}
			+\|h\|_{p^2/(p-1)}\int_\R\frac{\|\tau_\xi a-a\|_{p^2}}{|\xi|^{s_p}}\,{\rm d}\xi\\
			& = \|a\|_\infty[h]_{B^{s_p-1}_{p,1}}+\|h\|_{p^2/(p-1)}\,[a]_{B^{s_p-1}_{p^2,1}}
			\leq \|a\|_\infty[h]_{B^{s_p-1}_{p,1}}+C\|a\|_{W^1_p}\|h\|_{B^{\spsq-1}_{p,1}} .
		\end{align*}
			Combining the above estimates yields \eqref{prod}.
	\end{proof}

\subsection*{Analytic generators} Let $E_0$ and $E_1$ be Banach spaces over $\mathbb K\in\{\mathbb R,\mathbb C\}$ such that $E_1\hookrightarrow E_0$ continuously and densely.
Then the set of generators of analytic semigroups in $E_0$
\[ \mathcal{H}(E_1,E_0):= \left\{ A\in\kL(E_1,E_0)\,:\, 
\begin{minipage}[]{0.38\textwidth} $A$ generates a strongly continuous\\ and analytic semigroup on $E_0$ \end{minipage} \right\},
\]
can be represented in the form
\[
\mathcal{H}(E_1,E_0)=\bigcup_{\kappa\geq 1,\, \omega>0} \mathcal{H}(E_1,E_0;\kappa,\omega)
\]
according to~\cite[I.Theorem 1.2.2]{Am95}, where, given $\kappa\geq 1$ and $\omega>0$, the set $\mathcal{H}(E_1,E_0;\kappa,\omega)$ consists of all operators $A\in \kL(E_1,E_0)$ such that  $\omega-A\in\kL(E_1,E_0)$ is an isomorphism and
\[
\kappa^{-1}\leq \frac{\|(\lambda-A)u\|_0}{|\lambda|\,\|u\|_0+\|u\|_1}\leq \kappa,\qquad 0\neq u\in E_1,\quad \re\lambda\geq \omega.
\]

We next present an abstract perturbation result that is essential for the analysis carried out in Section~\ref{Sec:3}.
\begin{prop}\label{Prop:PR}
	Let $F$ and $E_i$, $i=0,1$, be Banach spaces such that~$E_1\hookrightarrow E_0$ continuously and densely.
	Let $D\subset F$ be nonempty and denote by $\bar D$ its closure in $F$.
	Assume that
	\[
	A:\bar D\to\kL(E_1,E_0)
	\]
	is continuous, and that there exists $\kappa\ge1$ such that, for every
	$u\in D$, there is $\omega(u)>0$ for which $A(u)\in\mathcal H(E_1,E_0;\kappa,\omega(u))$.
	Then $A(u)\in\mathcal H(E_1,E_0)$ for all $u\in\bar D$.
\end{prop}

\begin{proof}
	We only need to consider  $u\in\bar D\setminus D$.
	Since $A:\bar D\to\kL(E_1,E_0)$ is continuous and $D$ is dense in $\bar D$,
	there exists $u_*\in D$ such that
	\[
	\|A(u)-A(u_*)\|_{\kL(E_1,E_0)}
	\le\frac1{2\kappa}.
	\]
	As $	A(u_*)\in\mathcal H(E_1,E_0;\kappa,\omega(u_*))$,	
	it follows from~\cite[I.Theorem~1.3.1(i)]{Am95} that
	\[
	A(u)\in\mathcal H(E_1,E_0;2\kappa,\omega(u_*)).
	\]
Hence $A(u)\in\mathcal{H}(E_1,E_0)$, which completes the proof.
\end{proof}

\subsection*{Singular H\"older spaces} Given a Banach space $E$, $\alpha\in(0,1)$, and $a<b\in\R$, the  
singular H\"older space  ${\rm C}^\alpha_\alpha((a,b],E)$ is defined as
\[
{\rm C}^\alpha_\alpha((a,b],E):=\Big\{u\in L_\infty((a,b),E)\,:\, \sup_{a<s<t\leq b}\frac{\|(t-a)^\alpha u(t)-(s-a)^\alpha u(s)\|}{|t-s|^\alpha}=:[u]_{{\rm C}_\alpha^\alpha}<\infty \Big\},
\]
see \cite[Chapter 4]{L95}. 
The space ${\rm C}^\alpha_\alpha((a,b],E)$ is a Banach space when equipped with the norm
\[
\|u\|_{{\rm C}_\alpha^\alpha}:=\|u\|_\infty+[u]_{{\rm C}_\alpha^\alpha}.
\] 
The proof of Theorem~\ref{MT1} is based on the continuous maximal regularity property of generators of analytic semigroups in singular H\"older spaces,
see  \cite[Chapter 8]{L95}.

\subsection*{Notation} Given  Banach spaces $E,E_1,\ldots,E_n,F$,  $n\in\N$,  we denote by~$\kL^n\big(\prod_{i=1}^n E_i,F\big)$  the 
Banach space of bounded $n$-linear maps from $\prod_{i=1}^n E_i$ to~$F$. If $E_i=E$ for $1\leq i\leq n$, we simply write~$\kL^n(E,F)$. 
Moreover, $\kL^n_{\rm sym}(E,F)$ denotes the space of bounded, symmetric $n$-linear maps $A: E^n\to F$.
The set of all locally Lipschitz continuous mappings from an open set $\cO\subset E$ 
to~$F$ is denoted by ${\rm C}^{1-}(\cO,F)$,  whereas~${{\rm C}^{\infty}(\cO,F)}$ stands for the set of smooth mappings from $\cO$ to~$F$.
Moreover, ${\rm BUC}^k(\cO,F)$ is the space of functions whose derivatives up to order $k\in\N$ are bounded and uniformly continuous.
The Fr\'echet derivative of a Fr\'echet differentiable map~${\Phi:\cO\to F}$  is denoted by~$\p\Phi:\cO\to\kL(E,F)$.
	Finally, given a Banach space $E$, we write
	$\overline{\mathbb{B}}_E(x,\delta)$
	for the closed ball in $E$ centered at $x$ and of radius~$\delta>0$.

\section{Singular integral operators and solvability of \texorpdfstring{\eqref{Pe}$_2$}{(1.2)2}}\label{Sec:2}

The purpose of this section is to solve the   integral  equation \eqref{Pe}$_2$ determining $\beta$ in terms of the interface function $f$, see Proposition~\ref{P:Inv}. To this end, we study a family of singular integral operators introduced in \cite{MBV18,MBV19} within the framework of Besov spaces. Their mapping and regularity properties are not only crucial for  proving Proposition~\ref{P:Inv}, but also play  a fundamental role  in the parabolicity  analysis carried out in Section~\ref{Sec:3}.  
In the following $p\in(1,\infty)$ is arbitrary and  $s_p=1+1/p\in(1,2)$. 

We begin by recalling the definition of the  singular   integral operators introduced in~\cite{MBV18, MBV19}. Given $n,m\in\N$ and   uniformly Lipschitz continuous  functions $a=(a_1,\ldots, a_{m}):\R\to\R^m$ 
and~$b= (b_1, \ldots, b_n):\mathbb{R}\to\mathbb{R}^n$ we define
\begin{equation}\label{bnm}
	B_{n,m}(a)[b,\beta](x):=\frac{1}{\pi}\PV\int_{\mathbb{R}}  \frac{\beta(x-y)}{y}
	\cfrac{\prod_{i=1}^{n}\big(\delta_{[x,y]} b_i /y\big)}{\prod_{i=1}^{m}\big[1+\big(\delta_{[x,y]}  a_i /y\big)^2\big]}\, {\rm d}y
\end{equation}
for $\beta\in L_p(\R)$ and $x\in\R$ (with empty product interpreted as $1$). 
Here and in the following we use the  shorthand notation
\[
\delta_{[x,y]} f:=f(x)-f(x-y), \qquad  x, y\in\mathbb{R}.
\]
To simplify notation  when  repeated arguments occur, we write
\begin{equation*} 
	f^{[k]}:=(f,\ldots,f):\R\to \R^k, 
\qquad k\in\N,
\end{equation*}
with the additional convention $B_{n,m}(a)[b^{[0]},\tilde b,\beta]:=B_{n,m}(a)[\tilde b,\beta]$.
We further set 
\begin{equation}\label{sfB}
	\sfB_{n,m}(f):=B_{n,m}(f^{[m]})[f^{[n]},\cdot].
\end{equation}
The importance of these operators in our analysis is illustrated by the representations
\begin{equation}\label{repr}
	\bA(f) = f'\sfB_{0,1}(f) - \sfB_{1,1}(f)\qquad\text{and}\qquad\bB(f)= \sfB_{0,1}(f) + f'\sfB_{1,1}(f)
\end{equation}
of the operators defined in~\eqref{OpA}-\eqref{OpB}.
Also note that $\sfB_{0,0}=\sfH$ is the  Hilbert transform.

For later use, we gather in  Lemma~\ref{L:SMP} two  important structural properties of these operators. 
Here and below we write $\llbracket A,B\rrbracket$ for the commutator of two linear operators $A$ and $B$, and $\llbracket \varphi,A\rrbracket$ for the commutator 
of $A$ and the multiplication with a function $\varphi$;  that is,
\begin{align*}
	\llbracket A,B\rrbracket :=AB-BA\qquad\text{and}\qquad \llbracket \varphi,A\rrbracket  [h]:=\varphi A[h]-A[\varphi h].
\end{align*}

\begin{lemma}\label{L:SMP} Let  $n, m\in\mathbb{N}$,  $a=(a_1,\ldots,a_m):\R\to\R^m$, $b=(b_1,\ldots,b_n):\mathbb{R}\to\mathbb{R}^n$ be uniformly Lipschitz continuous, and $\beta\in L_p(\mathbb{R})$. 
	\begin{itemize}
		\item[(i)] If $h,\,\varphi\in W^1_\infty(\mathbb{R})$,    then  
		\begin{equation}\label{PR1}  
			\llbracket \varphi,B_{n+1,m}(a)[h,b,\,\cdot\,]\rrbracket[\beta]=\llbracket h,B_{n+1,m}(a)[\varphi,b,\,\cdot\,]\rrbracket[\beta] 
		\end{equation}
		and
		\begin{equation}\label{PR1'}  
			\llbracket \varphi,B_{n+1,m}(a)[\cdot,b,\beta]\rrbracket[h]=- B_{n+1,m}(a)[\varphi,b ,h\beta].
		\end{equation}
		\item[(ii)] If  $\tilde a=(\widetilde a_1,\ldots, \widetilde a_m):\R\to\R^m$  is  uniformly Lipschitz continuous, then
		\begin{equation}\label{PR2}   
			\big(B_{n,m}(\widetilde a)-  B_{n,m}(a)\big)[b,\beta]
			=-\sum_{i=1}^{m} B_{n+2,m+1}(\widetilde a_{1},\ldots, \widetilde a_{i},a_i,\ldots, a_{m})[b,\widetilde a_{i}+a_i, \widetilde a_{i}-a_i, \beta].
		\end{equation}
	\end{itemize}
\end{lemma}
\begin{proof}
	The proof follows by direct computation.
\end{proof}

\subsection*{Estimates in $L_p(\R)$} We next derive  estimates for  $B_{n,m}(a)[b,\beta]$ in $L_p(\R)$. 
These results form the basis for the Besov-space estimates in the subsequent section.
We begin by recalling the following result from~\cite[Lemma~2]{AM22}:
\begin{lemma}\label{L:MP0} Let $n, m\in\mathbb{N}$  and   $M>0$.
	Then there is a constant $C>0$ such that for all uniformly Lipschitz continuous  functions $a:\mathbb{R}\to\mathbb{R}^m $ and $b:\mathbb{R}\to\mathbb{R}^n$	satisfying~${\|a'\|_\infty\leq M}$ we have
	\begin{equation}\label{EST:MP0}
		\|B_{n,m}(a)[b,\,\cdot\,]\|_{\mathcal{L}(L_p(\mathbb{R}))}\leq C\prod_{i=1}^{n} \|b_i'\|_{\infty}.
	\end{equation}
	Moreover,   $B_{n,m}\in {\rm C}^{1-}\big(W^1_\infty(\mathbb{R})^{m},\mathcal{L}^{n}_{\rm sym}(W^1_\infty(\mathbb{R})^{n},  \mathcal{L}(L_p(\mathbb{R})))\big)$.
\end{lemma}

The next result is a key ingredient of the proof of  Lemma~\ref{L:MP1} below.
\begin{lemma}\label{L:MP1a} Let  $n,\, m\in\mathbb{N}$ and $M>0$.
	Then there exists a constant~${C>0}$ such that for all $a\in B^{s_p}_{p,1}(\R)^m$
	with~${\|a\|_{B^{s_p}_{p,1}}\leq M}$, $b\in B^{s_p}_{p,1}(\R)^n $, $h\in W^1_p(\R)$, and~$\beta\in B^{s_p-1}_{p,1}(\R) $ we have
	\begin{equation}\label{EST:MP1a}
		\|B_{n+1,m}(a)[h,b,\beta]\|_{p}\leq C\|\beta\|_{B^{s_p-1}_{p,1}}\|h'\|_{p}\prod_{i=1}^{n} \|b_i\|_{B^{s_p}_{p,1}}.
	\end{equation}
	Moreover,   $B_{n+1,m}\in {\rm C}^{1-}\big(B^{s_p}_{p,1}(\R)^m,\mathcal{L}^{n+1}\big( W^1_p(\mathbb{R})\times B^{s_p}_{p,1}(\R)^{n}, \kL\big(B^{s_p-1}_{p,1}(\R),L_p(\mathbb{R})\big)\big)\big)$. 
\end{lemma}
\begin{proof} In view of Lemma~\ref{L:MP0} we may assume that $a$, $b$, $h$, and $\beta$  are smooth with compact support.
	Setting
	\[
	\mathcal{K}(x,y):=\frac{1}{\pi}\cfrac{\prod_{i=1}^{n}\big(\delta_{[x,y]} b_i /y\big)}{\prod_{i=1}^{m}\big[1+\big(\delta_{[x,y]}  a_i /y\big)^2\big]},
	\qquad x,\, y\in\R, \quad y\neq 0,
	\]
	it  holds that
	\[
	B_{n+1,m}(a)[h,b,\beta](x)=\PV\int_{\mathbb{R}}  \mathcal{K}(x,y)\frac{\delta_{[x,y]} h}{y^2}\beta(x-y)\, {\rm d}y,\qquad x\in\R.
	\]
	Since for $x,y\in\R$ with $y\neq 0$ there holds
	\[
	\frac{\delta_{[x,y]} h}{y^2}=\frac{h'(x-y)}{y}-\p_y\Big(\frac{\delta_{[x,y]}h}{y}\Big)\qquad\text{and}\qquad \p_y(\delta_{[x,y]}\beta)=\beta'(x-y),
	\]
 integration by parts shows that
	\begin{equation}\label{eq:deec}
		B_{n+1,m}(a)[h,b,\beta]=E_1-E_2+E_3,
	\end{equation}
	where $	E_1=\beta B_{n,m}(a)[b,h']$ and, given $x\in\R$,
	\begin{align*}
		E_2(x)= \int_{\mathbb{R}} \mathcal{K}(x,y) \frac{\delta_{[x,y]} h}{y} \frac{\delta_{[x,y]} \beta}{y}\, {\rm d}y\qquad\text{and}\qquad	
		E_3(x)=\beta(x) \int_{\mathbb{R}} \p_y\mathcal{K}(x,y) \frac{\delta_{[x,y]} h}{y}  \, {\rm d}y.
	\end{align*}
	\smallskip
	
	\noindent{\bf Estimate for $E_1$:} Lemma~\ref{L:MP0} yields
	\begin{equation}\label{EST_1}
		\|E_1\|_p\leq C\|\beta\|_\infty\|h'\|_p\prod_{i=1}^n\|b_i'\|_\infty.
	\end{equation}\smallskip
	
	\noindent{\bf Estimate for $E_2$:} Combining Minkowski's inequality and the estimate 
	\begin{equation}\label{phoelder}
		|\delta_{[x,y]} h|\leq \|h'\|_p|y|^{2-s_p},\qquad  x,y\in\R,
	\end{equation}
	we get 
	\begin{equation}\label{EST_2} 
		\begin{aligned}
\|E_2\|_p&= \Big(\int_\R\Big|\int_{\mathbb{R}} \mathcal{K}(x,y) \frac{\delta_{[x,y]} h}{y} \frac{\delta_{[x,y]} \beta}{y}\, {\rm d}y\Big|^p\,{\rm d}x\Big)^{1/p}\\
&\leq  \int_{\mathbb{R}} \Big(\int_\R\Big|\mathcal{K}(x,y) \frac{\delta_{[x,y]} h}{y} \frac{\delta_{[x,y]}\beta}{y}\Big|^p\, {\rm d}x\Big)^{1/p}\,{\rm d}y\\
			&\leq \bigg(\prod_{i=1}^{n} \|b_i'\|_{\infty}\bigg)\|h'\|_p\int_{\mathbb{R}} \frac{\|\tau_y\beta-\beta\|_p}{|y|^{s_p}}\, {\rm d}y
			 \leq  \bigg(\prod_{i=1}^{n} \|b_i'\|_{\infty}\bigg)\|h'\|_p\|\beta\|_{B^{s_p-1}_{p,1}} . 
		\end{aligned}
	\end{equation}\smallskip
	
	\noindent{\bf Estimate for $E_3$:} Computing the partial derivative  $\p_y\mathcal{K}$, we get
	\[|E_3(x)|\leq C\|\beta\|_{\infty} \Bigg[\sum_{i=1}^n\Bigg(\prod_{j=1,j\neq i}^{n} \|b_j'\|_{\infty}\Bigg)E_{3,i}^b(x)+
	\Bigg(\prod_{j=1}^{n} \|b_j'\|_{\infty}\Bigg)\sum_{i=1}^mE_{3,i}^a(x)\Bigg],\qquad x\in\R,\]
	where
	\begin{equation}\label{EIJ}
		\begin{aligned}
			E_{3,i}^b(x)&= \int_\R\frac{|\delta_{[x,y]}h|}{|y|}\frac{|yb_i'(x-y)-b_i(x)+b_i(x-y)|}{|y|^{2}}\,{\rm d} y,\qquad 1\leq i\leq n,\\ 
			E_{3,i}^a(x)&= \int_\R\frac{|\delta_{[x,y]}h|}{|y|}\frac{|ya_i'(x-y)-a_i(x)+a_i(x-y)|}{|y|^{2}}\,{\rm d} y,\qquad 1\leq i\leq m.
		\end{aligned}
	\end{equation}
	
	For $1\leq i\leq n$,  Minkowski's inequality,  the estimate~\eqref{phoelder}, the fundamental theorem of calculus, a substitution argument, and Fubini's theorem yield
	\begin{align*}
		\|E_{3,i}^b\|_p&\leq \|h'\|_p\Big(\int_\R\Big|\int_{\mathbb{R}}\frac{|yb_i'(x-y)-b_i(x)+b_i(x-y)|}{|y|^{1+s_p}}\, {\rm d}y\Big|^p\, {\rm d}x\Big)^{1/p}\\
		&\leq \|h'\|_p\int_\R\frac{1}{|y|^{1+s_p}}\Big( \int_{\mathbb{R}}|yb_i'(x-y)-b_i(x)+b_i(x-y)|^p\, {\rm d}x\Big)^{1/p}\, {\rm d}y\\
		&\leq\|h'\|_p\int_\R\frac{1}{|y|^{s_p}}\Big( \int_{\mathbb{R}}\Big|\int_0^1 b_i'(x-y+sy)-b_i'(x-y)\,{\rm d} s\Big|^p\, {\rm d}x\Big)^{1/p}\, {\rm d}y\\
		&\leq\|h'\|_p \int_\R\frac{1}{|y|^{s_p}}\int_0^1 \Big( \int_{\mathbb{R}}|b_i'(x-y+ ry)-b_i'(x-y)|^p\,{\rm d} x\Big)^{1/p}\, {\rm d} r\, {\rm d}y	\end{align*}
		\begin{align*}
		&\leq\|h'\|_p \int_\R\frac{1}{|y|^{s_p}}\int_0^1 \Big( \int_{\mathbb{R}}|b_i'(x+ ry)-b_i'(x)|^p\,{\rm d} x\Big)^{1/p}\, {\rm d}r\, {\rm d}y\\
		&\leq\|h'\|_p \int_0^1\int_\R\frac{\|\tau_{ry}b_i'-b_i'\|_p}{|y|^{s_p}}\, {\rm d}y \, {\rm d} r\leq \|h'\|_p  \int_\R\frac{\|\tau_{y}b_i'-b_i'\|_p}{|y|^{s_p}}\, {\rm d}y\leq \|h'\|_p\|b_i\|_{B^{s_p}_{p,1}}.
	\end{align*}
By similar arguments, we obtain for $1\leq i\leq m$
	\begin{equation*}
			\|E_{3,i}^a\|_p\leq C \|h'\|_p  \|a_i\|_{B^{s_p}_{p,1}}\leq C \|h'\|_p,
	\end{equation*}
			hence
	\begin{equation}\label{EST_3}
		\|E_{3}\|_p\leq C\|\beta\|_\infty \|h'\|_p\prod_{i=1}^n  \|b_i\|_{B^{s_p}_{p,1}}. 
	\end{equation}
	
	The desired estimate~\eqref{EST:MP1a}  follows now from~\eqref{EST_1}, \eqref{EST_2},  and~\eqref{EST_3}.
	Finally, the local Lipschitz continuity property is a straightforward consequence of~\eqref{PR2} and~\eqref{EST:MP1a}.
\end{proof}

As a complement to  Lemma~\ref{L:MP1a}, we  establish the following result, which plays a crucial role in the proof of Lemma~\ref{L:MP1eta}, where we identify the leading-order part of $h\mapsto B_{n,m}(a)[h,b,\beta]$.
\begin{lemma}\label{L:MP1aeta} Let  $n,\, m\in\mathbb{N}$, ${a_0\in B^{s_p}_{p,1}(\R)^m}$, ${b_0\in B^{s_p}_{p,1}(\R)^n}$, 
	$\beta_0\in B^{s_p-1}_{p,1}(\R)$, and~${\mu\in(0,1)}$. 
	Then there exist constants~${K>0}$ and~$\delta\in(0,1)$ such that for~$h\in W^1_p(\R)$, $\xi\in\R$, and 
		\[a\in 	\overline{\bB}_{B^{s_p}_{p,1}(\mathbb{R})^m}(a_0,\delta),\qquad b\in 	\overline{\bB}_{B^{s_p}_{p,1}(\mathbb{R})^n}(b_0,\delta),\qquad 
	\beta\in 	\overline{\bB}_{B^{s_p-1}_{p,1}(\mathbb{R})}(\beta_0,\delta),\]
we have 
	\begin{equation*}
	\|B_{n+1,m}(a)[\tau_\xi h-h,b,\tau_\xi\beta]-\tau_\xi\beta B_{n,m}(a)[b, \tau_\xi h'-h']\|_{p}\leq \mu\|\tau_\xi h'-h'\|_{p}+K\|\tau_\xi h-h\|_{p}.
	\end{equation*}
\end{lemma}
\begin{proof}
In view of the representation formula~\eqref{eq:deec}, it remains to estimate the terms~$\|E_2\|_p$ and~$\|E_3\|_p$ with $\beta$ replaced by $\tau_\xi\beta$ and $h$ by $\tau_\xi h-h$, where, by Lemma~\ref{L:MP0}, Lemma~\ref{L:MP1a}, and a density argument, we may assume that $h\in {\rm C}^\infty_c(\R)$.

To start, let~$\delta,\e\in(0,1)$ be arbitrary (to be fixed below).
In this proof~$C>0$ denotes  constants that are independent of  $\delta$, $\e$, and $\mu$.
Since for $x,y,\xi\in\R$ 
	\begin{equation}\label{eft}
		\big|\delta_{[x,y]} \big(\tau_\xi h-h\big)\big|\leq \|\tau_\xi h'-h'\|_p|y|^{2-s_p}{\bf 1}_{\{|y|<\e\}}(y)+2\|\tau_\xi h-h\|_\infty{\bf 1}_{\{|y|\geq \e\}}(y), 
	\end{equation}
	see \eqref{phoelder},
	we infer  from~\eqref{critembe} and~\eqref{EST_2} that
	\begin{equation}\label{EST_2eta} 
		\begin{aligned}
			\|E_2\|_p&\leq\int_{\mathbb{R}} \Big(\int_\R\Big|\mathcal{K}(x,y) \frac{\delta_{[x,y]} \big(\tau_\xi h-h\big)}{y}
			 \frac{\delta_{[x,y]} (\tau_\xi\beta)}{y}\Big|^p\, {\rm d}x\Big)^{1/p}\, {\rm d}y\\
			&\leq C\int_{\mathbb{R}} \Big(\int_\R\Big|\frac{\delta_{[x,y]} \big(\tau_\xi h-h\big)}{y} 
			\frac{\delta_{[x,y]} (\tau_\xi\beta)}{y}\Big|^p\, {\rm d}x\Big)^{1/p}\, {\rm d}y\\
			&\leq C\bigg(\|\tau_\xi h'-h'\|_p\int_{\{|y|<\e\}} \frac{\|\tau_y\beta-\beta\|_p}{|y|^{s_p}}\, {\rm d}y
			+ 4\|\tau_\xi h-h\|_\infty\|\beta\|_p\int_{\{|y|>\e\}}\frac{1}{y^2}\, {\rm d}y\bigg)\\
			&\leq C\|\tau_\xi h'-h'\|_p\bigg( \|\beta-\beta_0\|_{B^{s_p-1}_{p,1}}
			+\int_{\{|y|<\e\}} \frac{\|\tau_y\beta_0-\beta_0\|_p}{|y|^{s_p}}\, {\rm d}y\bigg)
			+\frac{C}{\e}\|\tau_\xi h-h\|_\infty\\
			&	\leq (\mu/4)\|\tau_\xi h'-h'\|_{p}+C\e^{-1}\|\tau_\xi h-h\|_{\infty}
		\end{aligned}
	\end{equation}
	if $\delta,\e\in(0,1)$ are chosen small enough, since, due to $\beta_0\in B^{s_p-1}_{p,1}(\R)$, we have 
	\[
	\int_{\{|y|<\e\}} \frac{\|\tau_y\beta_0-\beta_0\|_p}{|y|^{s_p}}\, {\rm d}y\to0\qquad\text{as $\e\to0$}.
	\]
	
	To estimate $\|E_3\|_p$, we note that there exists a constant $C_0>0$ such that
	\begin{equation*}
	|E_3(x)|\leq C_0\bigg(\sum_{i=1}^nE_{3,i}^b(x)+\sum_{i=1}^mE_{3,i}^a(x)\bigg),\qquad x\in\R,
	\end{equation*}
	with $E_{3,i}^b$, $1\leq i\leq n$, and $E_{3,i}^a$, $1\leq i\leq m$,	defined by~\eqref{EIJ} with $h$ replaced by $\tau_\xi h-h$. 
	Using~\eqref{eft} and the embedding  $B^{s_p}_{p,1}(\R)\hookrightarrow W^1_p(\R)$ from \eqref{embed1} and~\eqref{embed3}, we estimate as above, for $1\leq i\leq n$, 
	\begin{align*}
		\|E_{3,i}^b\|_p
		&\leq \int_\R\Big(\int_{\mathbb{R}}\Big|\frac{\big|\delta_{[x,y]} \big(\tau_\xi h-h\big)\big|}{|y|}\frac{|yb_i'(x-y)-b_i(x)+b_i(x-y)|}{|y|^{2}}\Big|^p\, {\rm d}x\Big)^{1/p}\, {\rm d}y\\
		&\leq \|\tau_\xi h'-h'\|_p\int_{\{|y|<\e\}}\frac{1}{|y|^{1+s_p}}
		\Big(\int_{\mathbb{R}}|yb_i'(x-y)-b_i(x)+b_i(x-y)|^p\, {\rm d}x\Big)^{1/p}\, {\rm d}y\\
		&\quad+C\e^{-2}\|\tau_\xi h-h\|_\infty\|b_i\|_{W^1_p}\\
		&\leq\|\tau_\xi h'-h'\|_p\int_{\{|y|<\e\}}\frac{1}{|y|^{s_p}}
		\Big(\int_{\mathbb{R}}\Big|\int_0^1 b_i'(x-y+sy)-b_i'(x-y)\,{\rm d} s\Big|^p\, {\rm d}x\Big)^{1/p}\, {\rm d}y\\
		&\qquad+C\e^{-2}\|\tau_\xi h-h\|_\infty\\
		&\leq\|\tau_\xi h'-h'\|_p \int_{\{|y|<\e\}}\frac{1}{|y|^{s_p}}
		\int_0^1 \Big(\int_{\mathbb{R}}|b_i'(x-y+sy)-b_i'(x-y)|^p\,{\rm d} x\Big)^{1/p}\, {\rm d}s\, {\rm d}y\\
		&\qquad+C\e^{-2}\|\tau_\xi h-h\|_\infty\\
		&\leq\|\tau_\xi h'-h'\|_p \int_{\{|y|<\e\}}\frac{1}{|y|^{s_p}}
		\int_0^1 \Big( \int_{\mathbb{R}}|b_i'(x+sy)-b_i'(x)|^p\,{\rm d} x\Big)^{1/p}\, {\rm d}s\, {\rm d}y\\
		&\qquad+C\e^{-2}\|\tau_\xi h-h\|_\infty	\\
		&\leq\|\tau_\xi h'-h'\|_p \int_0^1\int_{\{|y|<\e\}} \frac{\|\tau_{sy}b_i'-b_i'\|_p}{|y|^{s_p}}\, {\rm d}y \, {\rm d}s
		+C\e^{-2}\|\tau_\xi h-h\|_\infty\\
		&\leq \|\tau_\xi h'-h'\|_p  \Bigg(\|b_i'-b_{0,i}'\|_{B^{s_p-1}_{p,1}}
		+\int_{\{|y|<\e\}}\frac{\|\tau_{y}b_{0,i}'-b_{0,i}'\|_p}{|y|^{s_p}}\, {\rm d}y\Bigg) +C\e^{-2}\|\tau_\xi h-h\|_\infty\\
		& \leq \frac{\mu}{4C_0(1+n+m)}\|\tau_\xi h'-h'\|_p +C\e^{-2}\|\tau_\xi h-h\|_\infty
	\end{align*}
	if $\delta,\e\in(0,1)$ are sufficiently small, since $b_{0,i}'\in B^{s_p-1}_{p,1}(\R)$, $1\leq i\leq n$,  implies
	\[
	\int_{\{|y|<\e\}}\frac{\|\tau_{y}b_{0,i}'-b_{0,i}'\|_p}{|y|^{s_p}}\, {\rm d}y\to0\qquad\text{as $\e\to0$}.
	\]
	Similarly, since $a_{0,i}'\in B^{s_p-1}_{p,1}(\R)$, $1\leq i\leq m$, we have for sufficiently small $\delta,\e\in(0,1)$ 
	\begin{align*}
		\|E_{3,i}^a\|_p	\leq \frac{\mu}{4C_0(1+n+m)}\|\tau_\xi h'-h'\|_p +C\e^{-2}\|\tau_\xi h-h\|_\infty.
	\end{align*}
	
	Hence, with  $\delta,\e\in(0,1)$ chosen  sufficiently small, we arrive at
	\begin{equation*}
		\begin{aligned}
			&\|B_{n+1,m}(a)[\tau_\xi h-h,b,\tau_\xi\beta]-\tau_\xi\beta B_{n,m}(a)[b, \tau_\xi h'-h']\|_{p}\\
			&\leq \frac{\mu}{2}\|\tau_\xi h'-h'\|_{p}+C\e^{-2}\|\tau_\xi h-h\|_{\infty}\leq \frac{\mu}{2}\|\tau_\xi h-h\|_{W^1_p}+C\e^{-2}\|\tau_\xi h-h\|_{\infty},
		\end{aligned}
	\end{equation*}
	and the desired estimate follows by interpolation, noticing that  $[L_p(\R),W^1_p(\R)]_\theta\hookrightarrow L_\infty(\R)$ for~${\theta>1/p}$, and Young's inequality.
\end{proof}

 Recalling the definition of $\sfB_{n,m}$ from~\eqref{sfB}, the following commutator  estimate follows from Lemma~\ref{L:MP0}.
\begin{lemma}\label{L:CR} Let $n,m\in\N$, $M>0$, and $\varphi\in {\rm BUC}^1(\R)$. Then there exists a constant~$C>0$ 
	such that for all~${f\in {\rm BUC}^1(\R)}$
	satisfying~${\|f\|_{{\rm BUC}^1}\leq M}$ and $\beta\in L_p(\R) $ we have
	\begin{equation}\label{EST:LCR}
		\|   \llbracket \varphi,\sfB_{n,m}(f)\rrbracket [\beta]\|_{W^1_p}\leq C\|\beta\|_p.
	\end{equation}
\end{lemma}
\begin{proof} 
	We first assume that $\beta\in {\rm C}^\infty_c(\R)$. 
	Then  $\sfB_{n,m}(f)[\beta]$ is weakly differentiable and 
	\begin{align*}
		\big(\llbracket \varphi,\sfB_{n,m}(f)\rrbracket [\beta]\big)'
		&=\varphi'\sfB_{n,m}(f)[\beta]-(n+1)B_{n+1,m}(f^{[m]})[\varphi,f^{[n]},\beta]\\
		&\quad +nf'B_{n,m}(f^{[m]})[\varphi,f^{[n-1]},\beta] -2mf'B_{n+2,m+1}(f^{[m+1]})[\varphi,f^{[n+1]},\beta]\\
		&\quad +2mB_{n+3,m+1}(f^{[m+1]})[\varphi,f^{[n+2]},\beta],
	\end{align*}
	see the proof of~\cite[Lemma~12]{AM22}. 
 In this case, estimate~\eqref{EST:LCR} follows directly from~\eqref{EST:MP0}. 
	For general~$\beta\in L_p(\R) $, estimate \eqref{EST:LCR}  
	is obtained  by a standard  density argument based on Lemma~\ref{L:MP0}.
\end{proof}

\subsection*{Estimates in $B^{s_p-1}_{p,1}(\R)$} 
Building upon the $L_p$-estimates obtained above, we establish estimates for $B_{n,m}(a)[b,\beta] $ in the   Besov space $B^{s_p-1}_{p,1}(\R)$.
These results constitute a key ingredient in the analysis of the Muskat problem carried out in Section~\ref{Sec:3}.

\begin{lemma}\label{L:MP1} Let $n, m\in\mathbb{N}$ and   $M>0$ be given.
	Then there exists a constant $C>0$ such that for all $a\in B^{s_p}_{p,1}(\R)^m$ and $b\in B^{s_p}_{p,1}(\R)^n $
	satisfying~${\|a\|_{B^{s_p}_{p,1}}\leq M}$ we have
	\begin{equation}\label{EST:MP1}
		\|B_{n,m}(a)[b,\,\cdot\,]\|_{\mathcal{L}(B^{s_p-1}_{p,1}(\R))}\leq C\prod_{i=1}^{n} \|b_i\|_{B^{s_p}_{p,1}}.
	\end{equation}
	Moreover,   $B_{n,m}\in {\rm C}^{1-}\big(B^{s_p}_{p,1}(\R)^{m},\mathcal{L}^{n}_{\rm sym}\big(B^{s_p}_{p,1}(\mathbb{R})^{n},  \mathcal{L}\big(B^{s_p-1}_{p,1}(\R)\big)\big)\big)$.
\end{lemma}
\begin{proof}
The embedding $B^{s_p-1}_{p,1}(\R)\hookrightarrow {\rm C}_0(\R)$, see~\eqref{critembe}, and  Lemma~\ref{L:MP0} yield
	\begin{equation}\label{EST:T0}
		\|B_{n,m}(a)[b,\beta]\|_p\leq C\|\beta\|_p\prod_{i=1}^{n} \|b_i'\|_{\infty}\leq C\|\beta\|_p\prod_{i=1}^{n} \|b_i\|_{B^{s_p}_{p,1}}.
	\end{equation}
	It thus remains to estimate the seminorm:  
	\[
	\big[B_{n,m}(a)[b,\beta]\big]_{B^{s_p-1}_{p,1}}=\int_{\R}\frac{\|\tau_\xi B_{n,m}(a)[b,\beta]-B_{n,m}(a)[b,\beta]\|_p}{|\xi|^{s_p}}\, {\rm d} \xi.
	\]
	To this end we invoke \eqref{PR2} and decompose for $\xi\in\R$:
	\begin{equation}\label{forforlat}
		\begin{aligned}
			\tau_\xi B_{n,m}(a)[b,\beta]-B_{n,m}(a)[b,\beta]&= B_{n,m}(\tau_\xi a)[\tau_\xi b,\tau_\xi\beta-\beta]\\
			&\quad+B_{n,m}(\tau_\xi a)[\tau_\xi b,\beta]-B_{n,m}(\tau_\xi a)[ b,\beta]\\
			&\quad+\big(B_{n,m}(\tau_\xi a)-B_{n,m}(a)\big)[b,\beta]\\
			&=T_1(\xi)+T_2(\xi)-T_3(\xi),
		\end{aligned}
	\end{equation}
	where $T_1(\xi)=B_{n,m}(\tau_\xi a)[\tau_\xi b,\tau_\xi\beta-\beta]$ and
	\begin{align*}
		T_2(\xi)&=\sum_{i=1}^nB_{n,m}(\tau_\xi a)[b_1,\ldots,b_{i-1},\tau_\xi b_i-b_i,\tau_\xi b_{i+1},\ldots,\tau_\xi b_n, \beta],\\
		T_3(\xi)&=\sum_{i=1}^{m} B_{n+2,m+1}(\tau_\xi a_1,\ldots, \tau_\xi a_i,a_i,\ldots, a_m)[b,\tau_\xi a_i+a_i, \tau_\xi a_i-a_i, \beta].
	\end{align*}
	
	 Using Lemma~\ref{L:MP0}  and \eqref{critembe}, we have 
	\begin{equation}\label{EST:T1}
		\int_\R\frac{\|T_1(\xi)\|_p}{|\xi|^{s_p}}\, {\rm d} \xi
		\leq C\bigg(\prod_{i=1}^{n} \| b_i'\|_{\infty}\bigg)\int_\R\frac{\| \tau_\xi\beta-\beta\|_p}{|\xi|^{s_p}}\, {\rm d} \xi
		\leq C\|\beta\|_{B^{s_p-1}_{p,1}}\prod_{i=1}^{n} \|b_i\|_{B^{s_p}_{p,1}}.
	\end{equation}
	
 In view of Lemma~\ref{L:MP1a} we get
	\begin{align*}
		\|T_2(\xi)\|_p\leq C\|\beta\|_{ B^{s_p-1}_{p,1}}\sum_{i=1}^n\bigg[\|\tau_\xi b_i'-b_i'\|_{p}
		\prod_{j=1,j\neq i}^n\|b_j\|_{B^{s_p}_{p,1}}\bigg],
	\end{align*}
	hence
	\begin{equation}\label{EST:T2}
		\begin{aligned}
			\int_\R\frac{\|T_2(\xi)\|_p}{|\xi|^{s_p}}\, {\rm d} \xi&\leq C\|\beta\|_{B^{s_p-1}_{p,1}}
			\sum_{i=1}^n \bigg[\bigg(\int_\R\frac{\|\tau_\xi b_i'-b_i'\|_{p}}{|\xi|^{s_p}}\, {\rm d} \xi\bigg)
			\prod_{j=1,j\neq i}^n\|b_j\|_{B^{s_p}_{p,1}}\bigg]\\
			&		\leq C\|\beta\|_{B^{s_p-1}_{p,1}}\prod_{i=1}^{n} \|b_i\|_{B^{s_p}_{p,1}}.
		\end{aligned}
	\end{equation}
The estimate for~$T_3$ is obtained  analogously and is therefore omitted. 
Thus, the claim~\eqref{EST:MP1} follows from~\eqref{EST:T0}-\eqref{EST:T2}. 
	The asserted local Lipschitz continuity property is a straightforward consequence of~\eqref{PR2} and~\eqref{EST:MP1}.
\end{proof}

The next result identifies  a leading-order  part of the linear operator~$h\mapsto B_{n,m}(a)[h, b,\beta]$.
\begin{lemma}\label{L:MP1eta} Let  $n, m\in\mathbb{N}$,  ${a_0\in B^{s_p}_{p,1}(\R)^m}$, ${b_0\in B^{s_p}_{p,1}(\R)^n}$, 
	$\beta_0\in B^{s_p-1}_{p,1}(\R)$, and~${\mu\in(0,1)}$. 
	Then there exist constants $K>0$ and  $\delta\in(0,1)$ such that  for all $h\in B^{s_p}_{p,1}(\R)$ 
	and
	\[a\in 	\overline{\bB}_{B^{s_p}_{p,1}(\mathbb{R})^m}(a_0,\delta),\qquad b\in 	\overline{\bB}_{B^{s_p}_{p,1}(\mathbb{R})^n}(b_0,\delta),\qquad 
	\beta\in 	\overline{\bB}_{B^{s_p-1}_{p,1}(\mathbb{R})}(\beta_0,\delta),\]
	we have
	\begin{equation}\label{EST:MP1eta}
		\|B_{n+1,m}(a)[h,b,\beta]-\beta B_{n,m}(a)[b, h']\|_{B^{s_p-1}_{p,1}}\leq \mu\|h\|_{B^{s_p}_{p,1}}+K\|h\|_{B^{1}_{p,1}}.
	\end{equation}
\end{lemma}
\begin{proof} Set $T[h]:=B_{n+1,m}(a)[h,b,\beta]-\beta B_{n,m}(a)[b, h']$. 
	Then, we infer from~\eqref{embed3}, Lemma~\ref{L:MP0}, and Lemma~\ref{L:MP1a} that
	\begin{equation}\label{CC1}
		\|T[h]\|_p\leq C\|h'\|_p\leq C\|h\|_{B^{1}_{p,1}}.
	\end{equation}
	Hence, for every $\varepsilon\in(0,1)$,
	\begin{equation}\label{CC2}
		\int_\R\frac{\|\tau_\xi T[h]-T[h]\|_p}{|\xi|^{s_p}}\,{\rm d}\xi
		\leq\int_{\{|\xi|<\varepsilon\}}\frac{\|\tau_\xi T[h]-T[h]\|_p}{|\xi|^{s_p}}	\,{\rm d} \xi
		+C \e^{-1/p}\|h\|_{B^{1}_{p,1}}.
	\end{equation}
It thus remains to estimate the integral over	$\{|\xi|<\varepsilon\}$, with $\varepsilon\in(0,1)$  chosen appropriately.
	To this end, we write 
 \[
\tau_\xi T[h]-T[h]=S_1(\xi)+S_2(\xi)+S_3(\xi)+S_4(\xi), \qquad\xi\in\R,
\]
where
	\begin{align*}
		S_1(\xi)&=B_{n+1,m}(a)[h,b,\tau_\xi\beta-\beta]-(\tau_\xi\beta-\beta)B_{n,m}(a)[b,h'],\\
		S_2(\xi)&=B_{n+1,m}(a)[\tau_\xi h-h,b,\tau_\xi\beta]-\tau_\xi\beta B_{n,m}(a)[b,\tau_\xi h'-h'],\\
		S_3(\xi)&=B_{n+1,m}(\tau_\xi a)[\tau_\xi h,\tau_\xi b,\tau_\xi \beta]-B_{n+1,m}(a)[\tau_\xi h,b,\tau_\xi\beta],\\
		S_4(\xi)&=\tau_\xi\beta\big( B_{n,m}(a)[b,\tau_\xi h']- B_{n,m}(\tau_\xi a)[\tau_\xi b,\tau_\xi h']\big).
	\end{align*}
	By Lemma~\ref{L:MP0}, Lemma~\ref{L:MP1},  and~\eqref{critembe} we have
	\[
	\|S_1(\xi)\|_p\leq C \|h\|_{B_{p,1}^{s_p}}\|\tau_\xi\beta-\beta\|_p,\qquad \xi\in\R,
	\]
	and, since $\beta_0\in B_{p,1}^{s_p-1}(\R)$, we may choose $\delta, \e\in(0,1)$ sufficiently small to obtain that
	\begin{equation}\label{T1h}
		\begin{aligned}
&\int_{\{|\xi|<\varepsilon\}}\frac{\|S_1(\xi)\|_p}{|\xi|^{s_p}}	\,{\rm d}\xi	
\leq C \|h\|_{B_{p,1}^{s_p}} \int_{\{|\xi|<\varepsilon\}}\frac{\|\tau_\xi\beta-\beta\|_p}{|\xi|^{s_p}}	\,{\rm d} \xi\\
&\leq C\|h\|_{B_{p,1}^{s_p}}
     \bigg(\|\beta-\beta_0\|_{B^{s_p-1}_{p,1}}+\int_{\{|\xi|<\varepsilon\}}\frac{\|\tau_\xi\beta_0-\beta_0\|_p}{|\xi|^{s_p}}	\,{\rm d} \xi\bigg)
			\leq \frac{\mu}{4}\|h\|_{B_{p,1}^{s_p}}.
		\end{aligned}
	\end{equation}	
Moreover, if $\delta\in(0,1)$ is sufficiently small,  we deduce from Lemma~\ref{L:MP1aeta} that there exists~$K>0$ such that 
	\[
	\|S_2(\xi)\|_p\leq\frac{\mu}{4}\|\tau_\xi h'-h'\|_{p}+K\|\tau_\xi h-h\|_{p},\qquad \xi\in\R,
	\]
	hence
	\begin{equation}\label{T2h} 
		\begin{aligned}
			&\int_{\{|\xi|<\varepsilon\}}\frac{\|S_2(\xi)\|_p}{|\xi|^{s_p}}	\,{\rm d} \xi	
			\leq  	\frac{\mu}{4}\int_{\{|\xi|<\varepsilon\}}\frac{\|\tau_\xi h'-h'\|_{p}}{|\xi|^{s_p}}	\,{\rm d} \xi
			+K\|h\|_{B^{s_p-1}_{p,1}} \\
			&\leq \frac{\mu}{4 } \|h\|_{B^{s_p}_{p,1}}  +K\|h\|_{B^{1}_{p,1}}.
		\end{aligned}
	\end{equation}
	
	Concerning $S_3$, we infer from~\eqref{PR2} that
	\begin{align*}
		S_3(\xi)&=\sum_{i=1}^nB_{n+1,m}(\tau_\xi a)[\tau_\xi h,\tau_\xi b_i-b_i,  b_1,\ldots,  b_{i-1},\tau_\xi b_{i+1},\ldots,\tau_\xi b_n,\tau_\xi\beta]\\
		&\quad-\sum_{i=1}^{m} B_{n+3,m+1}(\tau_\xi a_{1},\ldots, \tau_\xi a_{i},a_i,\ldots, a_{m})
		[ \tau_\xi h,\tau_\xi a_{i}-a_i,  \tau_\xi a_{i}+a_i,   b,\tau_\xi\beta].
	\end{align*} 
	Lemma~\ref{L:MP1a} therefore yields
	\begin{align*}
		\|S_3(\xi)\|_p\leq C\bigg(\sum_{i=1}^n\|\tau_\xi b_i'-b_i'\|_p+ \sum_{i=1}^{m} \|\tau_\xi a_i'-a_i'\|_p\bigg)\|h\|_{B^{s_p}_{p,1}},\qquad \xi\in\R.
	\end{align*} 
Since $\|a-a_0\|_{B^{s_p}_{p,1}}\leq \delta$ and  $\|b-b_0\|_{B^{s_p}_{p,1}}\leq \delta$, we may therefore argue as in the derivation of~\eqref{T1h} to conclude that if $\delta,\e\in(0,1)$ are sufficiently  small, then 
	\begin{equation}\label{T3h}
		\int_{\{|\xi|<\varepsilon\}}\frac{\|S_3(\xi)\|_p}{|\xi|^{s_p}}	\,{\rm d} \xi	 	\leq \frac{\mu}{4}\|h\|_{B_{p,1}^{s_p}}.
	\end{equation}
	
	Finally, by~\eqref{PR2}, we have
	\begin{align*}
		S_4(\xi)&=\tau_\xi\beta\bigg(\sum_{i=1}^{m} B_{n+2,m+1}(\tau_\xi a_{1},\ldots, \tau_\xi a_{i},a_i,\ldots, a_{m}) 
		[ \tau_\xi a_{i}-a_i, \tau_\xi a_{i}+a_i,  b ,\tau_\xi h']\\
		&\hspace{1.5cm}-\sum_{i=1}^{n}B_{n,m}(\tau_\xi a)[\tau_\xi b_i-b_i,  b_1,\ldots, b_{i-1},\tau_\xi b_{i+1},\ldots,\tau_\xi b_n,\tau_\xi h']\bigg).
	\end{align*}
	Lemma~\ref{L:MP1a} then ensures that 
	\begin{align*}
		\|S_4(\xi)\|_p\leq C\bigg(\sum_{i=1}^n\|\tau_\xi b_i'-b_i'\|_p+ \sum_{i=1}^{m} \|\tau_\xi a_i'-a_i'\|_p\bigg)\|h\|_{B^{s_p}_{p,1}},\qquad \xi\in\R, 
	\end{align*} 
	and, similarly as for~\eqref{T3h}, we may choose $\delta,\e\in(0,1)$   sufficiently  small such that
	\begin{equation}\label{T4h}
		\int_{\{|\xi|<\varepsilon\}}\frac{\|S_4(\xi)\|_p}{|\xi|^{s_p}}	\,{\rm d} \xi 	\leq \frac{\mu}{4}\|h\|_{B_{p,1}^{s_p}}.
	\end{equation}
	
	Combining   estimates~\eqref{CC1}-\eqref{T4h}, we obtain~\eqref{EST:MP1eta}.
\end{proof}

We  complement~Lemma~\ref{L:MP1} with the following regularity result regarding the operators~$\mathbb{A}$ and $\mathbb{B}$ introduced in~\eqref{OpA} and~\eqref{OpB}, respectively.
\begin{lemma}\label{L:RMP1} Given $n, m\in\mathbb{N}$, it holds that  
	\begin{equation}\label{regnm}
		\sfB_{n,m}\in {\rm C}^{\infty}\big(B^{s_p}_{p,1}(\R),  \mathcal{L}\big(B^{s_p-1}_{p,1}(\R)\big)\big).
	\end{equation}
	Moreover,
	\begin{equation}\label{regimpAB}
		\bA,\bB\in {\rm C}^{\infty}\big(B^{s_p}_{p,1}(\R),\kL\big(B^{s_p-1}_{p,1}(\R)\big)\big).
	\end{equation}
\end{lemma}
\begin{proof} Assertion~\eqref{regimpAB} follows  from~\eqref{repr},  \eqref{regnm}, 
	and  the algebra property of~$B^{s_p-1}_{p,1}(\R)$.
 Property~\eqref{regnm} follows from Lemma~\ref{L:MP1} by arguing as in~\cite[Lemma~C.4]{MP2021}.
	In particular, the Fr\'echet derivative $\p\sfB_{n,m}$ is given by
	\begin{equation}\label{byit}
	\p\sfB_{n,m}(f)[h]=nB_{n,m}(f^{[m]})[h,f^{[n-1]},\cdot]-2mB_{n+2,m+1}(f^{[m+1]})[h,f^{[n+1]},\cdot]
	\end{equation}
	for $n,m\in\N$  and $f,h\in B^{s_p}_{p,1}(\R)$.
	Since the details are identical, we omit them.
\end{proof}

The next result establishes  resolvent estimates for~$\bA(f)\in\kL\big(B^{s_p-1}_{p,1}(\R)\big)$ with $f\in B^{s_p}_{p,1}(\R)$. 
\begin{prop}\label{P:Inv} 
	Let ${f\in B^{s_p}_{p,1}(\R)}$. Then there is a constant~$C\geq 1$ such that for all~$\lambda\in\R$ with~$|\lambda|\geq 1$ we have
	\begin{align}\label{EST:Linv1}
		C\|(\lambda-\bA(f)) [\beta]\|_{B^{s_p-1}_{p,1}}&\geq \|\beta\|_{B^{s_p-1}_{p,1}},\qquad \beta\in B^{s_p-1}_{p,1}(\R).
	\end{align}
	Moreover, $\lambda-\bA(f)  \in\kL\big(B^{s_p-1}_{p,1}(\R)\big)$   
	is an isomorphism for each~$\lambda\in\R$ with~$|\lambda|\geq 1$.
\end{prop}
\begin{proof}   We first point out that  the coercivity estimate~\eqref{EST:Linv1} together with 
	the method of continuity~\cite[I.Proposition~1.1.1]{Am95} implies the isomorphism property stated above. 
	It thus remains to show~\eqref{EST:Linv1}.
To this end we  use~Theorem~\ref{T:B1} to obtain a constant~$C\geq 1$ such that,
	for all~$\lambda\in\R$ with~$|\lambda|\geq 1$, $\xi\in\R$,  and~$\beta\in L_p(\R)$, we have
	\begin{equation}\label{BE}
		C\|(\lambda-\bA(\tau_\xi f)) [\beta]\|_{p}\geq \|\beta\|_{p}.
	\end{equation}
	Using~\eqref{BE}, we get
	\begin{equation}\label{BE1}
		\begin{aligned}
		&	\int_\R\frac{\|\tau_\xi \beta-\beta\|_p}{|\xi|^{s_p}}\, {\rm d} \xi
			\leq C\int_\R\frac{\|(\lambda-\bA(\tau_\xi f))[\tau_\xi \beta-\beta]\|_p}{|\xi|^{s_p}}\, {\rm d} \xi\\
			&\leq C\int_\R\frac{\|\tau_\xi\big( (\lambda-\bA(f))[\beta]\big)-(\lambda-\bA(f))[\beta]\|_p}{|\xi|^{s_p}}\, {\rm d} \xi
			+C\int_\R\frac{\|(\bA(\tau_\xi f)-\bA(f))[\beta]\|_p}{|\xi|^{s_p}}\, {\rm d} \xi\\
			&\leq C\|(\lambda-\bA(f))[\beta]\|_{B^{s_p-1}_{p,1}}
			+C\int_\R\frac{\|(\bA(\tau_\xi f)-\bA(f))[\beta]\|_p}{|\xi|^{s_p}}\, {\rm d} \xi.
		\end{aligned}
	\end{equation}
	Regarding the last integral term, we fix $\e\in(0,1)$ and show that there exists a constant~$C>0$
		such that, for all $\xi\in\R$ and $\beta\in B^{s_p-1}_{p,1}(\R)$, we have
	\begin{equation}\label{Es:EE}
		\|(\bA(\tau_\xi f)-\bA(f))[\beta]\|_p\leq C\|\beta\|_{p} {\bf 1}_{\{|\xi|\geq \e\}}(\xi)
		+C\|\tau_\xi f'-f'\|_p\|\beta\|_{B^{s_p-1}_{p,1}}{\bf 1}_{\{|\xi|<\e\}}(\xi).
	\end{equation}
	Indeed, for $|\xi|\geq \e$, \eqref{Es:EE} follows from~\eqref{critembe}, \eqref{repr}, and Lemma~\ref{L:MP0}. 
	For  the second part we note from~\eqref{repr} that 
	\[\bA(\tau_\xi f)-\bA(f) = (\tau_\xi f)'\sfB_{0,1}(\tau_\xi f)-f'\sfB_{0,1}(f) - \big(\sfB_{1,1}(\tau_\xi f)- \sfB_{1,1}(f)\big)\]
	and, using~\eqref{PR2}, Lemma~\ref{L:MP1a}, and Lemma~\ref{L:MP1},
	\begin{align*}
		&\|\big(( \tau_\xi f)'\sfB_{0,1}(\tau_\xi f)-f'\sfB_{0,1}(f)\big)[\beta]\|_p\\
		&\leq \|(\tau_\xi  f-f)'\sfB_{0,1}(\tau_\xi f)[\beta]\|_p+\|f'B_{2,2}(\tau_\xi  f,f)[\tau_\xi f-f,\tau_\xi f+f,\beta]\|_p\\
		&\leq \|\tau_\xi f'-f'\|_p\|\sfB_{0,1}(\tau_\xi f)[\beta]\|_\infty +C\|B_{2,2}(\tau_\xi f,f)[\tau_\xi f-f,\tau_\xi f+f,\beta]\|_p\\
		&\leq C\|\tau_\xi f'-f'\|_p\|\beta\|_{B^{s_p-1}_{p,1}},
	\end{align*}
	and similarly
	\begin{align*}
		\|\big( \sfB_{1,1}(\tau_\xi f)- \sfB_{1,1}(f)\big)[\beta]\|_p&\leq C\|\tau_\xi f'-f'\|_p\|\beta\|_{B^{s_p-1}_{p,1}}.
	\end{align*}
This yields~\eqref{Es:EE}. 
Hence,	using \eqref{Es:EE}, we   get
	\begin{align*}
		\int_\R\frac{\|(\bA(\tau_\xi f)-\bA(f))[\beta]\|_p}{|\xi|^{s_p}}\, {\rm d} \xi
		&\leq C\|\beta\|_{B^{s_p-1}_{p,1}}\int_{-\e}^\e\frac{\|\tau_\xi f'-f'\|_p}{|\xi|^{s_p}}\, {\rm d} \xi 
		+C\|\beta\|_{p}\int_{\{|\xi|>\e\}} \frac{1}{|\xi|^{s_p}}\, {\rm d} \xi.
	\end{align*}
	Together with \eqref{BE} and \eqref{BE1} we thus conclude that there exists a constant $C>0$ such that for all $\e\in(0,1)$, $\lambda\in\R$ with~$|\lambda|\geq 1$, and $\beta\in B^{s_p-1}_{p,1}(\R)$ we have
	\[
	\|\beta\|_{B^{s_p-1}_{p,1}}\leq C\Big(\|(\lambda-\bA(f))[\beta]\|_{B^{s_p-1}_{p,1}}+\e^{-1/p}\|\beta\|_{p}
	+ \|\beta\|_{B^{s_p-1}_{p,1}}\int_{-\e}^\e\frac{\|\tau_\xi f'-f'\|_p}{|\xi|^{s_p}}\, {\rm d}\xi \Big).
	\]
	Since~${f\in B^{s_p}_{p,1}(\R)}$,  we may choose $\e\in(0,1)$ so small that  the constant multiplying the norm~$\|\beta\|_{B^{s_p-1}_{p,1}}$  on the 
	right-hand side of this estimate is less than $1/2$.
	Hence, this term can be absorbed  into the left-hand side, and estimate~\eqref{EST:Linv1} then follows from  another application of~\eqref{BE}. 
\end{proof}

We conclude this section by deriving resolvent estimates for~$\bA(f)\in\kL\big(W^1_p(\R)\big)$ under the assumption that~${f\in W^2_p(\R)}$. 
\begin{prop}\label{P:Invw1} 
	Let ${f\in W^2_p(\R)}$. Then there is a constant~$C\geq 1$ such that for all~$\lambda\in\R$ with~$|\lambda|\geq 1$ we have
	\begin{align}\label{EST:Linv1w1}
		C\|(\lambda-\bA(f)) [\beta]\|_{W^1_p}&\geq \|\beta\|_{W^1_p},\qquad \beta\in W^1_p(\R).
	\end{align}
	Moreover, $\lambda-\bA(f)  \in\kL\big(W^1_p(\R)\big)$   
	is an isomorphism for each~$\lambda\in\R$ with~$|\lambda|\geq 1$.
\end{prop}
\begin{proof} Given ${f\in W^2_p(\R)}$,  $\beta\in W^1_p(\R)$, and~$n,m\in\N$, it follows from \cite[Lemma 2.2]{MM23} 
	that~$\sfB_{n,m}(f)[\beta]\in W^1_p(\R)$, with
	\begin{equation}\label{forderbnm}
	\begin{aligned}
	(\sfB_{n,m}(f)[\beta])'&=\sfB_{n,m}(f)[\beta']+nB_{n,m}(f^{[m]})[f',f^{[n-1]},\beta]\\
	&\quad-2m B_{n+2,m+1}(f^{[m+1]})[f',f^{[n+1]},\beta].
	\end{aligned}
	\end{equation}
Recalling~\eqref{repr}, we therefore obtain $\bA(f)[\beta]\in W^1_p(\R)$ with 
		\begin{align*}
			(\bA(f)[\beta])'-\bA(f)[\beta']&=f''\sfB_{0,1}(f)[\beta]-2f' B_{2,2}(f^{[2]})[f',f,\beta]- B_{1,1}(f)[f',\beta]\\
			&\quad+2 B_{3,2}(f^{[2]})[f',f^{[2]},\beta].
		\end{align*}
Consequently,	Lemma~\ref{L:MP1a} and~Lemma~\ref{L:MP1} ensure  that there exists a constant  $C\geq 1$ such that
	\[
	\|	(\bA(f)[\beta])'-\bA(f)[\beta']\|_p\leq C\|\beta\|_{B^{s_p-1}_{p,1}},\qquad \beta\in W^1_p(\R).
	\]
Combining this estimate with~\eqref{BE} and  making $C$ larger, if necessary, we obtain
	\begin{align*}
	\|(\lambda-\bA(f)) [\beta]\|_{W^1_p}&\geq C(	\|(\lambda-\bA(f)) [\beta]\|_p+	\|((\lambda-\bA(f)) [\beta])'\|_p)\\
	&\geq C(	\|(\lambda-\bA(f)) [\beta]\|_p+	\|(\lambda-\bA(f)) [\beta']\|_p-\|\beta\|_{B^{s_p-1}_{p,1}})\\
	&\geq C(\|\beta\|_{W^1_p}-\|\beta\|_{B^{s_p-1}_{p,1}})
	\end{align*}
	for  all   $\lambda\in\R$ with~$|\lambda|\geq 1$ and  $\beta\in W^1_p(\R)$. 
	Since $(L_p(\R), W^1_p(\R))_{1/p,1}= B^{s_p-1}_{p,1}(\R)$, see~\cite[Remark~2.4.2.4]{Tr78}, estimate~\eqref{EST:Linv1w1} follows from the preceding inequality, Young's inequality, and~\eqref{BE}.
Finally, the asserted isomorphism property follows from the method of continuity, cf.~\cite[I.Proposition~1.1.1]{Am95}, and~\eqref{EST:Linv1w1}.
	\end{proof}

\section{Reformulation, parabolicity, and well-posedness of the Muskat problem}\label{Sec:3}
In this section we first use Proposition~\ref{P:Inv} to reformulate the Muskat problem~\eqref{P} 
as a fully nonlinear and nonlocal problem involving only the interface function $f$, see~\eqref{P:f}. 
We then prove that~\eqref{P:f} is parabolic in the open subset of $B^{s_p}_{p,1}(\R)$  
determined by the Rayleigh-Taylor condition, see Corollary~\ref{C:GPR}. 
Establishing this property in the critical regularity setting considered herein is a delicate matter. 
The argument is based on the perturbation result  of Proposition~\ref{Prop:PR} 
and the uniform generator property proved in Proposition~\ref{P:GPR}.
The section  concludes with the proof of our main result, Theorem~\ref{MT1}.
Herein, $p\in(1,\infty)$ is again arbitrary and  $s_p=1+1/p\in(1,2)$.

 Recalling that $\sfa\in(-1,1)$, Proposition~\ref{P:Inv}, ensures that the equation
\begin{equation}\label{eq:bf}
	(1+\sfa \bA(f))[\beta]=f'
\end{equation}
has, for each $f\in B^{s_p}_{p,1}(\R)$, a unique solution
$\beta=\beta(f)\in B^{s_p-1}_{p,1}(\R)$.
Moreover, Lemma~\ref{L:RMP1} and the analyticity of the inversion map on the set of invertible bounded operators yield
\begin{equation}\label{regbm}
	[f\mapsto\beta(f)]\in {\rm C}^{\infty}\big(B^{s_p}_{p,1}(\R),B^{s_p-1}_{p,1}(\R)\big).
\end{equation}
Thus, the Muskat problem~\eqref{P} can be reformulated as the autonomous evolution problem
\begin{equation}\label{P:f}
	\frac{{\rm d}f}{{\rm d}t}=\Phi(f),\quad t\geq0,
	\qquad f(0)=f_0,
\end{equation}
where the evolution operator is defined by
\begin{equation}\label{Phi(f)}
	\Phi(f):=-\bB(f)[\beta(f)],\qquad f\in B^{s_p}_{p,1}(\R).
\end{equation}
Note that Lemma~\ref{L:RMP1} and~\eqref{regbm} imply that
\begin{equation}\label{regPhi}
	\Phi\in {\rm C}^{\infty}\big(B^{s_p}_{p,1}(\R),B^{s_p-1}_{p,1}(\R)\big).
\end{equation}

 Due to $\Phi(0)=0$ and~\eqref{regPhi}, the set
\[
\cO_p:=\big\{f\in B^{s_p}_{p,1}(\mathbb{R})\,:\, 1+\sfa\Phi(f)>0\big\}
\]
is a nonempty open subset of $B^{s_p}_{p,1}(\R)$.
Moreover, this set coincides with the class of interface functions satisfying the Rayleigh-Taylor condition, see, e.g.,~\cite{AM22,MBV18}.
Our next goal is to prove that  the Muskat problem~\eqref{P:f} is parabolic in~$\cO_p$, see Corollary~\ref{C:GPR}. 
More precisely, we show  that, for each $f_0\in\cO_p$, the Fr\'echet derivative $\partial\Phi(f_0)$  belongs 
to~${\mathcal{H} \big(B^{s_p}_{p,1}(\R),B^{s_p-1}_{p,1}(\R)\big)}$.
This  requires several preparatory results that will be developed later in this section and in Appendix~\ref{Sec:A}.
 We point out that, compared to other approaches~\cite{MBV18, ES97, AM22}, the critical framework considered herein provides only
   borderline regularity for $f_0\in\cO_p$. To overcome this difficulty, we combine the perturbation result Proposition~\ref{Prop:PR}
with a  uniform  generator property for~$f\in\cO_p\cap W^2_p(\R)$ sufficiently close to $f_0$ in $B^{s_p}_{p,1}(\R)$, see Proposition~\ref{P:GPR}. 
A similar strategy, albeit in a non-critical scaling-invariant setting, was employed in~\cite{EMW18}.
\begin{prop}\label{P:GPR} Let $f_0\in\cO_p$ be fixed.
	Then there exist $\delta\in(0,1)$ and $\kappa\geq 1$ such that for each $f\in W^2_p(\R)\cap\overline\bB_{B^{s_p}_{p,1}(\R)}(f_0,\delta)\subset\cO_p$ there is~${\omega(f)>0}$ with 
	\[
	\p\Phi(f)\in\mathcal{H}\big(B^{s_p}_{p,1}(\R),B^{s_p-1}_{p,1}(\R);\kappa,\omega(f)\big).
	\] 
\end{prop}

  Proposition~\ref{P:GPR} is the cornerstone of our analysis. We postpone its technical proof 
   to the second part of this section and rather continue with the proof of Theorem~\ref{MT1}.

Since~$f_0$ clearly belongs to the closure of $W^2_p(\R)\cap\overline\bB_{B^{s_p}_{p,1}}(f_0,\delta)$ in $B^{s_p}_{p,1}(\R)$,
  Proposition~\ref{P:GPR} together with  
Proposition~\ref{Prop:PR}  yields the desired generator result for  $f_0\in\cO_p$:
\begin{cor}\label{C:GPR} 
	For each $f_0\in\cO_p$, the Fr\'echet derivative $\partial\Phi(f_0)$ generates a strongly continuous and analytic semigroup on~$B^{s_p-1}_{p,1}(\R)$.
\end{cor}
\begin{proof}
	Set $F:=E_1:=B^{s_p}_{p,1}(\R)$, $E_0:=B^{s_p-1}_{p,1}(\R)$, and~$D:=W^2_p(\R)\cap\overline\bB_{B^{s_p}_{p,1}}(f_0,\delta)$, where the constant~${\delta\in(0,1)}$ is provided by Proposition~\ref{P:GPR}. 
Then
\[
\p\Phi:\bar D=\overline\bB_{B^{s_p}_{p,1}}(f_0,\delta) \to\kL\big(B^{s_p}_{p,1}(\R),B^{s_p-1}_{p,1}(\R)\big)
\]
is continuous, in fact smooth, by~\eqref{regPhi}. The assertion now follows from  Proposition~\ref{Prop:PR}.
\end{proof}

With Corollary~\ref{C:GPR} at hand, Theorem~\ref{MT1} readily follows from the theory for fully nonlinear problems developed in~\cite{L95}:

\begin{proof}[Proof of Theorem~\ref{MT1}] Fix $\alpha\in(0,1)$. 
Recalling \eqref{regPhi} and Corollary~\ref{C:GPR}, all assumptions of~\cite[Theorem 8.1.1]{L95} are  satisfied in the context of the autonomous evolution problem~\eqref{P:f}.
Hence, for each $f_0\in\cO_p$, there exists a unique classical solution $f=f(\cdot;f_0)$ to \eqref{P:f} on a time interval $[0,T]$ with $T>0$ such that 
\begin{equation*} 
	f=f(\cdot;f_0)\in {\rm C}\big([0,T], B^{s_p}_{p,1}(\R)\big)\cap {\rm C}^\alpha_\alpha((0,T], B^{s_p}_{p,1}(\R))
	 \cap {\rm C}^1\big([0,T], B^{s_p-1}_{p,1}(\R)\big),
\end{equation*}
which is unique within the class of functions
\[
\bigcup_{\gamma\in(0,1)}\Big({\rm C}\big([0,T], B^{s_p}_{p,1}(\R)\big)\cap {\rm C}^\gamma_\gamma((0,T], B^{s_p}_{p,1}(\R))
\cap {\rm C}^1\big([0,T], B^{s_p-1}_{p,1}(\R)\big)\Big).
\]
This solution can be extended to a maximal solution which enjoys the regularity properties stated in Theorem~\ref{MT1}, see \cite[Section 8.2]{L95}.  
Moreover, the solution depends continuously on the initial data by \cite[Proposition 8.2.3]{L95}, 
and the semiflow generated by \eqref{P:f} 
is smooth  on the open set $\{(t,f_0)\in (0,\infty)\times\cO_p\,:\, 0<t<t^+(f_0)\}$ by \cite[Corollary 8.3.8]{L95}. 
This completes the proof of Theorem~\ref{MT1}. 
\end{proof}

We are left  to prove the generator result of Proposition~\ref{P:GPR}, which is the main goal of the remainder of this section.

\subsection*{Proof of the generator result} To this end, we first compute the Fr\'echet derivative $\p\Phi(f)$ for~$f\in\cO_p$. 
To simplify notation, we set
\begin{equation}\label{defb}
	\beta:=\beta(f)\in B^{s_p-1}_{p,1}(\R).
\end{equation}
Then we infer from \eqref{Phi(f)} that
\begin{equation}\label{der:Phi}
	\p\Phi(f)[h]=-\p\bB(f)[h][\beta]-\bB(f)[\p\beta(f)[h]],\qquad h\in B^{s_p}_{p,1}(\R),
\end{equation}
where $\p\beta(f)[h]\in B^{s_p-1}_{p,1}(\R)$ satisfies, in view of \eqref{eq:bf},
\begin{equation}\label{eq:bf'}
	(1+\sfa \bA(f))[\p\beta(f)[h]]=h'-\sfa \p\bA(f)[h][\beta].
\end{equation}
Combining~~\eqref{repr} and~\eqref{byit}, we obtain for $h\in B^{s_p}_{p,1}(\R)$ that
\begin{equation}\label{derA}
	\p\bA(f)[h]=h'\sfB_{0,1}(f)-2f'B_{2,2}(f^{[2]})[h,f,\cdot]-B_{1,1}(f)[h,\cdot]+2B_{3,2}(f^{[2]})[h,f^{[2]},\cdot]
\end{equation}
and
\begin{equation}\label{derB}
	\p\bB(f)[h]=-2B_{2,2}(f^{[2]})[h,f,\cdot]+h'\sfB_{1,1}(f)+f'B_{1,1}(f)[h,\cdot]-2f'B_{3,2}(f^{[2]})[h,f^{[2]},\cdot].
\end{equation}

We next consider the continuous path $\Psi:[0,1]\to\kL\big(B^{s_p}_{p,1}(\R),B^{s_p-1}_{p,1}(\R)\big)$ defined by
\begin{equation}\label{defpsi}
	\Psi(\tau):=\tau\p\Phi(f)-(1-\tau)(1+\sfa\Phi(f))\sfH\circ\frac{{\rm d}}{{\rm d}x} 
\end{equation}
which connects $\Psi(1)=\p\Phi(f)$ to
\begin{equation*}
	\Psi(0):=-(1+\sfa\Phi(f))\sfH\circ\frac{{\rm d}}{{\rm d}x}.
\end{equation*}
 Since $f\in\cO_p$, the coefficient function $1+\sfa\Phi(f)$ is positive. 
 Moreover, since the Hilbert transform~$\sfH$ is the Fourier multiplier with symbol $\xi\mapsto-i\,{\rm sign}(\xi)$, $\xi\in\R$, 
 the Fourier multiplier $\sfH\circ \big({\rm d}/{\rm d}x\big)$ has  symbol  $\xi\mapsto|\xi|$, $\xi\in\R$.

The key step in the proof of Proposition~\ref{P:GPR} is  Proposition~\ref{P:Loc}, where we localize the operator $\Psi(\tau)$ for~$\tau\in[0,1]$. 
To this end, we introduce, for each $\e\in(0,1)$, the notion of an~$\e$-localization family, which is a set 
\[
\{(\pi_j^\varepsilon, x_j^\e)\,:\, 0\leq j\leq  \sf{p}(\e)\}\subset   {\rm C}^{\infty}(\R,[0,1]) 
\times\R\qquad\text{with}\qquad\mbox{ $\displaystyle\sum_{j=0}^{\sf{p}(\e)} \pi_j^\varepsilon=1$ in $\R$,} 
\]
where $\sf{p}(\e)\in\mathbb{N} $ sufficiently large, $x_0^\e=0$,  $x_j^\e\in[-\e^{-1},\e^{-1}]$, $1\leq j\leq \sf{p}(\e)$,   
\begin{align*}
	\supp \pi_0^\varepsilon  =\{|x|\geq \e^{-1}\}
	\qquad\text{and}\qquad \supp \pi_j^\varepsilon =\{|x-x_j^\e|\leq \e\},\quad 1\leq j\leq \sf{p}(\e).
\end{align*} 
With each $\varepsilon$-localization family we associate 
 a set~${\{\chi_j^\varepsilon\,:\, 0\leq j\leq \sf{p}(\e)\}\subset{\rm C}^\infty(\R,[0,1])}$  
with
\begin{equation}\label{chije}
	\chi_j^\varepsilon\pi_j^\e=\pi_j^\e,\quad  \supp \chi_0^\varepsilon=\{|x|\geq \e^{-1}-\e\},\quad 
	\supp \chi_j^\varepsilon=\{|x-x_j^\e|\leq 2\e\},\,\, 1\leq j\leq  \sf{p}(\e).
\end{equation}

Since $\{\pi_j^\e\,:\, 0\leq j\leq \sf{p}(\e)\}$ is a smooth partition of unity,  for each $s\in\R$ and $\e\in (0,1)$ there exists a constant $C=C(\e,s)\geq 1$ such that
\begin{align}\label{eqnorm}
	C^{-1}\|f\|_{B^{s}_{p,1}} \leq \sum_{j=0}^{ \sf{p}(\e)}\|\pi_j^\varepsilon f\|_{B^{s}_{p,1}}\leq C\|f\|_{B^{s}_{p,1}},\qquad  f\in B^{s}_{p,1}(\R).
\end{align}

Using these localization families, 
we can now localize the operators $\Psi(\tau)$, $\tau\in[0,1]$, by means of suitable Fourier multipliers.
\begin{prop}\label{P:Loc} 
	Let~$f_0\in\cO_p$ and $\mu\in(0,1)$ be given. 
	Then there are constants~${\delta,\e_0\in(0,1)}$ such that, for each $\e\in(0,\e_0)$ and  $f\in W^2_p(\R)\cap\ov\bB_{B^{s_p}_{p,1}(\R)}(f_0,\delta)$, there exists  a constant~$K>0$ and, for~$0\leq j\leq \sf{p}(\e)$ and~$\tau\in[0,1]$, there are bounded operators~$\bA_{j,\tau}\in\kL\big(B^{s_p}_{p,1}(\R),B^{s_p-1}_{p,1}(\R)\big)$ with 
	\begin{equation}\label{D1}
		\|\pi_j^\e \Psi(\tau) [h]-\bA_{j,\tau}[\pi^\e_jh]\|_{B^{s_p-1}_{p,1}}\leq \mu \|\pi_j^\e h\|_{B^{s_p}_{p,1}}+K\|  h\|_{B^{\spsq}_{p,1}}\,, \qquad h\in B^{s_p}_{p,1}(\mathbb{R}).
	\end{equation} 
	The operators $\bA_{j,\tau}$ are defined by
	\begin{align*} 
		\bA_{j,\tau }:=- \alpha_\tau(x_j^\e)\,\sfH\circ\frac{{\rm d}}{{\rm d}x} + \gamma_\tau ( x_j^\e)\,\frac{{\rm d}}{{\rm d}x}, \quad 1\leq j\leq \sf{p}(\e), \qquad\bA_{0,\tau}:= - \sfH\circ\frac{{\rm d}}{{\rm d}x},
	\end{align*}
	with functions $\alpha_\tau,\gamma_\tau:\R\to\R$ given by 
	\begin{align}\label{alga}
		\alpha_\tau:=\Big(1-\tau\frac{f'^2}{1+f'^2}\Big)(1+\sfa\Phi(f)), \qquad  \gamma_\tau:=\tau\Big( \frac{\sfa\beta}{1+f'^2}-\sfB_{1,1}(f)[\beta]\Big).   
	\end{align}
\end{prop}

  The proof of Proposition~\ref{P:Loc} is based on    several auxiliary results,  in particular on the localization results for the singular integral operators
 \[
 h\mapsto f'^{k}\sfB_{n,m}(f)[h]\qquad\text{and}\qquad h\mapsto f'^{k}B_{n+1,m}(f^{[m]})[h,f^{[n]}, \beta], 
 \]
 with $n,m\in\N$ and $k\in\{0,1\}$, and for  multiplication operators $h\mapsto ah$ stated in Proposition~\ref{P:LOC},  Lemma~\ref{L:LOC}, Corollary~\ref{C:LOC}, and Lemma~\ref{L:LOCNON} below. 
 The corresponding localization estimates are uniform with respect to $f$, $\beta$, and $a$ in sufficiently small closed balls centered at fixed (arbitrary) functions~$f_0\in B^{s_p}_{p,1}(\R)$ and~$\beta_0,a_0\in B^{s_p-1}_{p,1}(\R)$, respectively,
 where in some cases we additionally require $f\in W^2_p(\R)$ and $\beta,a\in W^1_p(\R)$.
 The proofs of these localization results are postponed to Appendix~\ref{Sec:A}.

We begin by localizing the operators  $h\mapsto f'^{k}\sfB_{n,m}(f)[h]$ in the case~${k=0}$.
 \begin{prop}\label{P:LOC}
 	Let $n,m\in\mathbb{N}$, $f_0\in B^{s_p}_{p,1}(\R)$, and $\mu\in(0,1)$. 
 	Then  there exist constants~${\delta,\e_0\in(0,1)}$ and, for each $\e\in(0,\e_0)$, there exists a constant~$K>0$ such  that for
 	all~$0\leq j\leq \sf{p}(\e)$, $f\in\overline\bB_{B^{s_p}_{p,1}(\R)}(f_0,\delta)$, and~$h\in B^{s_p-1}_{p,1}(\R)$ we have
 	\begin{equation}\label{EST:Loc}
 		\|R_{n,m}^{j,\e}[h]\|_{B^{s_p-1}_{p,1}}
 		\leq\mu\|\pi_j^\e h\|_{B^{s_p-1}_{p,1}}	+K\|h\|_p,
 	\end{equation}
 	where
 	\begin{equation}\label{def:RJ}
 		R_{n,m}^{j,\e}[h]
 		:=
 		\left\{
 		\begin{array}{llll}
 			\pi_j^\e \sfB_{n,m}(f)[h]
 			-\cfrac{f'^n}{(1+f'^2)^m}(x_j^\e)\,\sfH[\pi_j^\e h]&,&\text{if $1\leq j\leq \sf{p}(\e)$},\\
 			\pi_0^\e \sfB_{n,m}(f)[h] &,&\text{if  $j=0$ and $n\geq 1$},\\
 			\pi_0^\e \sfB_{0,m}(f)[h]-\sfH[\pi_0^\e h]&,&\text{if  $j=n=0$}.
 		\end{array}
 		\right.
 	\end{equation}
 \end{prop}
 
 Based on Lemma~\ref{L:pm}, we now state a localized product estimate that will be
 essential also for extending Proposition~\ref{P:LOC} in Corollary~\ref{C:LOC} and for proving Lemma~\ref{L:LOCNON}.
 \begin{lemma}\label{L:LOC}
 	Let  $a_0\in B^{s_p-1}_{p,1}(\R)$ and $\mu\in(0,1)$. Then there exist constants~$\delta,\e_0\in(0,1)$ and, for each~${\e\in(0,\e_0)}$, 
 	there exists~$K>0$ such that for all $a\in W^1_p(\R)\cap \overline\bB_{B^{s_p-1}_{p,1}(\R)} (a_0,\delta)$ 
 	and~$h\in B^{s_p-1}_{p,1}(\R)$  we have
 	\begin{equation}\label{EST:LLoc1}
 		\|\pi_j^\e(a-a(x_j^\e)) h\|_{B^{s_p-1}_{p,1}}
 		\leq\mu \|\pi_j^\e h\|_{B^{s_p-1}_{p,1}}	+K\|a\|_{W^1_p}\|h\|_{B^{\spsq-1}_{p,1}},\qquad 1\leq j\leq \sf{p}(\e),
 	\end{equation}
 	and 
 	\begin{equation}\label{EST:LLoc2}
 		\|\pi_0^\e ah\|_{B^{s_p-1}_{p,1}}\leq\mu\|\pi_0^\e h\|_{B^{s_p-1}_{p,1}}	+K\|a\|_{W^1_p}\|h\|_{B^{\spsq-1}_{p,1}}.
 	\end{equation}
 \end{lemma}
 
The next corollary extends Proposition~\ref{P:LOC} and provides in particular the localization of the operators $h\mapsto f'^{k}\sfB_{n,m}(f)[h]$ for $k=0$ and $k=1$.
 \begin{cor}\label{C:LOC}
 	Let $n,m\in\mathbb{N}$, $f_0\in B^{s_p}_{p,1}(\R)$,   $a_0,b_0\in B^{s_p-1}_{p,1}(\R)$, and $\mu\in(0,1)$. 
 	Then there exist constants $\delta,\e_0\in(0,1)$ and, for each $\e\in(0,\e_0)$ and  $(a,b)\neq(1,1)$ with
 	\[ 
 	\text{$a\in \big(W^1_p(\R)\cap \ov\bB_{B^{s_p-1}_{p,1}(\R)}(a_0,\delta)\big)\cup\{1\}$ \qquad\text{and}\qquad $b\in \big(W^1_p(\R)\cap \ov\bB_{B^{s_p-1}_{p,1}(\R)}(b_0,\delta)\big)\cup\{1\}$},
 	\] there is~$K>0$ such that for all 
 	$0\leq j\leq \sf{p}(\e)$, $f\in \overline\bB_{B^{s_p}_{p,1}(\R)}(f_0,\delta)$,   and~$h\in B^{s_p-1}_{p,1}(\R)$ we have
 	\begin{equation}\label{EST:Loc2}
 		\|\tilde R_{n,m}^{j,\e}[h]\|_{B^{s_p-1}_{p,1}}		\leq\mu \|\pi_j^\e h\|_{B^{s_p-1}_{p,1}}	+K\|h\|_{B^{\spsq-1}_{p,1}},
 	\end{equation}
 	where 
 	\begin{equation*}
 		\tilde R_{n,m}^{j,\e}[h]
 		:=
 		\left\{
 		\begin{array}{llll}
 			\pi_j^\e a\sfB_{n,m}(f)[bh]
 			-\cfrac{abf'^n}{(1+f'^2)^m}(x_j^\e)\,\sfH[\pi_j^\e h]&,&\text{if $1\leq j\leq \sf{p}(\e)$},\\
 			\pi_0^\e a\sfB_{n,m}(f)[bh] &,&\text{if  $j=0$}.
 		\end{array}
 		\right.
 	\end{equation*}
 \end{cor}

In the same spirit as Corollary~\ref{C:LOC}, the next lemma localizes 
 	in particular the singular integral operators~$h\mapsto f'^{k}B_{n+1,m}(f^{[m]})[h,f^{[n]},\beta]$ for $k=0$ and $k=1$.
 \begin{lemma}\label{L:LOCNON}
 	Let  $n,m\in\N$, $f_0\in B^{s_p}_{p,1}(\R)$,   $a_0,\beta_0\in B^{s_p-1}_{p,1}(\R)$, and $\mu\in(0,1)$. 
 	Then there exist constants $\delta,\e_0\in(0,1)$ and,  for each~${\e\in(0,\e_0)}$, 
 	$	a\in  \big(W^1_p(\R)\cap \overline\bB_{B^{s_p-1}_{p,1}(\R)} (a_0,\delta)\big)\cup\{1\}$,  
 	\[f\in W^2_p(\R)\cap \overline\bB_{B^{s_p}_{p,1}(\R)}(f_0,\delta),\qquad\text{and}\qquad  \beta\in  W^1_p(\R)\cap \overline\bB_{B^{s_p-1}_{p,1}(\R)} (\beta_0,\delta),\] 
 	there exists a constant~$K>0$ such that for all~$h\in B^{s_p}_{p,1}(\R)$ we have
 	\begin{equation}\label{EST:LLLL1} 
 		\begin{aligned}
 			&\Big\|\pi_j^\e aB_{n+1,m}(f^{[m]})[h,f^{[n]},\beta]
 			-\frac{a\beta f'^{n}}{(1+f'^2)^m}(x_j^\e)\sfH[(\pi_j^\e h)']\Big\|_{B^{s_p-1}_{p,1}}\\
 			&\leq\mu \|\pi_j^\e h\|_{B^{s_p}_{p,1}}	+K\|h\|_{B^{\spsq}_{p,1}},\qquad 1\leq j\leq \sf{p}(\e),
 		\end{aligned}
 	\end{equation}
 	and 
 	\begin{equation}\label{EST:LLLL2}
 		\|\pi_0^\e a B_{n+1,m}(f^{[m]})[h,f^{[n]},\beta]\|_{B^{s_p-1}_{p,1}}
 		\leq\mu\|\pi_0^\e h\|_{B^{s_p}_{p,1}}	+K\|h\|_{B^{\spsq}_{p,1}}.
 	\end{equation}
 \end{lemma}
 
Before proving Proposition~\ref{P:Loc}, we first localize the Fr\'echet derivative
$\p\beta(f)$ in Lemma~\ref{L:PR1a} below. Its proof relies on the following
uniform estimates.
\begin{lemma}\label{L:PR1}  Let $f_0\in\cO_p$. Then  there exists a constant~$C\geq1$ such that  for all sufficiently small~$\delta\in(0,1)$ and all~$f\in\ov\bB_{B^{s_p}_{p,1}(\R)}(f_0,\delta)\subset \cO_p$ we have
		\begin{equation}\label{esti0}
			\begin{aligned}
			&C^{-1}\leq 1+\sfa\Phi(f)\leq C,&& \|\beta(f)-\beta(f_0)\|_{B^{s_p-1}_{p,1}}\leq C\delta,\\
			 &\|(1+\sfa\bA(f))^{-1}\|_{\kL(B^{s_p-1}_{p,1}(\R))}\leq C,&&\|\p\beta(f)\|_{\kL(B^{s_p}_{p,1}(\R),B^{s_p-1}_{p,1}(\R))}\leq C,
			\end{aligned}
		\end{equation}
			as well as
		\begin{equation}\label{esti}
			\|\p\beta(f)\|_{\kL(W^1_p(\R), L_p(\R))}+  \|\p\beta(f)\|_{\kL(B^{\spsq}_{p,1}(\R), B^{\spsq-1}_{p,1}(\R))}\leq C.
		\end{equation}
\end{lemma}
\begin{proof} Choosing $\delta\in(0,1)$ sufficiently small, we obtain~\eqref{esti0}  from~\eqref{regimpAB}, \eqref{regbm}, \eqref{regPhi},     Proposition~\ref{P:Inv}, and the fact that $f_0\in\cO_p$.   
	In order to prove~\eqref{esti}, we first note that \eqref{BE} together  with the method of continuity ensures that~$1+\sfa\bA(f)\in\kL(L_p(\R))$ is an isomorphism  
	 for all~$f\in \cO_p$.
	  Enlarging $C\geq 1$ and making $\delta\in(0,1)$ smaller, if necessary, Lemma~\ref{L:MP0} ensures that 
	\begin{equation}\label{bddinva}
		\|(1+\sfa\bA(f))^{-1}\|_{\kL(L_p(\R))}\leq C,\qquad f\in\ov\bB_{B^{s_p}_{p,1}(\R)}(f_0,\delta).
	\end{equation} 
	The estimate for the norm of $\p\beta(f)\in\kL(W^1_p(\R), L_p(\R))$ follows  from~\eqref{eq:bf'} and~\eqref{bddinva}.
	Indeed,
	\begin{align*}
		\|\partial\beta(f)[h]\|_{p}\leq C\big(\|h'\|_p+\|\partial\bA(f)[h][\beta]\|_p\big) \leq C\|h\|_{W^1_p},
	\end{align*}
	where the term $\partial\bA(f)[h][\beta]$ is estimated using Lemma~\ref{L:MP1a}, Lemma~\ref{L:MP1}, and~\eqref{derA}.
The   estimate for the second term on the left of~\eqref{esti} is obtained from the estimate for the previous one and the last estimate in~\eqref{esti0}, using  real interpolation, see \cite[Theorem~2.4.2.2]{Tr78}.
\end{proof}

The next result provides,  in particular, the localization  of the Fr\'echet derivative $\p\beta(f)$.
\begin{lemma}\label{L:PR1a}  Let~$f_0\in\cO_p$. Then, for  sufficiently small  $\delta\in(0,1)$, the following hold:
		\begin{itemize}
		\item[({\rm i})]  There exists  $C_0\geq1$ and, for each  $\e\in(0,1)$, there exists a constant~${K>0}$ such that for all $0\leq j\leq \sf{p}(\e)$, $f\in\ov\bB_{B^{s_p}_{p,1}(\R)}(f_0,\delta)$, and $h\in B^{s_p}_{p,1}(\R)$ we have 
		\begin{equation}\label{unifbeta}
			\|\pi_j^\e\p\beta(f)[h]\|_{B^{s_p-1}_{p,1}}\leq C_0\|\pi_j^\e h\|_{B^{s_p}_{p,1}}+K\| h\|_{B^{1}_{p,1}}.
		\end{equation} 
		\item[({\rm ii})]	Fix $\mu\in(0,1)$. Then there exists $\e_0\in(0,1)$ and, for each  $f\in W^2_p(\R)\cap\ov\bB_{B^{s_p}_{p,1}(\R)}(f_0,\delta)$ and~$\e\in(0,\e_0)$, there exists  a constant $K>0$ such that for all   $h\in B^{s_p}_{p,1}(\R)$ we have 
		\begin{subequations}\label{locfbeta}
			\begin{equation}\label{locfbeta:1}
				\begin{aligned}
					&\Big\|\pi_j^\e\p\beta(f)[h]-(\pi_j^\e h)'+\sfa\sfB_{0,1}(f)[\beta](x_j^\e)(\pi_j^\e h)'
					-\mfrac{\sfa\beta}{ 1+f'^2 }(x_j^\e)\sfH[(\pi_j^\e h)']\Big\|_{B^{s_p-1}_{p,1}}\\
					&\leq \mu\|\pi_j^\e h\|_{B^{s_p}_{p,1}}+K\| h\|_{B^{\spsq}_{p,1}},\qquad 1\leq j\leq \sf{p}(\e),
				\end{aligned}
			\end{equation} 
			where $\beta=\beta(f)$, and
			\begin{equation}\label{locfbeta:2}
				\|\pi_0^\e\p\beta(f)[h]-(\pi_0^\e h)'\|_{B^{s_p-1}_{p,1}}
				\leq \mu\|\pi_0^\e h\|_{B^{s_p}_{p,1}}+K\| h\|_{B^{\spsq}_{p,1}}.
			\end{equation} 
		\end{subequations}
	\end{itemize}
\end{lemma}
\begin{proof} 	To prove (i), let  the constants $C\geq1$ and $\delta\in(0,1)$  be chosen such that \eqref{esti0}-\eqref{esti} hold.   
	Let further $\e\in(0,1)$.
	Given~$f\in\ov\bB_{B^{s_p}_{p,1}(\R)}(f_0,\delta)$ and  $h\in B^{s_p}_{p,1}(\R)$,  we multiply~\eqref{eq:bf'} by~$\pi_j^\e$, $0\leq j\leq \sf{p}(\e)$,  to arrive at
	\begin{equation}\label{idii}
		(1+\sfa \bA(f))[\pi_j^\e\p\beta(f)[h]]=\pi_j^\e h'-\sfa \llbracket \pi_j^\e, \bA(f) \rrbracket[\p\beta(f)[h]]-\sfa  \pi_j^\e\p\bA(f)[h] [\beta].
	\end{equation}
	By \eqref{esti0}, we have, since $|\sfa|<1$,
	\begin{equation*} 
		\|\pi_j^\e\p\beta(f)[h]\|_{B^{s_p-1}_{p,1}}\leq C\Big(\|\pi_j^\e h'\|_{B^{s_p-1}_{p,1}}+\|\llbracket \pi_j^\e, \bA(f) \rrbracket[\p\beta(f)[h]]\|_{B^{s_p-1}_{p,1}}
		+\|\pi_j^\e\p\bA(f)[h] [\beta]\|_{B^{s_p-1}_{p,1}} \Big), 
	\end{equation*}
	where
	\begin{equation}\label{ft}
		\|\pi_j^\e h'\|_{B^{s_p-1}_{p,1}}\leq \|(\pi_j^\e h)'\|_{B^{s_p-1}_{p,1}}+\|(\pi_j^\e)' h\|_{B^{s_p-1}_{p,1}} 
		\leq C\|\pi_j^\e h\|_{B^{s_p}_{p,1}}+K\|h\|_{B^{s_p-1}_{p,1}}.
	\end{equation} 
	Moreover, since $B^{1}_{p,1}(\R)\hookrightarrow W^1_p(\R)\hookrightarrow B^{s_p-1}_{p,1}(\R)$  by~\eqref{embed1} and~\eqref{embed3}, we combine~\mbox{\eqref{repr}, \eqref{esti},} Lemma~\ref{L:CR}, and  the algebra property of~$B^{s_p-1}_{p,1}(\R)$  to deduce that
	\begin{equation}\label{st}
		\begin{aligned}
			&\|\llbracket \pi_j^\e, \bA(f) \rrbracket[\p\beta(f)[h]]\|_{B^{s_p-1}_{p,1}}\\
			&\leq \|f'\llbracket \pi_j^\e, \sfB_{0,1}(f) \rrbracket[\p\beta(f)[h]]\|_{B^{s_p-1}_{p,1}}+ \|\llbracket \pi_j^\e, \sfB_{1,1}(f) \rrbracket[\p\beta(f)[h]]\|_{B^{s_p-1}_{p,1}}\\
			&\leq C\Big(\|\llbracket \pi_j^\e, \sfB_{0,1}(f) \rrbracket[\p\beta(f)[h]]\|_{W^1_p}+ \|\llbracket \pi_j^\e, \sfB_{1,1}(f) \rrbracket[\p\beta(f)[h]]\|_{W^1_p}\Big)\\
			&\leq K\|\p\beta(f)[h]\|_p\leq K\|h\|_{W^1_p}\leq K\|h\|_{B^1_{p,1}}. 
		\end{aligned}
	\end{equation}
	Finally,  by~\eqref{derA}, \eqref{esti0}, and Lemma~\ref{L:MP1} we have
	\begin{align*}
		&\|\pi_j^\e\p\bA(f)[h] [\beta]\|_{B^{s_p-1}_{p,1}}	\\
		&\leq  C\Big(\|\pi_j^\e h'\|_{B^{s_p-1}_{p,1}}  +\|\pi_j^\e B_{2,2}(f^{[2]})[h,f,\beta]\|_{B^{s_p-1}_{p,1}}+\|\pi_j^\e B_{1,1}(f)[h,\beta]\|_{B^{s_p-1}_{p,1}}\\
		&\hspace{1cm}+\|\pi_j^\e B_{3,2}(f^{[2]})[h,f^{[2]},\beta]\|_{B^{s_p-1}_{p,1}}\Big).
	\end{align*}
	The first term  on the right-hand side can be estimated as in \eqref{ft}. 
	For the remaining terms we infer from~\eqref{PR1'} for $n,m\in\N$ with $n\geq 1$ that
	\begin{align*}
		&\pi_j^\e B_{n,m}(f^{[m]})[h,f^{[n-1]},\beta]\\
		&=\llbracket \pi_j^\e,B_{n,m}(f^{[m]})[\cdot,f^{[n-1]},\beta]\rrbracket[h]+B_{n,m}(f^{[m]})[  \pi_j^\e h,f^{[n-1]},\beta]\\
		&=- B_{n,m}(f^{[m]})[\pi_j^\e,f^{[n-1]},h\beta]+B_{n,m}(f^{[m]})[  \pi_j^\e h,f^{[n-1]},\beta].
	\end{align*}
	Lemma~\ref{L:MP1} and~\eqref{esti0}   then yield 
	\begin{align*}
		\|\pi_j^\e B_{n,m}(f^{[m]})[h,f^{[n-1]},\beta]\|_{B^{s_p-1}_{p,1}}
		&\leq C\Big(\|\pi_j^\e\|_{B^{s_p}_{p,1}}\|h\beta\|_{B^{s_p-1}_{p,1}}+\|\pi_j^\e h\|_{B^{s_p}_{p,1}}\|\beta\|_{B^{s_p-1}_{p,1}}\Big)\\
		&\leq C\|\pi_j^\e h\|_{B^{s_p}_{p,1}}+K\|h\|_{B^{s_p-1}_{p,1}},
	\end{align*}
	hence
	\begin{equation}\label{tt}
		\|\pi_j^\e\p\bA(f)[h] [\beta]\|_{B^{s_p-1}_{p,1}}	\leq  C\|\pi_j^\e h\|_{B^{s_p}_{p,1}}+K\|h\|_{B^{s_p-1}_{p,1}}.
	\end{equation}
	Gathering~\eqref{ft}, \eqref{st}, and \eqref{tt}, we have thus established~\eqref{unifbeta}.\medskip
	
	To prove (ii), fix $\mu\in(0,1)$. 
	Let $f\in W^2_p(\R)\cap\ov\bB_{B^{s_p}_{p,1}(\R)}(f_0,\delta)$, where $\delta\in(0,1)$ is so small that \eqref{esti0}-\eqref{esti} and \eqref{unifbeta} hold. 
Then, as shown in Proposition~\ref{P:Invw1},   $\sfB_{n,m}(f)[\beta]\in W^1_p(\R)$ for all~$n,m\in\N$ and~$\beta=\beta(f)\in W^1_p(\R)$. 
	Moreover, recalling \eqref{idii}, we compute for $\e\in(0,1)$ and~$0\leq j\leq \sf{p}(\e)$ that
	\begin{equation} \label{FOR:a} 
		\pi_j^\e\p\beta(f)[h] -(\pi_j^\e h)'  =-(\pi_j^\e)' h-\sfa \pi_j^\e \bA(f) [\p\beta(f)[h]]-\sfa  \pi_j^\e\p\bA(f)[h] [\beta] 
	\end{equation} 
	with 
	\begin{equation} \label{FOR:b}
		\|(\pi_j^\e)' h\|_{B^{s_p-1}_{p,1}}\leq K\| h\|_{B^{s_p-1}_{p,1}}.
	\end{equation}  
	
	\noindent{\bf Estimate for $\sfa\pi_j^\e \bA(f) [\p\beta(f)[h]]$.}  Using \eqref{repr} and the fact that $f\in W^2_p(\R)\cap\ov\bB_{B^{s_p}_{p,1}(\R)}(f_0,\delta)$,
	we infer from  Corollary~\ref{C:LOC} for $1\leq j\leq \sf{p}(\e)$ with $\e\in(0,\e_0)$ and  a sufficiently small $\e_0>0$, after making $\delta>0$ smaller if necessary, that
	\begin{subequations} \label{FOR:c}
		\begin{equation}\label{FOR:c1}
			\begin{aligned}
				\|\sfa\pi_j^\e \bA(f) [\p\beta(f)[h]]\|_{B^{s_p-1}_{p,1}}				&\leq  \Big\| \pi_j^\e f'\sfB_{0,1}(f)[\p\beta(f)[h]] -\frac{f'}{1+f'^2}(x_j^\e)\sfH[\pi_j^\e\p\beta(f)[h]]\Big\|_{B^{s_p-1}_{p,1}}\\
				&\quad+\Big\| \pi_j^\e \sfB_{1,1}(f)[\p\beta(f)[h]] -\frac{f'}{1+f'^2}(x_j^\e)\sfH[\pi_j^\e\p\beta(f)[h]]\Big\|_{B^{s_p-1}_{p,1}}\\
				&\leq\frac{\mu}{2C_0}\|\pi_j^\e\p\beta(f)[h]\|_{B^{s_p-1}_{p,1}}+K\|\p\beta(f)[h]\|_{B^{\spsq-1}_{p,1}}\\
				&\leq\frac{\mu}{2}\|\pi_j^\e h\|_{B^{s_p}_{p,1}}+K\|h\|_{B^{\spsq}_{p,1}}
			\end{aligned} 
		\end{equation}  
	for all 	$h\in B^{s_p}_{p,1}(\R)$,   the last inequality being a consequence of~\eqref{esti} and~\eqref{unifbeta}.
	Using also Proposition~\ref{P:LOC}, we  similarly get 
		\begin{equation} \label{FOR:c2}
			\|\sfa\pi_0^\e \bA(f) [\p\beta(f)[h]]\|_{B^{s_p-1}_{p,1}}\leq\frac{\mu}{2}\|\pi_0^\e h\|_{B^{s_p}_{p,1}}+K\|h\|_{B^{\spsq}_{p,1}}.
		\end{equation} 
	\end{subequations} 
	\noindent{\bf Estimate for  $\sfa\pi_j^\e\p\bA(f)[h] [\beta]$.} We now consider the term
	\begin{equation}\label{piA}
		\begin{aligned}
			\pi_j^\e\p\bA(f)[h] [\beta]&=\pi_j^\e h'\sfB_{0,1}(f)[\beta]-2\pi_j^\e f'B_{2,2}(f^{[2]})[h,f,\beta]-\pi_j^\e B_{1,1}(f)[h,\beta]\\
			&\quad+2\pi_j^\e B_{3,2}(f^{[2]})[h,f^{[2]},\beta],
		\end{aligned}
	\end{equation}
	see \eqref{derA}.
	Since $\sfB_{0,1}(f)[\beta]\in W^1_p(\R)$,  Lemma~\ref{L:LOC} yields for the first term  with $1\leq j\leq \sf{p}(\e)$ and 	$h\in B^{s_p}_{p,1}(\R)$,  choosing $\e\in(0,\e_0)$ and $\delta,\e_0\in(0,1)$ sufficiently small,
	\begin{align*}
		\|\pi_j^\e h'\big(\sfB_{0,1}(f)[\beta]-\sfB_{0,1}(f)[\beta](x_j^\e)\big)\|_{B^{s_p-1}_{p,1}}&\leq \frac{\mu}{8}\|\pi_j^\e h'\|_{B^{s_p-1}_{p,1}}+K\|h\|_{B^{\spsq}_{p,1}}\\
		&\leq \frac{\mu}{4}\|\pi_j^\e h\|_{B^{s_p}_{p,1}}+K\|h\|_{B^{\spsq}_{p,1}},
	\end{align*}
	while for $j=0$  we similarly have 
	\begin{align*}
		\|\pi_0^\e h'\sfB_{0,1}(f)[\beta]\|_{B^{s_p-1}_{p,1}}\leq \frac{\mu}{4}\|\pi_0^\e h\|_{B^{s_p}_{p,1}}+K\|h\|_{B^{\spsq}_{p,1}}.
	\end{align*}	
The remaining terms on the right-hand side of \eqref{piA} are estimated  by means of Lemma~\ref{L:LOCNON},  using the fact that $\beta\in W^1_p(\R)$ satisfies~\eqref{esti0}.
Altogether, since $|\sfa|<1$, for~$\delta,\e_0\in(0,1)$ small enough, $\e\in(0,\e_0)$,  and	$h\in B^{s_p}_{p,1}(\R)$ we arrive at
	\begin{subequations} \label{FOR:d}
		\begin{equation} \label{FOR:d1}
			\begin{aligned}
				&\Big\|\sfa\pi_j^\e\p\bA(f)[h] [\beta]-\sfa\sfB_{0,1}(f)[\beta](x_j^\e)(\pi_j^\e h)'+\frac{\sfa\beta}{ 1+f'^2 }(x_j^\e)\sfH[(\pi_j^\e h)']\Big\|_{B^{s_p-1}_{p,1}}\\
				&\leq \frac{\mu}{2}\|\pi_j^\e h\|_{B^{s_p}_{p,1}}+K\|h\|_{B^{\spsq}_{p,1}}, \qquad 1\leq j\leq \sf{p}(\e), 
			\end{aligned}
		\end{equation} 
		and
		\begin{equation} \label{FOR:d2}
			\|\sfa\pi_0^\e\p\bA(f)[h] [\beta]\|_{B^{s_p-1}_{p,1}}	\leq \frac{\mu}{2}\|\pi_0^\e h\|_{B^{s_p}_{p,1}}+K\|h\|_{B^{\spsq}_{p,1}}.
		\end{equation} 
	\end{subequations}
	Combining \eqref{FOR:a}, \eqref{FOR:b}, \eqref{FOR:c}, and \eqref{FOR:d} we obtain \eqref{locfbeta}.
\end{proof}

We are now in a position to establish Proposition~\ref{P:Loc}. 
\begin{proof}[Proof of Proposition~\ref{P:Loc}] Fix $\mu\in(0,1)$ and $f_0\in\cO_p$, and   recall~\eqref{der:Phi} and~\eqref{defpsi}. 
	Arguing as in the derivation of \eqref{FOR:d},  we infer from~\eqref{derB} that there exist $\delta,\e_0\in(0,1)$ and, for each~$\e\in(0,\e_0)$ and  $f\in W^2_p(\R)\cap\ov\bB_{B^{s_p}_{p,1}(\R)}(f_0,\delta)$,   a constant $K>0$ such  that
	\begin{subequations} \label{FOR:T1}
		\begin{equation} \label{FOR:T1a}
			\begin{aligned}
				&\Big\|\pi_j^\e\p\bB(f)[h] [\beta]-
				\sfB_{1,1}(f)[\beta](x_j^\e)(\pi_j^\e h)'+\frac{f'\beta}{ 1+f'^2 }(x_j^\e)\sfH[(\pi_j^\e h)']\Big\|_{B^{s_p-1}_{p,1}}\\
				&\leq \frac{\mu}{3}\|\pi_j^\e h\|_{B^{s_p}_{p,1}}+K\|h\|_{B^{\spsq}_{p,1}}, \qquad 1\leq j\leq \sf{p}(\e),
			\end{aligned}
		\end{equation} 
		and
		\begin{equation} \label{FOR:T1b}
			\|\pi_0^\e\p\bB(f)[h] [\beta]\|_{B^{s_p-1}_{p,1}}	\leq \frac{\mu}{3}\|\pi_0^\e h\|_{B^{s_p}_{p,1}}+K\|h\|_{B^{\spsq}_{p,1}}
		\end{equation}   
	\end{subequations}
	 for all $h\in B^{s_p}_{p,1}(\R)$.
	
Recalling~\eqref{repr}	and  making $\delta,\e_0\in(0,1)$ smaller if necessary, we infer from Proposition~\ref{P:LOC} and Corollary~\ref{C:LOC}  that for each~$\e\in(0,\e_0)$ and  $f\in W^2_p(\R)\cap\ov\bB_{B^{s_p}_{p,1}(\R)}(f_0,\delta)$  there exists a constant $K>0$ such  that for all~$0\leq j\leq \sf{p}(\e)$ and~${h\in B^{s_p}_{p,1}(\R)}$ it holds
	\begin{equation*} 
		\|\pi_j^\e \bB(f)[\p\beta(f)h] -\sfH[\pi_j^\e \p\beta(f)[h]]\|_{B^{s_p-1}_{p,1}}
		\leq \frac{\mu}{6C_0}\|\pi_j^\e \p\beta(f)[h]\|_{B^{s_p-1}_{p,1}}+K\|\p\beta(f)[h]\|_{B^{\spsq-1}_{p,1}},
	\end{equation*} 
	where $C_0>0$ denotes the constant in~\eqref{unifbeta}. 
	Hence, together with \eqref{esti} and~\eqref{unifbeta}, we get
	\begin{equation*} 
		\| \pi_j^\e \bB(f)[\p\beta(f)h] -\sfH[\pi_j^\e \p\beta(f)[h]]\|_{B^{s_p-1}_{p,1}}
		\leq \frac{\mu}{6 }\|\pi_j^\e  h \|_{B^{s_p}_{p,1}}+K\|h\|_{B^{\spsq}_{p,1}}.
	\end{equation*}
	Since $\sfH\in\kL\big(B^{s_p-1}_{p,1}(\R)\big)$ and  $\sfH^2=-{\rm id}_{B^{s_p-1}_{p,1}(\R)}$, which is a consequence of $\sfH$ being the  Fourier multiplier with symbol $\xi\mapsto-i\,{\rm sign}(\xi)$, $\xi\in\R$, making again $\delta,\e_0\in(0,1)$ smaller if necessary, we obtain from~\eqref{locfbeta} that for each~$\e\in(0,\e_0)$ and  $f\in W^2_p(\R)\cap\ov\bB_{B^{s_p}_{p,1}(\R)}(f_0,\delta)$  there exists a constant $K>0$  such that
	for	all~$h\in B^{s_p}_{p,1}(\R)$  we have
	\begin{equation*}
		\begin{aligned}
			&\Big\|\sfH[\pi_j^\e\p\beta(f)[h]]-\sfH[(\pi_j^\e h)']+\sfa\sfB_{0,1}(f)[\beta](x_j^\e)\sfH[(\pi_j^\e h)']
			+\frac{\sfa\beta}{1+f'^2 }(x_j^\e)(\pi_j^\e h)'\Big\|_{B^{s_p-1}_{p,1}}\\
			&\leq \frac{\mu}{6}\|\pi_j^\e h\|_{B^{s_p}_{p,1}}+K\| h\|_{B^{\spsq}_{p,1}},\qquad 1\leq j\leq \sf{p}(\e),
		\end{aligned}
	\end{equation*} 
	and
	\begin{equation*}
		\|\sfH[\pi_0^\e\p\beta(f)[h]]-\sfH[(\pi_0^\e h)']\|_{B^{s_p-1}_{p,1}}
		\leq \frac{\mu}{6}\|\pi_0^\e h\|_{B^{s_p}_{p,1}}+K\| h\|_{B^{\spsq}_{p,1}}.
	\end{equation*} 
	Combining these estimates, we conclude that 
	\begin{subequations}\label{FOR:T2}
		\begin{equation}\label{FOR:T2a}
			\begin{aligned}
				&\Big\|\pi_j^\e \bB(f)[\p\beta(f)h]-\sfH[(\pi_j^\e h)']+\sfa\sfB_{0,1}(f)[\beta](x_j^\e)\sfH[(\pi_j^\e h)']
				+\frac{\sfa\beta}{1+f'^2 }(x_j^\e)(\pi_j^\e h)'\Big\|_{B^{s_p-1}_{p,1}}\\
				&\leq \frac{\mu}{3}\|\pi_j^\e h\|_{B^{s_p}_{p,1}}+K\| h\|_{B^{\spsq}_{p,1}},\qquad 1\leq j\leq \sf{p}(\e),
			\end{aligned}
		\end{equation} 
		and
		\begin{equation}\label{FOR:T2b}
			\|\pi_0^\e \bB(f)[\p\beta(f)h]-\sfH[(\pi_0^\e h)']\|_{B^{s_p-1}_{p,1}}
			\leq \frac{\mu}{3}\|\pi_0^\e h\|_{B^{s_p}_{p,1}}+K\| h\|_{B^{\spsq}_{p,1}}.
		\end{equation} 
	\end{subequations}  
	
	Finally, given~$f\in W^2_p(\R)$, we recall from the proof of Proposition~\ref{P:Invw1} that the functions~$\sfB_{n,m}(f)[\beta]$, $n,m\in \N$, and~${\beta=\beta(f)}$ belong to $W^1_p(\R)$. 
	Hence,~$\Phi(f)\in W^1_p(\R)$  by~\eqref{repr} and~\eqref{Phi(f)}.
	Making $\delta,\e_0\in(0,1)$ smaller if needed, we find by \eqref{regPhi}, Lemma~\ref{L:CR}, and Lemma~\ref{L:LOC}, for  each~$\e\in(0,\e_0)$  and $f\in W^2_p(\R)\cap\ov\bB_{B^{s_p}_{p,1}(\R)}(f_0,\delta)$, a constant $K>0$ 
	such  that for all~${h\in B^{s_p}_{p,1}(\R)}$ we have 
	\begin{subequations}\label{FOR:T3}
		\begin{equation}\label{FOR:T3a}
			\begin{aligned}
				&\|\pi_j^\e (1+\sfa\Phi(f))\sfH[h']-(1+\sfa\Phi(f)(x_j^\e))\sfH[(\pi_j^\e h)']\|_{B^{s_p-1}_{p,1}}\\
				&\leq \frac{\mu}{3c_0}\|\pi_j^\e \sfH[h']\|_{B^{s_p-1}_{p,1}}+K\| \sfH[h']\|_{B^{\spsq-1}_{p,1}}+K\|h\|_{B^{1}_{p,1}}\\
				&\leq \frac{\mu}{3}\|\pi_j^\e h\|_{B^{s_p}_{p,1}}+K\|h\|_{B^{\spsq}_{p,1}},\qquad 1\leq j\leq \sf{p}(\e),
			\end{aligned}
		\end{equation} 
		where $c_0:=\|\sfH\circ \big({\rm d}/{\rm d}x\big)\|_{\kL(B^{s_p}_{p,1}(\R),B^{s_p-1}_{p,1}(\R))}>0$, and 
		\begin{equation}\label{FOR:T3b}
			\|\pi_0^\e  (1+\sfa\Phi(f))\sfH[h']-\sfH[(\pi_0^\e h)']\|_{B^{s_p-1}_{p,1}}
			\leq \frac{\mu}{3}\|\pi_0^\e h\|_{B^{s_p}_{p,1}}+K\| h\|_{B^{\spsq}_{p,1}}.
		\end{equation} 
	\end{subequations}
	In \eqref{FOR:T3} we estimated for $0\leq j\leq \sf{p}(\e)$ and $h\in B^{s_p}_{p,1}(\R)$, 
	using Lemma~\ref{L:CR} and Lemma~\ref{L:MP1}, 
	\begin{align*}
		\|\pi_j^\e \sfH[h']\|_{B^{s_p-1}_{p,1}}
		&=\|\sfH[(\pi_j^\e h)']-\sfH[(\pi_j^\e)'h ]+\llbracket \pi_j^\e ,\sfH\rrbracket[h']\|_{B^{s_p-1}_{p,1}}\leq c_0\|\pi_j^\e h\|_{B^{s_p}_{p,1}}+K\|h\|_{B^{1}_{p,1}}.
	\end{align*}
	
Estimate \eqref{D1} with $j=0$ follows now from~\eqref{defpsi}, \eqref{FOR:T1b}, \eqref{FOR:T2b}, and \eqref{FOR:T3b}. 	 
	
	Finally, recalling~\eqref{eq:bf}, we have  $\beta=f'-\sfa\bA(f)[\beta]$ and using the representation formulas in~\eqref{repr} we compute for~$\tau\in[0,1]$
	\begin{align*}
		&\frac{\tau f'\beta}{1+f'^2}-\tau+\sfa\tau\sfB_{0,1}(f)[\beta]-(1-\tau)(1+\sfa\Phi(f))\\
		&=\frac{\tau f'^2}{1+f'^2}-\frac{\sfa\tau f'^2}{1+f'^2}\sfB_{0,1}(f)[\beta]+\frac{\sfa\tau f'}{1+f'^2}\sfB_{1,1}(f)[\beta]-\tau+\sfa\tau\sfB_{0,1}(f)[\beta]-(1-\tau)(1+\sfa\Phi(f))\\
		&=-\frac{\tau }{1+f'^2}+\frac{\tau\sfa}{1+f'^2}\big(\sfB_{0,1}(f)+f'\sfB_{1,1}(f)\big)[\beta]-(1-\tau)(1+\sfa\Phi(f))\\
		&=-\frac{\tau }{1+f'^2}(1+\sfa\Phi(f))-(1-\tau)(1+\sfa\Phi(f))=-\Big(1-\tau\frac{f'^2}{1+f'^2}\Big)(1+\sfa\Phi(f)).
	\end{align*}
	In view of this identity,  estimate \eqref{D1} with $1\!\leq j\leq \sf{p}(\e)$ follows from~\eqref{defpsi}, \eqref{FOR:T1a}, \eqref{FOR:T2a}, and~\eqref{FOR:T3a}. 	 
\end{proof}

We next provide  uniform estimates for a family of Fourier multipliers related to those in Proposition~\ref{P:Loc}, 
which are used later on in the proof of Proposition~\ref{P:GPR}.
Given~$\eta\in(0,1)$, we define for $\alpha\in[\eta,\eta^{-1}]$ and
$|\gamma|\le\eta^{-1}$ the Fourier multiplier
\begin{equation}\label{aag}
\bA_{\alpha,\gamma}:=-\alpha\,\sfH\circ\frac{{\rm d}}{{\rm d}x}+\gamma\,\frac{{\rm d}}{{\rm d}x},
\end{equation}
whose symbol is $m(\xi):=-\alpha|\xi|+i\gamma\xi$, $\xi\in\R$.
For $\lambda\in\mathbb{C}$ with $\re\lambda\ge1$ we denote by~$R_\lambda$  the Fourier
multiplier with symbol $m_\lambda(\xi):=(\lambda-m(\xi))^{-1}$, $ \xi\in\R$.
Then there exists a constant~${\bar\kappa=\bar\kappa(\eta)\ge1}$ such that
\begin{equation}\label{P:FM1}
	\|R_\lambda\|_{\kL(B^{s_p-1}_{p,1}(\R))}\le\frac{\bar\kappa}{|\lambda|},\qquad
	\re\lambda\geq 1,\, \alpha\in[\eta,\eta^{-1}],\, |\gamma|\leq \eta^{-1}.
\end{equation} 
Indeed, by \cite[Section~2.6.1, Eq.~(2)]{Tr83}, it suffices to show that there is a constant~${C=C(\eta)>0}$ such that
\[
\max_{0\le\ell\le1}\sup_{\xi\in\R\setminus\{0\}}
|\xi|^\ell|m_\lambda^{(\ell)}(\xi)|
\le\frac{C}{|\lambda|},\qquad\re\lambda\geq 1,\, \alpha\in[\eta,\eta^{-1}],\, |\gamma|\leq \eta^{-1},
\]
which follows by a direct computation.

Enlarging $\bar\kappa=\bar\kappa(\eta)\geq1$ in \eqref{P:FM1} if necessary, we also have 
\begin{equation}\label{P:FM2}
	\|R_\lambda\|_{\kL(B^{s_p-1}_{p,1}(\R),B^{s_p}_{p,1}(\R))}\le\bar\kappa,\qquad
	\re\lambda\geq 1,\, \alpha\in[\eta,\eta^{-1}],\, |\gamma|\leq \eta^{-1}.
\end{equation}
Indeed, by \cite[Theorem~2.3.8]{Tr83}, the Fourier multiplier with symbol $\xi\mapsto(1+|\xi|^2)^{-1/2}$, $\xi\in\R$, 
is an isomorphism from~$B^{s_p-1}_{p,1}(\R)$ onto~$B^{s_p}_{p,1}(\R)$. 
Therefore, \eqref{P:FM2} follows from the estimate
\[
\max_{0\le\ell\le1}\sup_{\xi\in\R\setminus\{0\}}
|\xi|^\ell|\big((1+|\xi|^2)^{1/2}m_\lambda(\xi)\big)^{(\ell)}|
\le C,\qquad\re\lambda\geq 1,\, \alpha\in[\eta,\eta^{-1}],\, |\gamma|\leq \eta^{-1},
\]
with $C=C(\eta)>0$, whose verification is immediate.
By \eqref{P:FM2}, the operator $\lambda-\bA_{\alpha,\gamma}$ is an isomorphism from~$B^{s_p}_{p,1}(\R)$ onto~$B^{s_p-1}_{p,1}(\R)$ for all
$\re\lambda\geq 1$,  $\alpha\in[\eta,\eta^{-1}]$, and  $|\gamma|\leq \eta^{-1}$, with inverse $(\lambda-\bA_{\alpha,\gamma})^{-1}=R_\lambda$.\medskip

As a last auxiliary result for the proof of Proposition~\ref{P:GPR} we require the following isomorphism property:
\begin{lemma}\label{L:INV0} Let $\phi\in W^1_p(\R)$ satisfy $1+\phi>0$. Then there exists $\omega_0\geq 1$ such that 
	\[
	\lambda+(1+\phi) \sfH\circ\frac{{\rm d}}{{\rm d}x}: B^{s_p}_{p,1}(\R)\to B^{s_p-1}_{p,1}(\R) \text{ is an isomorphism for all $\lambda\in[\omega_0,\infty)$.}
	\]
\end{lemma}
\begin{proof}
Since $W^1_p(\R)\hookrightarrow {\rm C}_0(\R)$ and $1+\phi>0$, there exists $\eta\in(0,1)$ such that $\eta\leq 1+\phi\leq \eta^{-1}$.
	  We define the continuous path $\Theta:[0,1]\to\kL\big( B^{s_p}_{p,1}(\R), B^{s_p-1}_{p,1}(\R)\big)$ by 
	  \[
	  \Theta(\tau):=\phi_\tau \sfH\circ\frac{{\rm d}}{{\rm d}x},\qquad\tau\in[0,1],
	  \]
	  where $\phi_\tau:=(1-\tau)\eta+\tau(1+\phi)$.
	  This path connects the operator $ \Theta(1)=(1+\phi)\sfH\circ({\rm d}/{\rm d}x)$ to the Fourier multiplier 
	  $ \Theta(0):=-\bA_{\eta,0}$   from~\eqref{aag}.
	  
	  Let $\bar \kappa=\bar\kappa(\eta)\geq 1$ be the constant from~\eqref{P:FM1}-\eqref{P:FM2}. 
	  We now  claim that there is~${\e_0\in(0,1)}$ and,	   for each $\e\in(0,\e_0)$, a constant $K>0$ such that for all  $0\leq j\leq \sf{p}(\e)$, $\tau\in[0,1]$, and~$h\in B^{s_p}_{p,1}(\R)$ we have
	      \begin{equation}\label{est:j01}
	   	\|\pi_j^\e \Theta(\tau)[h]-\wt \bA_{j,\tau}[\pi_j^\e h]\|_{B^{s_p-1}_{p,1}}
	   	\leq (2\bar\kappa)^{-1}\|\pi_j^\e h\|_{B^{s_p}_{p,1}}+K\|h\|_{B^{\spsq}_{p,1}},
	   \end{equation}
	   where
	   \begin{equation*}
	   	\wt \bA_{0,\tau}:=-\bA_{(1-\tau)\eta+\tau,0} \qquad\text{and}\qquad \wt \bA_{j,\tau}:=-\bA_{\phi_\tau(x_j^\e),0},\quad 1\leq j\leq \sf{p}(\e).
	   \end{equation*}
	   Indeed, for $\e\in(0,1)$ and $0\leq j\leq \sf{p}(\e)$,   Lemma~\ref{L:CR} and Lemma~\ref{L:MP1} ensure that
	   \[
	   \|\pi_j^\e\sfH[h']-\sfH[(\pi_j^\e h)']\|_{B^{s_p-1}_{p,1}}=\|\llbracket \pi_j^\e,\sfH\rrbracket[h']-\sfH[(\pi_j^\e)'h]\|_{B^{s_p-1}_{p,1}}
	   \leq \bar K\|h\|_{B^{1}_{p,1}}.
	   \]
	   Therefore, by Lemma~\ref{L:LOC}, there exists $\e_0\in(0,1)$ and, for each $\e\in(0,\e_0)$ a constant~$\bar K>0$, 
	   such that  for all $1\leq j\leq \sf{p}(\e)$, $\tau\in[0,1]$, and $h\in B^{s_p}_{p,1}(\R)$  we have  
	   \begin{align*}
	   \|\pi_j^\e \Theta(\tau)[h]-\wt \bA_{j,\tau}[\pi_j^\e h] \|_{B^{s_p-1}_{p,1}}
	     &\leq \| \pi_j^\e(\phi-\phi(x_j^\e))\sfH[h']\|_{B^{s_p-1}_{p,1}} +\bar K\|h\|_{B^{1}_{p,1}}\\
	     &\leq \frac{(2\bar\kappa)^{-1}}{c_0}\|\pi_j^\e \sfH[h']\|_{B^{s_p-1}_{p,1}}+\bar K\Big(\|  \sfH[h']\|_{B^{\spsq-1}_{p,1}}+\|h\|_{B^{1}_{p,1}}\Big)\\
	     &\leq \frac{(2\bar\kappa)^{-1}}{c_0}\| \sfH[(\pi_j^\e h)']\|_{B^{s_p-1}_{p,1}}+\bar K  \| h \|_{B^{\spsq}_{p,1}} \\
	     &\leq (2\bar\kappa)^{-1}\|\pi_j^\e h\|_{B^{s_p}_{p,1}}+\bar K   \|h \|_{B^{\spsq}_{p,1}}  ,
	   \end{align*}
	   where  $c_0:=\|\sfH\circ{\rm d}/{\rm d}x\|_{\kL(B^{s_p}_{p,1}(\R),B^{s_p-1}_{p,1}(\R))}>0$. 
	   Similarly, we have 
	   \begin{align*}
	   	\|\pi_0^\e \Theta(\tau)[h]-\wt \bA_{0,\tau}[\pi_0^\e h]\|_{B^{s_p-1}_{p,1}}
	   	&\leq \| \pi_0^\e  \phi \sfH[h']\|_{B^{s_p-1}_{p,1}} +\bar K\|h\|_{B^{1}_{p,1}}\\
	   	&\leq (2\bar\kappa)^{-1}\|\pi_0^\e h\|_{B^{s_p}_{p,1}}
	   	+\bar K   \|h \|_{B^{\spsq}_{p,1}} ,
	   \end{align*}
	   which proves~\eqref{est:j01}.
	   
	   Let $\e\in(0,\e_0)$ be fixed. Observing that $(1-\tau)\eta+\tau, \phi_\tau(x_j^\e)\in[\eta,\eta^{-1}]$, $1\leq j\leq \sf{p}(\e)$, we infer from \eqref{P:FM1}-\eqref{P:FM2} that for all $\lambda\geq 1$, $0\leq j\leq \sf{p}(\e)$, $\tau\in[0,1]$, and~$h\in B^{s_p}_{p,1}(\R)$ we have
	   \[
	   	2\bar\kappa\|(\lambda+\wt \bA_{j,\tau})[\pi_j^\e h]\|_{B^{s_p-1}_{p,1}}
	   \geq 2\|\pi_j^\e h\|_{B^{s_p}_{p,1}}+2|\lambda|\,\|\pi_j^\e h\|_{B^{s_p-1}_{p,1}}.
	   \]
	   This estimate and \eqref{est:j01} yield for   $\lambda\geq 1$, $0\leq j\leq \sf{p}(\e)$, $\tau\in[0,1]$, and~$h\in B^{s_p}_{p,1}(\R)$
	     \[
	   2\bar\kappa\|\pi_j^\e(\lambda+\Theta(\tau))[ h]\|_{B^{s_p-1}_{p,1}}
	   \geq \|\pi_j^\e h\|_{B^{s_p}_{p,1}}+2|\lambda|\,\|\pi_j^\e h\|_{B^{s_p-1}_{p,1}}-2\bar\kappa \bar K\| h\|_{B^{\spsq}_{p,1}}.
	   \]
	   Summing over $0\leq j\leq \sf{p}(\e)$, we obtain, by~\eqref{eqnorm}, constants~$\kappa\geq1$ and $K>0$ such that 
	   \[ 
	   \kappa\|(\lambda+\Theta(\tau))[h]\|_{B^{s_p-1}_{p,1}} \geq \|h\|_{B^{s_p}_{p,1}} 
	   +2\lambda\|h\|_{B^{s_p-1}_{p,1}} -K\|h\|_{B^{\spsq}_{p,1}} 
	   \]
	    for all $\tau\in[0,1]$, $\lambda\geq1$, and $h\in B^{s_p}_{p,1}(\R)$. 
	   Enlarging $\kappa\geq 1$, the interpolation property~\eqref{comint}  and  Young's inequality enable us to   find  
	   a constant $\omega_0\geq 1$ such that	for~$\tau\in[0,1]$, $\lambda\geq \omega_0$, and~$h\in B^{s_p}_{p,1}(\R)$  it holds
	     \begin{equation*}
	   	\kappa\|(\lambda+\Theta(\tau) )[h]\|_{B^{s_p-1}_{p,1}}\geq  \|h\|_{B^{s_p}_{p,1}}.
	   \end{equation*}
	   Since $\lambda+\Theta(0) \in\kL\big( B^{s_p}_{p,1}(\R), B^{s_p-1}_{p,1}(\R)\big)$ is an isomorphism by~\eqref{P:FM1}-\eqref{P:FM2} for all $\lambda\geq \omega_0$, we infer from \cite[I.Proposition~1.1.1]{Am95} that $\lambda+\Theta(1)$ is also an isomorphism.
\end{proof}

 Finally, having established the previous auxiliary results, we are now in a position to prove  Proposition~\ref{P:GPR}.
\begin{proof}[Proof of Proposition~\ref{P:GPR}] Let  $f_0\in\cO_p$.  Lemma~\ref{L:MP1} and Lemma~\ref{L:PR1} ensure that there exist constants $\delta,\eta\in(0,1)$  such that for all $f\in\ov\bB_{B^{s_p}_{p,1}(\R)}(f_0,\delta)\subset \cO_p$ and~$\tau\in[0,1]$ the functions~$\alpha_\tau$ and $\gamma_\tau$ from \eqref{alga} satisfy   
	\begin{equation}\label{bound}
	\eta\leq \alpha_\tau\leq \eta^{-1} \qquad\text{and}\qquad \|\gamma_\tau\|_\infty\leq \eta^{-1}.
	\end{equation}
As a consequence of the estimates~\eqref{P:FM1}-\eqref{P:FM2} we thus find a constant $\bar\kappa\geq1$ such that for all $f\in\ov\bB_{B^{s_p}_{p,1}(\R)}(f_0,\delta)$, $\tau\in[0,1]$, $\e\in(0,1)$, $0\leq j\leq \sf{p}(\e)$, $\re\lambda\geq 1$, and $h\in B^{s_p}_{p,1}(\R)$ the Fourier multipliers $\bA_{j,\tau}$ identified in Proposition~\ref{P:Loc} satisfy
	\begin{equation}\label{mmm:1}
		\|\pi_j^\e h\|_{B^{s_p}_{p,1}}+|\lambda|\,\|\pi_j^\e h\|_{B^{s_p-1}_{p,1}}\leq \bar\kappa\|(\lambda-\bA_{j,\tau})[\pi_j^\e h]\|_{B^{s_p-1}_{p,1}}. 
	\end{equation}
Moreover, applying Proposition~\ref{P:Loc} with $\mu:=(2\bar\kappa)^{-1}>0$, 
we find, after possibly choosing a smaller $\delta\in(0,1)$, a constant $\e\in(0,1)$ and, 
for each $f\in W^2_p(\R)\cap\ov\bB_{B^{s_p}_{p,1}(\R)}(f_0,\delta)$, a constant~$K>0$
	such that  for all  $\tau\in[0,1]$, $0\leq j\leq \sf{p}(\e)$,  and $h\in B^{s_p}_{p,1}(\mathbb{R})$ we have
	\begin{equation}\label{mmm:2}
		2\bar\kappa\|\pi_j^\e \Psi(\tau) [h]-\bA_{j,\tau}[\pi^\e_jh]\|_{B^{s_p-1}_{p,1}}
		\leq  \|\pi_j^\e h\|_{B^{s_p}_{p,1}}+2\bar\kappa K\|  h\|_{B^{\spsq}_{p,1}}.
	\end{equation}
	For this fixed choice of $\e\in(0,1)$, estimates \eqref{mmm:1} and \eqref{mmm:2} combined yield 
	\begin{equation*}
		2\bar\kappa\|\pi_j^\e(\lambda- \Psi(\tau) )[h]\|_{B^{s_p-1}_{p,1}}\geq  \|\pi_j^\e h\|_{B^{s_p}_{p,1}}+2|\lambda|\,\|\pi_j^\e h\|_{B^{s_p-1}_{p,1}}
		-2\bar\kappa K\|  h\|_{B^{\spsq}_{p,1}}
	\end{equation*}
	for~$\tau\in[0,1]$, $0\leq j\leq \sf{p}(\e)$, $\re\lambda\geq 1$, and~$h\in B^{s_p}_{p,1}(\R)$.
	Summing up over~$0\leq j\leq \sf{p}(\e)$, we find, using \eqref{eqnorm}, constants $\kappa_0=\kappa_0(\e)\geq 1$ and~$K_0=K_0(\e,f)>0$ such that 
	\begin{equation*}
		\kappa_0\|(\lambda- \Psi(\tau) )[h]\|_{B^{s_p-1}_{p,1}}\geq  \|h\|_{B^{s_p}_{p,1}}+2|\lambda|\,\| h\|_{B^{s_p-1}_{p,1}}
		-K_0\|  h\|_{B^{\spsq}_{p,1}}
	\end{equation*}
	for~$\tau\in[0,1]$, $\re\lambda\geq 1$, and~$h\in B^{s_p}_{p,1}(\R)$.
The interpolation property~\eqref{comint}  and  Young's inequality enable us to finally find  
a  constant~$\kappa\geq 1$, and, for each $ f\in W^2_p(\R)\cap\ov\bB_{B^{s_p}_{p,1}(\R)}(f_0,\delta)$, 
a constant $\omega(f)\geq 1$ such that	for~$\tau\in[0,1]$, $\re\lambda\geq \omega(f)$, and~$h\in B^{s_p}_{p,1}(\R)$  it holds
\begin{equation}\label{des:unifest1}
	\kappa\|(\lambda- \Psi(\tau) )[h]\|_{B^{s_p-1}_{p,1}}\geq  \|h\|_{B^{s_p}_{p,1}}+ |\lambda| \| h\|_{B^{s_p-1}_{p,1}}.
\end{equation}
Possibly enlarging $\kappa\geq 1$ and choosing a smaller $\delta\in(0,1)$ if needed, we infer from~\eqref{regPhi} 
 and~\eqref{defpsi} for $ f\in  \ov\bB_{B^{s_p}_{p,1}(\R)}(f_0,\delta)$, $\re\lambda\geq 1$, and~$h\in B^{s_p}_{p,1}(\R)$ that
\begin{equation}\label{des:unifest2}
\|(\lambda- \p\Phi(f) )[h]\|_{B^{s_p-1}_{p,1}}=\|(\lambda- \Psi(1) )[h]\|_{B^{s_p-1}_{p,1}}\leq  \kappa\big(\|h\|_{B^{s_p}_{p,1}}+ |\lambda| \| h\|_{B^{s_p-1}_{p,1}}\big).
\end{equation}
Recalling the notion of analytic generators from Section~\ref{Sec:1b} and in view of~\eqref{des:unifest1} (with $\tau=1$) and~\eqref{des:unifest2}, the proof of Proposition~\ref{P:GPR}  will be complete once it is shown  that the operator~$\omega(f)-\p\Phi(f)=\omega(f)-\Psi(1)$ is an   isomorphism from~$B^{s_p}_{p,1}(\R)$ onto~$B^{s_p-1}_{p,1}(\R)$.
However, this property follows directly from the method of continuity \cite[I.Proposition~1.1.1]{Am95}.
Indeed, Lemma~\ref{L:INV0} (with $\phi=\sfa\Phi(f)\in W^1_p(\R)$), \eqref{des:unifest1} (with $\tau=0$), and \cite[I.Proposition~1.1.1]{Am95}, yield that  the operator
 $\omega(f)-\Psi(0)=\omega(f)+(1+\sfa\Phi(f))\sfH\circ \big({\rm d}/{\rm d}x\big)$ is an isomorphism from~$B^{s_p}_{p,1}(\R)$ onto~$B^{s_p-1}_{p,1}(\R)$.
Using estimate~\eqref{des:unifest1} once more,  now uniformly with respect to~$\tau\in[0,1]$, \cite[I.Proposition~1.1.1]{Am95} ensures that $\omega(f)-\Psi(1)$ is also an isomorphism, which completes the proof of Proposition~\ref{P:GPR}.
\end{proof}


\appendix
\section{Localization of singular integral operators}\label{Sec:A}
 This appendix contains the proofs of the localization results for the singular integral operators
	\[
	h\mapsto f'^{k}\sfB_{n,m}(f)[h]\qquad\text{and}\qquad h\mapsto f'^{k}B_{n+1,m}(f^{[m]})[h,f^{[n]},\beta]
	\]
	stated in Proposition~\ref{P:LOC}, Corollary~\ref{C:LOC}, and Lemma~\ref{L:LOCNON}, as well as of the auxiliary product estimate in Lemma~\ref{L:LOC}.

 We still consider an $\e$-localization family $\{(\pi_j^\varepsilon, x_j^\e)\,:\, 0\leq j\leq  \sf{p}(\e)\}$ and the associated set of functions $\{\chi_j^\varepsilon\,:\, 0\leq j\leq \sf{p}(\e)\}$ as introduced in Section~\ref{Sec:3}. 
 We begin  with the following preparatory result.
\begin{lemma}\label{L:A2}
Let $n,\, m\in\mathbb{N}$, $f_0\in B^{s_p}_{p,1}(\R)$, and~${\mu\in(0,1)}$. 
	Then there are~${\delta,\e_0\!\in(0,1)}$  such that for all~$\e\in(0,\e_0)$, ${0\leq j\leq \sf{p}(\e)}$, $f\in \overline\bB_{B^{s_p}_{p,1}(\R)}(f_0,\delta)$,
		and~${h\in L_p(\R)}$ with~$h=0$ in~$\R\setminus {\rm supp\,}\chi_j^\e$, we have
	\begin{equation}\label{EST:A2}
		\|\chi_j^\e B_{n+1,m}(f^{[m]})[f-f_j^\e,f^{[n]},h]\|_p\leq \mu\|h\|_p,
	\end{equation}
	where $f_j^\e:\R\to\R$, ${0\leq j\leq \sf{p}(\e)}$, is the linear function defined by
	\begin{equation}\label{deffje}
		f_j^\e:=
		\left\{
		\begin{array}{cllll}
			0&,& j=0,\\
			f'(x_j^\e){\rm id}_{\R}&,& 1\leq j\leq \sf{p}(\e).
		\end{array}
		\right.
	\end{equation}
\end{lemma}
\begin{proof} 
	Let $\e,\delta\in(0,1)$  and $f\in\overline\bB_{B^{s_p}_{p,1}(\R)}(f_0,\delta)$ be arbitrary but fixed. 
	We associate with $f$ 	 uniformly Lipschitz continuous functions~$F_j^\e$, $0\leq j\leq \sf{p}(\e)$, as follows.
		For~${1\leq j\leq \sf{p}(\e)}$ the function~$F_j^\e$ is defined by the properties 
	\[
	F_j^\e=f\quad\text{on ${\rm supp\,}\chi_j^\e$}\qquad\text{and}\qquad (F_j^\e)'=f'(x_j^\e)\quad\text{on $\R\setminus {\rm supp\,}\chi_j^\e$},
	\]
	while $F_0^\e$   is the unique   uniformly Lipschitz continuous function that satisfies 
	\[
	F_0^\e=f\quad\text{on ${\rm supp\,}\chi_0^\e$}\qquad\text{and}\qquad  \text{$F_0^\e$ is linear on $\R\setminus {\rm supp\,}\chi_0^\e$.}
	\]
	
By Lemma~\ref{L:MP0}, there exists a constant $c_0=c_0(f_0)>0$ such that for all uniformly Lipschitz continuous functions 
	$b:\R\to\R$ and~${h\in L_p(\R)}$ we have 
	\begin{equation}\label{esmp0}
		\|B_{n+1,m}(f^{[m]})[b,f^{[n]},h]\|_p\leq c_0\|b'\|_\infty\|h\|_p.
	\end{equation}
	
	Then, since $f_0,f_0'\in B^{s_p-1}_{p,1}(\R)\hookrightarrow{\rm C}_0(\R)$ by \eqref{critembe}, choosing $\delta,\e_0\in(0,1)$ sufficiently small, it holds that 
	\[
	\sup_{|x-y|<2\e_0}|f'(x)-f'(y)|\leq \frac{\mu}{c_0}\qquad \text{and}\qquad \|f\|_{W^1_\infty(\{|x|\geq\e_0^{-1}-\e_0\})}\leq \frac{\mu}{c_0}.
	\] 
	Hence, for every $\e\in(0,\e_0)$, we get
	\begin{equation}\label{jm1}
		\|(F_j^\e-f_j^\e)'\|_\infty=\|f'-f'(x_j^\e)\|_{L_\infty(\{|x-x_j^\e|\leq 2\e\})}\leq \frac{\mu}{c_0},\qquad  {1\leq j\leq \sf{p}(\e)},
	\end{equation}
	as well as
	\begin{equation}\label{jm2}
		\|(F_0^\e-f_0^\e)'\|_\infty=\| (F_0^\e)'\|_\infty\leq \|f\|_{W^1_\infty(\{|x|\geq\e_0^{-1}-\e_0\})}\leq \frac{\mu}{c_0}.
	\end{equation}
	
	Recalling the definition of  $B_{n+1,m}$ in~\eqref{bnm} , we now observe for~ $\e\in(0,\e_0)$, ${0\leq j\leq \sf{p}(\e)}$, and~${h\in L_p(\R)}$
	 satisfying~$h=0$ in $\R\setminus {\rm supp\,}\chi_j^\e$ that 
	\begin{equation}\label{Edd}
		\chi_j^\e B_{n+1,m}(f^{[m]})[f- f_j^\e,f^{[n]},h]=\chi_j^\e B_{n+1,m}(f^{[m]})[F_j^\e- f_j^\e,f^{[n]},h].
	\end{equation} 
	 Identity \eqref{Edd} follows from the definition of $F_j^\e$. 
	Indeed, the two sides of \eqref{Edd} clearly coincide for $x\notin {\rm supp\,}\chi_j^\e$. Let therefore $x\in {\rm supp\,}\chi_j^\e$. 
	Then,  $f(x)=F_j^\e(x)$.
	Moreover, since~$h=0$ in~ $\R\setminus {\rm supp\,}\chi_j^\e$, the integral defining the  left-hand side of \eqref{Edd} is effectively taken only over those $y\in\R$ for which $x-y\in {\rm supp\,}\chi_j^\e$.
	For such $y$, we also have
	$ f(x-y)=F_j^\e(x-y)$.
	Consequently, $\delta_{[x,y]}(f-f_j^\e)=\delta_{[x,y]}(F_j^\e-f_j^\e)$ and \eqref{Edd} follows.

	Combining \eqref{esmp0}-\eqref{Edd}, we   conclude in view of $\|\chi_j^\e\|_\infty=1$ that
	\begin{align*}
		\|\chi_j^\e B_{n+1,m}(f^{[m]})[f-f_j^\e,f^{[n]},h]\|_p&=\|\chi_j^\e B_{n+1,m}(f^{[m]})[F_j^\e- f_j^\e,f^{[n]},h]\|_p\\
		&\leq c_0\|(F_j^\e-f_j^\e)'\|_\infty\|h\|_p\leq\mu\|h\|_p,
	\end{align*}
	which proves~\eqref{EST:A2} and hence the claim.
\end{proof}

Using Lemma~\ref{L:A2}, we next estimate the $B^{s_p-1}_{p,1}(\R)$-seminorm of a related function.
\begin{lemma}\label{L:A3}
	Let $n,\, m\in\mathbb{N}$,  $f_0\in B^{s_p}_{p,1}(\R)$, and~${\mu\in(0,1)}$. 
	Then there are~${\delta,\e_0\!\in(0,1)}$ and, for each~$\e\in(0,\e_0)$, there is $K>0$ 
	 such that for all~$0\leq j\leq \sf{p}(\e)$, $f\in\overline\bB_{B^{s_p}_{p,1}(\R)}(f_0,\delta)$,	and~${h\in B^{s_p-1}_{p,1}(\R)}$  we have
	\begin{equation}\label{EST:A3}
		\big[\chi_j^\e B_{n+1,m}(f^{[m]})[f-f_j^\e,f^{[n]},\pi_j^\e h]\big]_{B^{s_p-1}_{p,1}}
		\leq \mu \|\pi_j^\e  h\|_{B^{s_p-1}_{p,1}}+K\|h\|_p,
	\end{equation}
	where $f_j^\e:\R\to\R$, ${0\leq j\leq \sf{p}(\e)}$, is the linear function defined  in \eqref{deffje}.
\end{lemma}
\begin{proof}
	In this proof, we denote by $C$ positive constants that are independent of $\delta,\e\in(0,1)$. 
	Setting for~$\delta,\e\in(0,1)$,~${0\leq j\leq \sf{p}(\e)}$, $f\in\overline\bB_{B^{s_p}_{p,1}(\R)}(f_0,\delta)$, and~${h\in B^{s_p-1}_{p,1}(\R)}$
	\[T:=\chi_j^\e B_{n+1,m}(f^{[m]})[f-f_j^\e,f^{[n]},\pi_j^\e h]\]
	and noticing that $\delta_{[x,y]}(\tau_\xi f_j^\e)=\delta_{[x,y]}f_j^\e$ for $x,y,\xi\in\R$, we infer from  \eqref{PR2} that
	\[\tau_\xi T-T=T_1(\xi)+\chi_j^\e(T_2(\xi)+T_3(\xi)),\qquad \xi\in\R,\]
	where
	\begin{align*}
		T_1(\xi)&=(\tau_\xi\chi_j^\e-\chi_j^\e) \tau_\xi B_{n+1,m}(f^{[m]})[f-f_j^\e,f^{[n]},\pi_j^\e h],\\
		T_2(\xi)&=  B_{n+1,m}(f^{[m]})[f-f_j^\e,f^{[n]},\tau_\xi(\pi_j^\e h)-\pi_j^\e h],\\
		T_3(\xi)&= B_{n+1,m}(f^{[m]})[\tau_\xi f-f, f^{[n]},\tau_\xi(\pi_j^\e h)]\\
		&\,\,\quad+ \sum_{i=0}^{n-1}B_{n+1,m}(f^{[m]})
		           [\tau_\xi f-f, (\tau_\xi f)^{[i]},f^{[n-1-i]},\tau_\xi f-f_j^\e,\tau_\xi(\pi_j^\e h)]\\
		&\,\,\quad- \sum_{i=1}^{m}B_{n+3,m+1}( (\tau_\xi f)^{[i]},f^{[m+1-i]})[\tau_\xi f-f,\tau_\xi f+f,
		(\tau_\xi f)^{[n]},\tau_\xi f- f_j^\e,\tau_\xi (\pi_j^\e h)].
	\end{align*}
	
	\smallskip
	\noindent{\bf Estimate for $T_1(\xi)$:} Since  $\|(f_j^\e)'\|_\infty\leq\|f'\|_\infty$ for $0\leq j\leq \sf{p}(\e)$,  Lemma~\ref{L:MP0}  yields
	\begin{equation}\label{T1}
		\|T_1(\xi)\|_p\leq C\|\tau_\xi\chi_j^\e-\chi_j^\e\|_\infty\|\pi_j^\e h\|_p,\qquad \xi\in\R.
	\end{equation}
	
	\smallskip
	\noindent{\bf Estimate for $\chi_j^\e T_2(\xi)$:}	
 On the one hand, if $|\xi|< \e$, then $\tau_\xi(\pi_j^\e h)-\pi_j^\e h=0$
	in $\R\setminus{\rm supp\,}\chi_j^\e$. 
	This enables us to use Lemma~\ref{L:A2}. Consequently,  there exist constants $\delta,\e_0\in(0,1)$ such that for all~$\e\in(0,\e_0)$,~$0\leq j\leq \sf{p}(\e)$, $f\in\overline\bB_{B^{s_p}_{p,1}(\R)}(f_0,\delta)$, and~${h\in B^{s_p-1}_{p,1}(\R)}$ we have 
	\begin{equation*} 
		\| \chi_j^\e T_2(\xi)\|_p\leq	\| T_2(\xi)\|_p\leq  \frac{\mu}{2}\|\tau_\xi(\pi_j^\e h)-\pi_j^\e h\|_p.
	\end{equation*}
	On the other hand, if $|\xi|\geq \e$, then the linearity $g\mapsto B_{n+1,m}(f^{[m]})[g,f^{[n]},\tau_\xi(\pi_j^\e h)-\pi_j^\e h]$ together with Lemma~\ref{L:MP0}  ensures that 
	\begin{equation*} 
		\|\chi_j^\e T_2(\xi)\|_p\leq C\|h\|_p,
	\end{equation*}
hence
	\begin{equation}\label{T2}
		\|\chi_j^\e T_2(\xi)\|_p\leq  C \| h\|_p{\bf 1}_{\{|\xi|\geq \e\}}(\xi)
		+\frac{\mu}{2}\|\tau_\xi(\pi_j^\e h)-\pi_j^\e h\|_p{\bf 1}_{\{|\xi|< \e\}}(\xi),\qquad \xi\in\R.
	\end{equation}
	
	\smallskip
	\noindent{\bf Estimate for $\chi_j^\e T_3(\xi)$:} 
	To estimate the first term of $\chi_j^\e T_3(\xi)$ we choose an arbitrary $\eta\in(0,1)$ (which is fixed below). 
	On the one hand,  if $|\xi|\geq \eta$, then  we infer from Lemma~\ref{L:MP0} that
	\begin{equation*} 
		\|\chi_j^\e B_{n+1,m}(f^{[m]})[\tau_\xi f-f,f^{[n]},\tau_\xi(\pi_j^\e h)]\|_p\leq C\|h\|_p.
	\end{equation*}
	On the other hand, if $|\xi|< \eta$,  then Lemma~\ref{L:MP1a}  yields
	\begin{equation*} 
		\|\chi_j^\e B_{n+1,m}(f^{[m]})[\tau_\xi f-f, f^{[n]},\tau_\xi (\pi_j^\e h)]\|_p
		\leq C\|\tau_\xi f'-f'\|_p\|\pi_j^\e h\|_{B_{p,1}^{s_p-1}}.
	\end{equation*}
	Since $|(\delta_{[x,y]} f_j^\e)/y|=|f'(x_j^\e)|\leq\|f'\|_\infty$ for $1\leq j\leq \sf{p}(\e)$, 
	 while	$\delta_{[x,y]} f_j^\e=0$ if $j=0$, 
	 and since the operators $B_{n,m}$ are multilinear with respect to the arguments appearing in square brackets,
	  all the remaining terms of $\chi_j^\e T_3(\xi)$ may be estimated similarly. 
	  Consequently, we obtain 
	\begin{equation}\label{T3}
		\|\chi_j^\e T_3(\xi)\|_p\leq  C\big(\| h\|_p{\bf 1}_{\{|\xi|\geq \eta\}}(\xi)
		+\|\tau_\xi f'-f'\|_p\|\pi_j^\e h\|_{B_{p,1}^{s_p-1}}{\bf 1}_{\{|\xi|< \eta\}}(\xi)\big),\qquad \xi\in\R.
	\end{equation}
	
	Combining~\eqref{T1}-\eqref{T3}, we find for $\e\in(0,\e_0)$  a constant  $K=K(\e)>0$ with
	\begin{align*}
		[T]_{B_{p,1}^{s_p-1}}&=\int_\R\frac{\|\tau_\xi T-T\|_p}{|\xi|^{s_p}}\, {\rm d} \xi
		\leq \int_\R\frac{\| T_1(\xi)\|_p}{|\xi|^{s_p}}\, {\rm d} \xi 
		+\int_\R\frac{\| \chi_j^\e T_2(\xi)\|_p}{|\xi|^{s_p}}\, {\rm d} \xi
		+\int_\R\frac{\| \chi_j^\e T_3(\xi)\|_p}{|\xi|^{s_p}}\, {\rm d} \xi\\
		&\leq C\|\chi_j^\e\|_{B_{\infty,1}^{s_p}}\|h\|_p+C\e^{1-s_p}\|h\|_p
		+\frac{\mu}{2}\int_{\{|\xi|<\e\}}\frac{\|\tau_\xi(\pi_j^\e h)-\pi_j^\e h\|_p}{|\xi|^{s_p}}\, {\rm d} \xi\\
		&\quad+C\eta^{1-s_p}\|h\|_p 
		+C \|\pi_j^\e h\|_{B_{p,1}^{s_p-1}}\int_{\{|\xi|<\eta\}}\frac{\|\tau_\xi f'-f'\|_p}{|\xi|^{s_p}}\, {\rm d} \xi\\
		&\leq \big(K+C\eta^{1-s_p}\big)\| h\|_p+\frac{\mu}{2}\|\pi_j^\e h\|_{B_{p,1}^{s_p-1}}
		+C \|\pi_j^\e h\|_{B_{p,1}^{s_p-1}}\int_{\{|\xi|<\eta\}}\frac{\|\tau_\xi f'-f'\|_p}{|\xi|^{s_p}}\, {\rm d} \xi.
	\end{align*}
	Since $f_0'\in B_{p,1}^{1/p}(\R)$, and making  $\delta\in(0,1)$ smaller if necessary we may choose $\eta\in(0,1)$ such that for all $f\in\overline\bB_{B^{s_p}_{p,1}(\R)}(f_0,\delta)$ it holds
	\[
	C \int_{\{|\xi|<\eta\}}\frac{\|\tau_\xi f'-f'\|_p}{|\xi|^{s_p}}\, {\rm d} \xi\leq \frac{\mu}{2}.
	\]
	Substituting this estimate into the previous inequality yields~\eqref{EST:A3}.
\end{proof}

  With Lemma~\ref{L:A2} and Lemma~\ref{L:A3} at hand, we are now in a position to prove Proposition~\ref{P:LOC}.
 	
\begin{proof}[Proof of Proposition~\ref{P:LOC}]
Throughout this proof, $C$ denotes positive constants that are independent of $\delta,\e\in(0,1)$. 
Recalling that $\sfH=\sfB_{0,0}$,  we deduce from  Lemma~\ref{L:MP0} that for all~$\delta, \e\in(0,1)$, $0\leq j\leq \sf{p}(\e)$, 
$f\in\overline\bB_{B^{s_p}_{p,1}(\R)}(f_0,\delta)$, and~$h\in B^{s_p-1}_{p,1}(\R)$ we have
	\begin{equation}\label{EST:L1}
		\|R_{n,m}^{j,\e}[h]\|_p\leq C\|h\|_p.
	\end{equation}
	
	It  remains to estimate the seminorm $[R_{n,m}^{j,\e}[h]]_{B^{s_p-1}_{p,1}}$. 
To this end, we distinguish the three cases in~\eqref{def:RJ}. \medskip
	
	\noindent{\bf Case 1:} Assume  $1\leq j\leq \sf{p}(\e)$ for $\e\in(0,\e_0)$ and a suitably chosen $\e_0\in(0,1)$. 
	In this case, it is straightforward to verify that $R_{n,m}^{j,\e}[h]=T_1+T_2$, where
	\begin{align*}
		& T_1=\llbracket\pi_j^\e, \sfB_{n,m}(f)\rrbracket[h],
		&&T_2=\sfB_{n,m}(f)[\pi_j^\e h]-\frac{f'^n}{(1+f'^2)^m}(x_j^\e)\sfH[\pi_j^\e h].
	\end{align*}
	
	The term $T_1$ can be estimated using the embedding  $W^1_p(\R)\hookrightarrow B^{s_p-1}_{p,1}(\R)$  and Lemma~\ref{L:CR}  as
	\begin{equation}\label{EST:LT1}
		[T_1]_{B^{s_p-1}_{p,1}}\leq 	\|T_1\|_{B^{s_p-1}_{p,1}}\leq C	\|T_1\|_{W^1_p}\leq  K\| h\|_p.
	\end{equation}
	
	To estimate $T_2$,  we note that   $f'(x_j^\e)=\big(\delta_{[x,y]}f_j^\e\big)/y$ for $x,y\in\R$, $y\neq 0$, by \eqref{deffje}. 
	Using the identity $\chi_j^\e\pi_j^\e=\pi_j^\e$, we thus have 
	\begin{align*}
		T_2&=\sfB_{n,m}(f)[\pi_j^\e h]-\sfB_{n,m}(f_j^\e)[\pi_j^\e h]=\sfB_{n,m}(f)[\chi_j^\e\pi_j^\e h]-\sfB_{n,m}(f_j^\e)[\chi_j^\e\pi_j^\e h]
		=T_{2a}+T_{2b},
	\end{align*}
	where
	\begin{align*}
		T_{2a}&=\chi_j^\e\big(\sfB_{n,m}(f)-\sfB_{n,m}(f_j^\e)\big)[\pi_j^\e h],\\
		T_{2b}&=\frac{f'^n}{(1+f'^2)^m}(x_j^\e)\llbracket\chi_j^\e, \sfH\rrbracket [\pi_j^\e h]
		-\llbracket\chi_j^\e, \sfB_{n,m}(f)\rrbracket [\pi_j^\e h].
	\end{align*}
	Since $f'\in L_\infty(\R)$, the term $T_{2b}$ can be estimated analogously to~\eqref{EST:LT1} as
	\begin{equation}\label{EST:LT2b}
		[T_{2b}]_{B^{s_p-1}_{p,1}}\leq 	\|T_{2b}\|_{B^{s_p-1}_{p,1}}\leq C	\|T_{2b}\|_{W^1_p}\leq  K\|h\|_p.
	\end{equation}
	To estimate $T_{2a}$, we use~\eqref{PR2}   and write
	\begin{align*}
		T_{2a}&=\sum_{i=1}^n(f'(x_j^\e))^{i-1}\chi_j^\e B_{n-i+1,m}(f^{[m]})[f-f_j^\e, f^{[n-i]},\pi_j^\e h]\\
		&\quad-\sum_{i=1}^m\frac{f'^n}{(1+f'^2)^{m-i+1}}(x_j^\e)\chi_j^\e \big(B_{2,i}(f^{[i]})[f-f_j^\e,f,\pi_j^\e h]
		+f'(x_j^\e) B_{1,i}(f^{[i]})[f-f_j^\e,\pi_j^\e h]\big).
	\end{align*}
	Hence, repeatedly using Lemma~\ref{L:A3}, 
	we  find~${\delta,\e_0\in(0,1)}$ and, for each~$\e\in(0,\e_0)$, a constant~$K>0$ such that for all $f\in\overline\bB_{B^{s_p}_{p,1}(\R)}(f_0,\delta)$ and~$h\in B^{s_p-1}_{p,1}(\R)$ 
	\begin{equation}\label{EST:LT2a}
		[T_{2a}]_{B^{s_p-1}_{p,1}}\leq \mu\|\pi_j^\e h\|_{B^{s_p-1}_{p,1}}+ K\| h\|_p.
	\end{equation}
	The claim~\eqref{EST:Loc} follows in this case from \eqref{EST:L1}-\eqref{EST:LT2a}.\medskip

	\noindent{\bf Case 2:} Let $j=0$ and $n\geq 1$. 
	Similarly  as above we have
	\[
	R_{n,m}^{0,\e}[h]= \chi_0^\e \sfB_{n,m}(f)[\pi_0^\e h]
	+ \llbracket\pi_0^\e, \sfB_{n,m}(f)\rrbracket[ h]-\llbracket\chi_0^\e, \sfB_{n,m}(f)\rrbracket[\pi_0^\e h].
	\]
	In view of Lemma~\ref{L:CR} we have
	\begin{align*}
		[\llbracket\pi_0^\e, \sfB_{n,m}(f)\rrbracket[h]-\llbracket\chi_0^\e, \sfB_{n,m}(f)\rrbracket[\pi_0^\e h]]_{B^{s_p-1}_{p,1}}
		&\leq \|\llbracket\pi_0^\e, \sfB_{n,m}(f)\rrbracket[h]-\llbracket\chi_0^\e, \sfB_{n,m}(f)\rrbracket[\pi_0^\e h]\|_{W^1_p}\\
		&\leq K\|h\|_p.
	\end{align*} 
	Moreover, since $f_0^\e=0$, it follows from Lemma~\ref{L:A3} that there exist~${\delta,\e_0\in(0,1)}$ and, 
	for each~$\e\in(0,\e_0)$, a constant $K>0$ such that for all $f\in\overline\bB_{B^{s_p}_{p,1}(\R)}(f_0,\delta)$  and~$h\in B^{s_p-1}_{p,1}(\R)$  there holds
	\begin{equation*} 
		[\chi_0^\e \sfB_{n,m}(f)[\pi_0^\e h]]_{B^{s_p-1}_{p,1}}\leq \mu\|\pi_0^\e h\|_{B^{s_p-1}_{p,1}}+ K\|h\|_p,
	\end{equation*}
	which together with~\eqref{EST:L1} proves~\eqref{EST:Loc} also in this case. \medskip
	
	\noindent{\bf Case 3:}  We proceed as in the previous cases   and write
	\begin{align*}
		R^{0,\e}_{0,m}[h]&=	\chi_0^\e \big(\sfB_{0,m}(f)[\pi_0^\e h]-\sfH[\pi_0^\e h]\big)+\llbracket\pi_0^\e, \sfB_{0,m}(f)\rrbracket[ h]-\llbracket\chi_0^\e, \sfB_{0,m}(f)-\sfH\rrbracket[\pi_0^\e h]
	\end{align*}
	with 
	\begin{align*}
		[\llbracket\pi_0^\e, \sfB_{0,m}(f)\rrbracket[h]-\llbracket\chi_0^\e, \sfB_{0,m}(f)-\sfH\rrbracket[\pi_0^\e h]]_{B^{s_p-1}_{p,1}}\leq K\|h\|_p
	\end{align*}
	 by Lemma~\ref{L:CR}.
	Moreover, invoking~\eqref{PR2} and using the identity $\sfB_{0,m}(0)=\sfH$, we get
	\begin{align*}
		\chi_0^\e \big(\sfB_{0,m}(f)[\pi_0^\e h]-\sfH[\pi_0^\e h]\big)= 	\chi_0^\e \big(\sfB_{0,m}(f)[\pi_0^\e h]-\sfB_{0,m}(0)[\pi_0^\e h]\big)
		= -\sum_{i=1}^m \chi_0^\e \sfB_{2,i}(f)[\pi_0^\e h]. 
	\end{align*}
Since $f_0^\e=0$,  Lemma~\ref{L:A3} ensures that there exist $\delta,\e_0\in(0,1)$ and, for each~${\e\in(0,\e_0)}$, a constant $K>0$
	 such that for all~$f\in\overline\bB_{B^{s_p}_{p,1}(\R)}(f_0,\delta)$ and~$h\in B^{s_p-1}_{p,1}(\R)$  it holds
	\begin{equation*} 
		[\chi_0^\e \big(\sfB_{0,m}(f)[\pi_0^\e h]-\sfH[\pi_0^\e h]\big)]_{B^{s_p-1}_{p,1}}\leq \mu\|\pi_0^\e h\|_{B^{s_p-1}_{p,1}}+ K\| h\|_p.
	\end{equation*}
This estimate together with~\eqref{EST:L1} proves~\eqref{EST:Loc} also in this last case. 
\end{proof}

Next, we prove Lemma~\ref{L:LOC}, which is a consequence of the product estimate in Lemma~\ref{L:pm}.
\begin{proof}[Proof of Lemma~\ref{L:LOC}] Since $\chi_j^\e\pi_j^\e=\pi_j^\e$, we infer from Lemma~\ref{L:pm} for $1\leq j\leq \sf{p}(\e)$ that 
	\begin{align*}
		\|\pi_j^\e(a-a(x_j^\e)) h\|_{B^{s_p-1}_{p,1}}&=	\|\chi_j^\e (a-a(x_j^\e))\pi_j^\e h\|_{B^{s_p-1}_{p,1}}\\
		&\leq	\|\chi_j^\e (a-a(x_j^\e))\|_\infty\|\pi_j^\e h\|_{B^{s_p-1}_{p,1}}+C\|\chi_j^\e (a-a(x_j^\e))\|_{W^1_p}\|\pi_j^\e h\|_{B^{\spsq-1}_{p,1}}\\
		&\leq (\|\chi_j^\e (a_0-a_0(x_j^\e))\|_\infty+2\|a-a_0\|_\infty)\|\pi_j^\e h\|_{B^{s_p-1}_{p,1}}\\
		&\quad+K\|a\|_{W^1_p}\| h\|_{B^{\spsq-1}_{p,1}},
	\end{align*}
	and similarly
	\begin{align*}
		\|\pi_0^\e ah\|_{B^{s_p-1}_{p,1}}&=	\|(\chi_0^\e a)(\pi_0^\e h)\|_{B^{s_p-1}_{p,1}}
		\leq	\|\chi_0^\e a\|_\infty\|\pi_0^\e h\|_{B^{s_p-1}_{p,1}}+C\|\chi_0^\e a\|_{W^1_p}\|\pi_0^\e h\|_{B^{\spsq-1}_{p,1}}\\
		&\leq	(\|\chi_0^\e a_0\|_\infty+\|a-a_0\|_\infty)\|\pi_0^\e h\|_{B^{s_p-1}_{p,1}}+K\|a\|_{W^1_p}\| h\|_{B^{\spsq-1}_{p,1}}.
	\end{align*}
	Choosing $\delta,\e_0\in(0,1)$ sufficiently small, the estimates \eqref{EST:LLoc1}-\eqref{EST:LLoc2}  follow by exploiting the fact that $a_0\in B^{s_p-1}_{p,1}(\R)\hookrightarrow {\rm C}_0(\R)$.
\end{proof}

Combining Proposition~\ref{P:LOC} and Lemma~\ref{L:LOC}, we now prove Corollary~\ref{C:LOC}.
\begin{proof}[Proof of Corollary~\ref{C:LOC}]
	For $\e\in(0,1)$ and \(1\leq j\leq \sf{p}(\e)\), we write
	\[
	\tilde R_{n,m}^{j,\e}[h]=a(T_1+T_2)+b(x_j^\e)\big( T_3+a(x_j^\e)T_4\big),
	\]
	where, with $R_{n,m}^{j,\e}$ as defined in \eqref{def:RJ},
	\begin{align*}
		&T_1=\llbracket \pi_j^\e,\sfB_{n,m}(f)\rrbracket[(b-b(x_j^\e))h],&&T_2=\sfB_{n,m}(f)[\pi_j^\e(b-b(x_j^\e))h], \\
		&T_3=	 (a-a(x_j^\e))\pi_j^\e\sfB_{n,m}(f)[h], &&	T_4=	R_{n,m}^{j,\e}[h].
	\end{align*}

	We now estimate the four terms. 
	Using~\eqref{pointmult} and Lemma~\ref{L:CR}, we have
	\[
	\|aT_1\|_{B^{s_p-1}_{p,1}}\leq K\|h\|_p.
	\]
	Moreover, choosing~$\delta,\e_0\in(0,1)$   sufficiently small, for  $\e\in(0,\e_0)$ and $a,b$ as above, we infer from Lemma~\ref{L:MP1} and Lemma~\ref{L:LOC} that
	\[
	\|aT_2\|_{B^{s_p-1}_{p,1}}\leq C\|\pi_j^\e(b-b(x_j^\e))h\|_{B^{s_p-1}_{p,1}}
	\leq\frac{\mu}{3}\|\pi_j^\e h\|_{B^{s_p-1}_{p,1}}+K\|h\|_{B^{\spsq-1}_{p,1}}.
	\]

By Lemma~\ref{L:MP1}, we may fix a constant~$c_0\geq1$ such that $c_0\geq \|\sfB_{n,m}(f)\|_{\kL(B^{s_p-1}_{p,1}(\R))}$ for all~$f\in \overline\bB_{B^{s_p}_{p,1}(\R)}(f_0,\delta)$. 
	Making the constants $\delta,\e_0\in(0,1)$  smaller if necessary, we then get
	\begin{align*}
		\|b(x_j^\e)T_3\|_{B^{s_p-1}_{p,1}}&\leq C\| (a-a(x_j^\e))\pi_j^\e\sfB_{n,m}(f)[h]\|_{B^{s_p-1}_{p,1}}\\
		&\leq\frac{\mu}{3c_0}\|\pi_j^\e\sfB_{n,m}(f)[ h]\|_{B^{s_p-1}_{p,1}}+K\|\sfB_{n,m}(f)[h]\|_{B^{\spsq-1}_{p,1}}
	\end{align*}
	arguing as above. 
	For the first term on the right-hand side we argue as above and arrive at
	\begin{align*}
	\|\pi_j^\e\sfB_{n,m}(f)[ h]\|_{B^{s_p-1}_{p,1}}&\leq \|\llbracket\pi_j^\e,\sfB_{n,m}(f)\rrbracket[h]\|_{B^{s_p-1}_{p,1}}
	+\|\sfB_{n,m}(f)[\pi_j^\e h]\|_{B^{s_p-1}_{p,1}}\\
	&\leq c_0\|\pi_j^\e h\|_{B^{s_p-1}_{p,1}}+K\|h\|_p.
	\end{align*}
	Since $\sfB_{n,m}(f)\in\kL(L_p(\R))\cap \kL\big(B^{s_p-1}_{p,1}(\R)\big)$,  we infer from \cite[Theorem 2.4.2.2]{Tr78}, using real 
	interpolation, that   $\sfB_{n,m}(f)\in \kL\big(B^{\spsq-1}_{p,1}(\R)\big)$. 
	Hence
	\[
	\|\sfB_{n,m}(f)[h]\|_{B^{\spsq-1}_{p,1}}\leq  C \| h \|_{B^{\spsq-1}_{p,1}},
	\]
and therefore
	\begin{align*}
		\|b(x_j^\e)T_3\|_{B^{s_p-1}_{p,1}}&\leq\frac{\mu}{3}\|\pi_j^\e h\|_{B^{s_p-1}_{p,1}}+K\|h\|_{B^{\spsq-1}_{p,1}}.
	\end{align*}
	Finally, choosing $\delta,\e_0\in(0,1)$ sufficiently small, Proposition~\ref{P:LOC}  gives
	\[
	\|a(x_j^\e)b(x_j^\e)T_4\|_{B^{s_p-1}_{p,1}}\leq	C\|R_{n,m}^{j,\e}[h]\|_{B^{s_p-1}_{p,1}}
	\leq\frac{\mu}{3}\|\pi_j^\e h\|_{B^{s_p-1}_{p,1}}+K\|h\|_p.
	\]
	Combining these estimates, we have established \eqref{EST:Loc2} for \(1\leq j\leq \sf{p}(\e)\).
	
	For $j=0$ we first consider the case $b=1$ and $a\in W^1_p(\R)\cap \ov\bB_{B^{s_p-1}_{p,1}(\R)}(a_0,\delta)$. 
	Then, for~${\delta,\e_0\in(0,1)}$   small enough and~$\e\in(0,\e_0)$,  Lemma~\ref{L:LOC} yields, with~$c_0>0$   defined above,
	\[
	\| \tilde R_{n,m}^{0,\e}[h]\|_{B^{s_p-1}_{p,1}}\leq   \frac{\mu}{c_0}\| \pi_0^\e\sfB_{n,m}(f)[ h]\|_{B^{s_p-1}_{p,1}}
	+K\|\sfB_{n,m}(f)[ h]\|_{B^{\spsq-1}_{p,1}}.
	\]
	Arguing as in the estimate of $T_3$ above,  we obtain~\eqref{EST:Loc2}.
	
	For $j=0$ and  $b\in W^1_p(\R)\cap \ov\bB_{B^{s_p-1}_{p,1}(\R)}(b_0,\delta)$ we have by \eqref{pointmult},  Lemma~\ref{L:CR},  and Lemma~\ref{L:MP1}
	\begin{align*}
		\| \tilde R_{n,m}^{0,\e}[h]\|_{B^{s_p-1}_{p,1}}&\leq   C \| \pi_0^\e\sfB_{n,m}(f)[ bh]\|_{B^{s_p-1}_{p,1}}\\
		&\leq   C \Big(\|\llbracket \pi_0^\e,\sfB_{n,m}(f)\rrbracket[ bh]\|_{B^{s_p-1}_{p,1}}+ \|\sfB_{n,m}(f)[\pi_0^\e bh]\|_{B^{s_p-1}_{p,1}}\Big)\\
		&\leq   C \| \pi_0^\e bh \|_{B^{s_p-1}_{p,1}}+K\|h\|_{p}.
	\end{align*}
	The estimate \eqref{EST:Loc2} follows by applying once more Lemma~\ref{L:LOC}. 
\end{proof}

We conclude this section by proving Lemma~\ref{L:LOCNON}.
\begin{proof}[Proof of Lemma~\ref{L:LOCNON}]
In this proof, we denote by $C>0$    constants that are independent of~${\delta, \e\in(0,1)}$. 
Using \eqref{PR1'}, we  write
	\begin{align*}
		&\pi_j^\e aB_{n+1,m}(f^{[m]})[h,f^{[n]},\beta]\\
		&=a\big(\llbracket\pi_j^\e,B_{n+1,m}(f^{[m]})[\cdot,f^{[n]},\beta]\rrbracket[h]
		+B_{n+1,m}(f^{[m]})[\pi_j^\e h,f^{[n]},\beta]\big)\\
		&=a\big(- B_{n+1,m}(f^{[m]})[\pi_j^\e,f^{[n]},h\beta] + B_{n+1,m}(f^{[m]})[\pi_j^\e h,f^{[n]},\beta]\big).
	\end{align*}
	By \eqref{pointmult} and Lemma~\ref{L:MP1}, we have   
	\begin{align*}
		\|aB_{n+1,m}(f^{[m]})[\pi_j^\e,f^{[n]},h\beta] \|_{B^{s_p-1}_{p,1}}&\leq K\| h\beta\|_{B^{s_p-1}_{p,1}}\leq K\|h\|_{B^{s_p-1}_{p,1}}.
	\end{align*}
	Moreover, in view of Lemma~\ref{L:MP1eta}, there exist $\delta\in(0,1)$  and $K>0$ such that   
	\begin{align*}
		&\|a\big(B_{n+1,m}(f^{[m]})[\pi_j^\e h,f^{[n]},\beta] 
		-\beta \sfB_{n,m}(f)[(\pi_j^\e h)']\big)\|_{B^{s_p-1}_{p,1}}\\
		&\leq C\|B_{n+1,m}(f^{[m]})[\pi_j^\e h,f^{[n]},\beta] 
		-\beta \sfB_{n,m}(f)[(\pi_j^\e h)']\|_{B^{s_p-1}_{p,1}}\\
		&\leq \frac{\mu}{2}\|\pi_j^\e h\|_{B^{s_p}_{p,1}}+K\|\pi_j^\e h\|_{B^{1}_{p,1}}
		\leq \frac{\mu}{2}\|\pi_j^\e h\|_{B^{s_p}_{p,1}}+K\| h\|_{B^{1}_{p,1}}.
	\end{align*}
Noticing that
	\begin{align*}
 \sfB_{n,m}(f)[(\pi_j^\e h)']
 &= \sfB_{n,m}(f)[(\pi_j^\e)' h]+\pi_j^\e \sfB_{n,m}(f)[ h'] -\llbracket \pi_j^\e, \sfB_{n,m}(f)\rrbracket[h'],
\end{align*}
the estimate~\eqref{pointmult}, Lemma~\ref{L:CR}, and Lemma~\ref{L:MP1} yield
	\begin{align*}
		\|a\beta \big(\sfB_{n,m}(f)[(\pi_j^\e)' h]-\llbracket \pi_j^\e, \sfB_{n,m}(f)\rrbracket[h']\big)\|_{B^{s_p-1}_{p,1}}
		\leq K\Big(\|  h \|_{B^{s_p-1}_{p,1}}+\|h'\|_p\Big)\leq K\| h\|_{B^{1}_{p,1}}.
	\end{align*}
	Finally, by Corollary~\ref{C:LOC}, there exist $\delta,\e_0\in(0,1)$ such that for each $\e\in(0,\e_0)$ we have
	\begin{align*}
		\Big\|\pi_j^\e a \beta \sfB_{n,m}(f)[h']-\frac{a\beta f'^{n }}{(1+f'^2)^m}(x_j^\e)\sfH[\pi_j^\e h']\Big\|_{B^{s_p-1}_{p,1}}
		&\leq \frac{\mu}{2}\|\pi_j^\e h'\|_{B^{s_p-1}_{p,1}}+K\|h'\|_{B^{\spsq-1}_{p,1}}	\\
		&\leq \frac{\mu}{2}\|\pi_j^\e h\|_{B^{s_p}_{p,1}}+K\|h\|_{B^{\spsq}_{p,1}}
	\end{align*}
 for $1\leq j\leq \sf{p}(\e)$, respectively
	\begin{align*}
		\|\pi_0^\e a\beta \sfB_{n,m}(f)[h']\|_{B^{s_p-1}_{p,1}}	\leq \frac{\mu}{2}\|\pi_0^\e h\|_{B^{s_p}_{p,1}}+K\|h\|_{B^{\spsq}_{p,1}}.
	\end{align*}
This establishes~\eqref{EST:LLLL1}-\eqref{EST:LLLL2} and completes the proof.
\end{proof}

\section{Invertibility of translations of $\bA(f)$ in the $L_p$-setting}\label{Sec:B}

The invertibility of (translations of) the double layer potential $\bA(f)^*$ is a central question in harmonic analysis which  has been previously studied  mostly in bounded geometries, where both~$\bA(f)^*$ and~$\bA(f)$ are compact operators, see \cite{FJR78, Ve84, CM97, CCG11, CCG13b} and the references therein.
 In the present unbounded graph setting, the invertibility issue in $\kL(L_p(\R))$ has been established in~\cite[Theorem 3.5]{MBV18} for~${f \in \mathrm{BUC}^1(\mathbb{R})}$, and subsequently extended to a general $L_p$-framework, $p\in(1,\infty)$, in \cite{AM22, MM23} under the assumption $f \in W^s_p(\mathbb{R})$ with~$s>s_p$. 
 In this section, refining the approach from \cite{AM22} and exploiting~\cite[Theorem 3.5]{MBV18}, we prove in Theorem~\ref{T:B1} 
the invertibility of suitable translations of $\bA(f)$  in $\kL(L_p(\R))$ under the mere assumption~$f\in \mathrm{C}^1_0(\mathbb{R})\cap W^1_p(\R)$.

\begin{thm}\label{T:B1} 
	Let $f \in \mathrm{C}^1_0(\mathbb{R})\cap W^1_p(\R)$, $p\in(1,\infty)$. 
	Then there is a constant~$C\geq 1$ such that for all~$\lambda\in\R$ with~$|\lambda|\geq 1$ we have
	\begin{align}\label{E:TB1}
		C\|(\lambda-\bA(f)) [\beta]\|_{p}&\geq \|\beta\|_{p},\qquad \beta\in L_p(\R).
	\end{align}
	Moreover, $\lambda-\bA(f)  \in\kL(L_p(\R))$ is an isomorphism for each~$\lambda\in\R$ with~$|\lambda|\geq 1$.
\end{thm}

We start by selecting, for each integer $n\geq 1$,  a  partition of unity  
\[
\{\pi_j^{n}\,:\, 0\leq j\leq {\sf{p}}(n)\}\subset {\rm C}^{\infty}(\R,[0,1])
\]
with the following properties.
The function $\pi_0^n$  satisfies  $\pi_0^{n}=0$ in $\{|x|\leq n\}$, $\pi_0^n=1$  in~$\{|x|\geq n+1\}$, and additionally
\begin{equation}\label{unifest}
	\sup_{n\geq 1}\|(\pi_0^n)'\|_\infty\leq 2.
\end{equation}
Taking ${\sf{p}}(n)\in\N$ large enough,  the functions $\pi_j^n$, $1\leq j\leq {\sf{p}}(n)$, are supported exactly on the intervals~$\{|x-x_j^n|\leq 1/n\}$, with centers $x_j^n\in\{|x|< n+1\}$.
Moreover, it holds that 
\begin{align*}
	\sum_{j=0}^{{\sf{p}}(n)} \pi_j^n=1\qquad\text{in $\R$}.
\end{align*}

For $n\geq 2$, we associate with each such partition a set $\{\chi_j^{n}\,:\, 0\leq j\leq {\sf{p}}(n)\}\subset {\rm C}^{\infty}(\R,[0,1])$, where~$\chi_0^n=\pi_0^{n-1}$ (which ensures that $\chi_0^n\pi_0^n=\pi_0^n$), and,  for $1\leq j\leq {\sf{p}}(n)$, we require  that~${\chi_j^{n}=1}$ on $\supp \pi_j^n$ and $\supp\chi_j^n=\{|x-x_j^n|\leq 2/n\}$.

Throughout this section we shall only work with the partitions of unity introduced above.
We first establish the following lemma which generalizes~\cite[Lemma 10]{AM22}.

\begin{lemma}\label{L:B1} Let $p\in(1,\infty)$, ${f\in W^1_p(\R)\cap{\rm C}_0^1(\R)}$, and let
	$\{\pi_j^{n}\,:\, 0\leq j\leq {\sf{p}}(n)\}$, $n\geq 2$, be a  partition of unity. 
	Then 
\[
K_j^n:=\chi_j^n\llbracket\pi_j^n,\bA(f)\rrbracket\in\kL(L_p(\R)),\qquad 0\leq j\leq {\sf{p}}(n),
\]
	is compact.
\end{lemma}
\begin{proof}
	For $1\leq j\leq {\sf{p}}(n)$ the claim is immediate. Indeed, let $(\beta_m)\subset L_p(\R)$ be a bounded sequence in~$L_p(\R)$. 
	Then Lemma~\ref{L:CR}   ensures that  $(\llbracket\pi_j^n,\sfB_{i,1}(f)\rrbracket[\beta_m])$, $i\in\{0,1\}$, is a bounded sequence in  $W^1_p(\R)$. 
Since ${\rm supp}\, \chi_j^n=\{|x-x_j^n|\leq 2/n\}$,  it follows that the sequence~$(\chi_j^n\llbracket\pi_j^n,\sfB_{i,1}(f)\rrbracket[\beta_m])$  is  bounded in $W^1_p(\{|x-x_j^n|< 2/n\})$ for~${i\in\{0,1\}}$.
	The  compactness of the embedding  $W^1_p(\{|x-x_j^n|< 2/n\})\hookrightarrow L_p(\{|x-x_j^n|< 2/n\})$ then ensures that 
	the operator $ \chi_j^n\llbracket\pi_j^n,\sfB_{i,1}(f)\rrbracket \in\kL(L_p(\R))$, $i\in\{0,1\}$, is compact.
	The desired claim follows in this case from  the formula
	\begin{equation}\label{forkjn}
	K_j^n=f'\chi_j^n\llbracket\pi_j^n,\sfB_{0,1}(f)\rrbracket-\chi_j^n\llbracket\pi_j^n,\sfB_{1,1}(f)\rrbracket,\qquad 0\leq j\leq {\sf{p}}(n),
	\end{equation}
	which is a straightforward consequence of \eqref{repr}.

	If $j=0$, we use the Kolmogorov-Riesz theorem according to which it suffices to show that
	\begin{align}
		&\sup_{\|\beta\|_p\leq 1}\int_{\{|x|>R\}}|K_0^n[\beta](x)|^p\, {\rm d}x\underset{R\to\infty}\to0,\label{KR1}\\
		&\sup_{\|\beta\|_p\leq 1}\|\tau_\xi (K_0^n[\beta])-K_0^n[\beta]\|_p\underset{\xi\to0}\to0.\label{KR2}
	\end{align}
	
	With regard to property~\eqref{KR1},  we note for $R> n+2$, $|x|\geq R$, and~$|y|\leq R-n-1$,  that~$\pi_0^n(x)= \pi_0^n(x-y)=1$, hence 
	\[
	K_0^n[\beta](x)=\frac{1}{\pi}\int_{\{|y|>R-n-1\}}\frac{yf'(x)-\delta_{[x,y]}f}{y^2+(\delta_{[x,y]}f)^2}
	(\delta_{[x,y]}\pi_0^n)\beta(x-y)\, {\rm d}y.
	\]
Consequently,
	\begin{align*}
		&\|K_0^n[\beta]\|_{L_p(\{|x|>R\})}\\
		&\leq \frac{1}{\pi}\Big(\int_{\{|x|>R\}}\Big|\int_{\{|y|>R-n-1\}}\frac{yf'(x)-\delta_{[x,y]}f}{y^2+(\delta_{[x,y]}f)^2}
		(\delta_{[x,y]}\pi_0^n)\beta(x-y)\, {\rm d}y\Big|^p \,{\rm d}x\Big)^{1/p}\\
		&\leq T_1+T_2+T_3,
	\end{align*} 
	where, due to  $|\delta_{[x,y]}\pi_0^n|\leq 1$ and $R-n-1\geq 1$, and  splitting the numerator $yf'(x)-\delta_{[x,y]}f$,
	\begin{align*}
		T_1&=\Big(\int_{\{|x|>R\}}|f'|^p(x)\Big(\int_{\{|y|>1\}}\frac{|\beta|(x-y)}{|y|}\, {\rm d}y\Big)^p\, {\rm d}x\Big)^{1/p}
		\leq C\|f'\|_{L_p(\{|x|>R\})},\\
		T_2&=\Big(\int_{\{|x|>R\}}|f|^p(x)\Big(\int_{\{|y|>1\}}\frac{|\beta|(x-y)}{y^2}\, {\rm d}y\Big)^p\, {\rm d}x\Big)^{1/p}
		\leq C\|f\|_{L_p(\{|x|>R\})},\\
		T_3&= \Big(\int_{\{|x|>R\}}\Big(\int_{\{|y|>R-n-1\}}\frac{|f\beta|(x-y)}{y^2}\, {\rm d}y\Big)^p\, {\rm d}x\Big)^{1/p}\\
		&\leq \int_{\{|y|>R-n-1\}}\frac{1}{y^2}\Big(\int_{\{|x|>R\}}|f\beta|^p(x-y)\, {\rm d}x\Big)^{1/p}\, {\rm d}y
		\leq C(R-n-1)^{-1},
	\end{align*}
	uniformly in $\|\beta\|_p\leq 1$.
	Since $T_i\to0$ for $R\to\infty$, $1\leq i\leq 3$, we proved~\eqref{KR1}.\smallskip 
	
	Concerning \eqref{KR2}, we note for $\xi\in(-1,1)$ that $\|\tau_\xi (K_0^n[\beta])-K_0^n[\beta]\|_p\leq S_1+S_2+S_3$, where 
	\begin{align*}
		S_1&=\|\tau_\xi\chi_0^n-\chi_0^n\|_\infty\|\llbracket\pi_0^n,\bA(f)\rrbracket[\beta]\|_p\leq C|\xi|,\\
		S_2&=\Big(\int_\R\Big|
		\int_\R\Big[\frac{f'(x+\xi)\big[(\delta_{[x+\xi,\xi+y]}\pi_0^n)/(\xi+y)\big]}{1+\big[(\delta_{[x+\xi,\xi+y]}f)/(\xi+y)\big]^2}
		-\frac{f'(x)\big[(\delta_{[x,y]}\pi_0^n)/y\big]}{1+\big[(\delta_{[x,y]}f)/y\big]^2}\Big]\beta(x-y)\, {\rm d} y
		\Big|^p{\rm d}x\Big)^{1/p},\\
		S_3&=\Big(\int_\R\Big|	\int_\R \mathcal{K}(x,y,\xi)\beta(x-y)\, {\rm d} y	\Big|^p\,{\rm d}x\Big)^{1/p},
	\end{align*} 
and
	\begin{align*}
		\mathcal{K}(x,y,\xi)=\frac{\big[(\delta_{[x+\xi,\xi+y]}\pi_0^n)/(\xi+y)\big]
			\big[(\delta_{[x+\xi,\xi+y]}f)/(\xi+y)\big]}{1+\big[(\delta_{[x+\xi,\xi+y]}f)/(\xi+y)\big]^2}
		-\frac{\big[(\delta_{[x,y]}\pi_0^n)/y\big]\big[(\delta_{[x,y]}f)/y\big]}{1+\big[(\delta_{[x,y]}f)/y\big]^2}.
	\end{align*}
	Since by assumption $f'$ and $(\pi_0^n)'$ are uniformly continuous, we have
	\[
	\omega(\delta):=\delta+\sup\{|f'(s)-f'(t)|+|(\pi_0^n)'(s)-(\pi_0^n)'(t)|\,:\, |s-t|\leq \delta\}\to0\qquad \text{as $\delta\to0$.}
	\]
	Let now $\delta\in(0,1/2) $ and $|\xi|<\delta$. Then, $S_2\leq S_{2a}+S_{2b}$, where
	\begin{align*}
		S_{2a}&=\Big(\int_\R|\tau_\xi f'-f'|^p(x)\Big(
		\int_\R\Big|\frac{\delta_{[x+\xi,\xi+y]}\pi_0^n}{\xi+y}\beta(x-y)\Big|\, {\rm d} y\Big)^p\,{\rm d}x\Big)^{1/p}\leq C\|\tau_\xi f'-f'\|_p,\\
		S_{2b}&=\Big(\int_\R|f'|^p(x)\Big(	\int_\R|\tilde{\mathcal{K}}(x,y,\xi)\beta(x-y)|\, {\rm d} y	\Big)^p\,{\rm d}x\Big)^{1/p},
	\end{align*} 
	where
	\begin{align*}
		|\tilde{\mathcal{K}}(x,y,\xi)|&=\Big|\frac{(\delta_{[x+\xi,\xi+y]}\pi_0^n)/(\xi+y)}{1+\big[(\delta_{[x+\xi,\xi+y]}f)/(\xi+y)\big]^2}
		-\frac{(\delta_{[x,y]}\pi_0^n)/y}{1+\big[(\delta_{[x,y]}f)/y\big]^2}\Big|\\
		&\leq C \omega(\delta)\Big({\bf 1}_{\{|y|<1\}}(y)+\frac{1}{|y|}{\bf 1}_{\{|y|\geq 1\}}(y)\Big).
	\end{align*}
	Indeed, for $|y|\geq 1$, we estimate $|y+\xi|\geq |y|/2$, and, for $h\in\{f, \pi_0^n\}$, 
	\[
	\Big|\frac{\delta_{[x+\xi,\xi+y]}h}{\xi+y}-\frac{\delta_{[x,y]}h}{y}\Big|=\frac{|y(h(x+\xi)-h(x))+\xi (h(x-y)-h(x))|}{|y(\xi+y)|}\leq \frac{C|\xi|}{|y|}
	\leq \frac{C\omega(\delta)}{|y|},
	\]
	while, for $|y|<1$, the fundamental theorem of calculus yields
	\[
	\Big|\frac{\delta_{[x+\xi,\xi+y]}h}{\xi+y}-\frac{\delta_{[x,y]}h}{y}\Big|
	\leq \int_0^1|h'(x-(1-\tau)y+\tau\xi)-h'(x-(1-\tau)y)|\,{\rm d}\tau
	\leq C\omega(\delta).
	\]
	Thus we get
	\[
S_{2b}\leq C\omega(\delta).
	\]
	Finally,  arguing similarly we have
	\begin{align*}
		| \mathcal{K}(x,y,\xi)|&\leq C \omega(\delta)\Big({\bf 1}_{\{|y|<1\}}(y)+\frac{1}{y^2}{\bf 1}_{\{|y|\geq 1\}}(y)\Big),
	\end{align*}
	and Minkowski's inequality leads us to
	\[
S_3\leq \int_\R\Big(\int_\R |\mathcal{K}(x,y,\xi)\beta(x-y)|^p\, {\rm d} x\Big)^{1/p}\, {\rm d} y\leq C\omega(\delta).
	\]
	Since $\|\tau_\xi f'-f'\|_p\to0$ for $\xi\to 0$ due to $f'\in L_p(\R)$, these estimates show that~\eqref{KR2} is satisfied. This completes the proof.
\end{proof}

In the next lemma we prove that if $n$ is sufficiently large, the set $\{\chi_j^n\,:\, 0\leq j\leq {\sf{p}}(n)\}$ introduced above has the property that $\chi_j^n\bA(f)\chi_j^n$  is a strict contraction in $L_q(\R)$.
 This extends \cite[Lemma~11]{AM22} in two directions: the assumptions on $f$ are weakened, 
and the parameter $q$ is allowed to range over all of $(1,\infty)$.
 
 \begin{lemma}\label{L:B2} Let $q\in(1,\infty)$ and  ${f\in {\rm C}_0^1(\R)}$. 
 	Then, there exists an integer  $n_0\geq 2$ such that for each $n\geq n_0$ and  $0\leq j\leq {\sf{p}}(n)$ we have
 	\begin{equation}\label{esLB2}
 	\|\chi_j^n\bA(f)\chi_j^n\|_{\kL(L_q(\R))}<1.
 	\end{equation}
 \end{lemma}
 \begin{proof}
 Let $ g\in{\rm C}^\infty_c(\R)$, set  $h:= f-g$, and decompose 	$\bA(f)=	\bA_1(f)+	\bA_2(f)$, where, recalling~\eqref{repr},
 	\[
 	\bA_1(f)=h'\sfB_{0,1}(f) - B_{1,1}(f)[h,\cdot]\qquad\text{and}\qquad	\bA_2(f)=g'\sfB_{0,1}(f) - B_{1,1}(f)[g,\cdot].
 	\]
 
 Using	Lemma~\ref{L:MP0}, we find a constant $C>0$ such that for $n\geq 2$ and $0\leq j\leq {\sf{p}}(n)$   we~have
 \[
 \|\chi_j^n\bA_1(f)\chi_j^n\|_{\kL(L_q(\R))}\leq C\|h'\|_\infty.
 \]
 	Since ${\rm C}^\infty_c(\R)$ is dense in $ {\rm C}^1_0(\R)$, we  may thus choose~$ g\in{\rm C}^\infty_c(\R)$ (which is fixed in the following) such that 
 	 	\begin{equation}\label{est1mol}
 		\|\chi_j^n\bA_1(f)\chi_j^n\|_{\kL(L_q(\R))}\leq C\|h'\|_\infty=C\|g'-f'\|_\infty\leq\frac{1}{4}.
 	\end{equation}

 		It remains to estimate 	$\|\chi_j^n\bA_2(f)\chi_j^n\|_{\kL(L_q(\R))}$.
 		We first consider the case $1\leq j\le {\sf{p}}(n)$. Since~$\supp \chi_j^n=\{|x-x_j^n|\leq 2/n\}$, 
 		for \mbox{$x,x-y\in \supp \chi_j^n$}, we have ~$y\in I_n:=\{|y|\leq 4/n\}$. 
 	Using Minkowski's  integral inequality and the estimate
 	 \[
 	 |y g'(x)-(g(x)-g(x-y))|\leq C |y|^2, \qquad  x,y\in\R,
 	 \]
 	 we compute for $\beta\in L_q(\R)$  that
 	\begin{align*}
 		\|\chi_j^n\bA_2(f)[\chi_j^n\beta]\|_q&\leq\Big(\int_{\supp \chi_j^n}\Big|\chi_j^n(x)\int_{I_n}\frac{ y g'(x)-(g(x)-g(x-y)) }{ y^2+(f(x)-f(x-y))^2 }(\chi_j^n\beta)(x-y)\, {\rm d}y\Big|^q\,{\rm d}x\Big)^{1/q} \\
 		&\leq C\int_{I_n}\Big( \int_{\R}|\beta|^q(x-y)\, {\rm d}x\Big)^{1/q}\, {\rm d}y\leq \frac{C}{n}\|\beta\|_q.
 	\end{align*}
 	Hence, if $n\geq  n_0\geq 4C$,  this estimate together with~\eqref{est1mol} ensures that estimate~\eqref{esLB2} holds for all~$n\geq n_0$ 
 	and~$1\leq j\leq {\sf{p}}(n)$.

 To establish~\eqref{esLB2} also for $j=0$, we write for $x\in\R$
 \begin{align*}
 	\big(\chi_0^n\bA_2(f)[\chi_0^n\beta]\big)(x)&=\frac{1}{\pi}\int_{\R}\frac{ \chi_0^n(x) \big(y g'(x)-\delta_{[x,y]}g \big)}{ y^2+(\delta_{[x,y]}f)^2 }(\chi_0^n\beta)(x-y)\, {\rm d}y\\
 	&=(\chi_0^ng'B_{0,1}(f)[\chi_0^n\beta])(x)-\frac{1}{\pi}\int_{\R}\frac{ \chi_0^n(x)\delta_{[x,y]}g}{ y^2+(\delta_{[x,y]}f)^2 }(\chi_0^n\beta)(x-y)\, {\rm d}y,
 \end{align*}
and note that
 \[
\chi_0^n(x)\chi_0^{n}(x-y) \delta_{[x,y]}g=\chi_0^n(x-y)\delta_{[x,y]}(\chi_0^ng)-(g\chi_0^n)(x-y)\delta_{[x,y]}\chi_0^n,\qquad x,y\in\R.
 \]
 Enlarging $n_0$, if necessary, we may assume that $\supp g\subset\{|x|\leq n_0-1\}$.
 Since $\chi_0^n=\pi_0^{n-1}$ vanishes on $\{|x|\leq n-1\}$, this yields $\chi_0^ng=\chi_0^ng'=0$ for $n\geq n_0$, and the above identity then shows
 that $\chi_0^n\bA_2(f)[\chi_0^n\beta]=0$ for all $\beta\in L_q(\R)$ and $n\geq n_0$.
 This property  together with~\eqref{est1mol} ensures that~\eqref{esLB2} holds for all~$n\geq n_0$ and~$j=0$. This completes the proof.
 	\end{proof}

 We are now in a position to prove, as a preliminary step to Theorem~\ref{T:B1}, the injectivity of $\lambda-\bA(f)\in\kL(L_p(\R))$ with $\lambda\in\R\setminus(-1,1)$. 
The arguments for the cases $p\in(1,2)$ and~${p\in(2,\infty)}$ are substantially different, and we therefore treat them separately. 
They coincide to a large extent to those in \cite[Theorem 3, Step 1, and Theorem 4]{AM22}.

 \begin{prop}\label{P:B3} 
 	Let $f \in \mathrm{C}^1_0(\mathbb{R})\cap W^1_p(\R)$, $p\in(1,\infty)$. Then, for each~$\lambda\in\R$ with~$|\lambda|\geq 1$, 
 the operator $\lambda-\bA(f)  \in\kL(L_p(\R))$ is injective.
 \end{prop}
 \begin{proof} 
 For $p=2$ the claim follows from the proof of \cite[Theorem 3.5]{MBV18}.  Let thus $p\neq 2$ in the following.  
It suffices to show that if $\beta\in L_p(\R)$ satisfies $(\lambda-\bA(f))[\beta]=0$, then necessarily~$\beta=0$.  \medskip
 	
 \noindent{\bf The case $p\in(1,2)$.} 
Choose for $n\geq 2$ a partition of unity $\{\pi_j^{n}\,:\, 0\leq j\leq {\sf{p}}(n)\}$ together with the associated set  
 $\{\chi_j^{n}\,:\, 0\leq j\leq {\sf{p}}(n)\}$.
 Then, multiplying by $\pi_j^n$ and using the identity~$\chi_j^n\pi_j^n=\pi_j^n$,  it is straightforward to see that the equation $(\lambda-\bA(f))[\beta]=0$ is equivalent to the system of equations
 \begin{equation}\label{sye}
 	(\lambda-\chi_j^n\bA(f)\chi_j^n)[\pi_j^n\beta]=K_j^n[\beta],\qquad 0\leq j\leq {\sf{p}}(n),
 	\end{equation}
 	with $K_j^n$ as in \eqref{forkjn}.
 	In virtue of Lemma~\ref{L:B2}, we may choose $n\geq 2$ large enough to guarantee
 	for $q\in\{2,p\}$ and $0\leq j\leq {\sf{p}}(n)$ that
 	\begin{equation*}
 		\|\chi_j^n\bA(f)\chi_j^n\|_{\kL(L_q(\R))}<1.
 	\end{equation*}  
 Since $|\lambda|\geq 1$, a Neumann series argument shows that the operators~$\lambda-\chi_j^n\bA(f)\chi_j^n\in \kL(L_p(\R))$ and~${\lambda-\chi_j^n\bA(f)\chi_j^n\in \kL(L_2(\R))}$ are isomorphisms for each
 $0\leq j\leq {\sf{p}}(n)$.
Note also  from  Lemma~\ref{L:MP0} that $K_j^n[\beta]\in L_p(\R)$. 
 Moreover, the identity~\eqref{forkjn} together with Lemma~\ref{L:CR} yields $K_j^n[\beta]\in L_\infty(\R)$  for~$0\leq j\leq {\sf{p}}(n)$. 
 Interpolating, we conclude that~$K_j^n[\beta]\in L_2(\R)$, since $p\in(1,2)$. 
 Combining this fact with the invertibility of ${\lambda-\chi_j^n\bA(f)\chi_j^n\in \kL(L_2(\R))}$, 
 we infer from~\eqref{sye} that $\pi_j^n\beta\in L_2(\R)$ for all $0\leq j\leq {\sf{p}}(n)$. Consequently,~$\beta\in L_2(\R)$. 
 The result for~$p=2$ proven in \cite[Theorem 3.5]{MBV18} now yields $\beta=0$ and this completes the proof.\medskip
 
  \noindent{\bf The case $p\in(2,\infty)$.} Let $n\geq 2$. Then we decompose
  \[
  \bA(f)=\bA_1^n(f)+\bA_2^n(f),
  \]
  where, recalling~\eqref{repr},
  \begin{align*}
  \bA_1^n(f)&:=(\pi_0^nf)'\sfB_{0,1}(f) - B_{1,1}(f)[\pi_0^nf,\cdot],\\
  \bA_2^n(f)&:=((1-\pi_0^n)f)'\sfB_{0,1}(f) - B_{1,1}(f)[(1-\pi_0^n)f,\cdot].
  \end{align*}
  Therefore, the equation $(\lambda-\bA(f))[\beta]=0$ can be recast in the equivalent form
  \begin{equation}\label{equivform}
  	(\lambda-\bA_1^n(f))[\beta]= \bA_2^n(f)[\beta].
  \end{equation}
  Recalling Lemma~\ref{L:MP0}, we find a constant $C>0$ (independent of $n$) such that for $q\in\{2,p\}$
  \[
 \|\bA_1^n(f)\|_{\kL(L_q(\R))}\leq C\|(\pi_0^nf)'\|_\infty\to 0,
  \]
  due to \eqref{unifest} and $f\in{\rm C}^1_0(\R)$. 
  Thus, for $n\geq n_0$, with $n_0\geq 2$ chosen sufficiently large, the operators~$\lambda-\bA_1^n(f)\in \kL(L_2(\R))$ 
  and~${\lambda-\bA_1^n(f)\in \kL(L_p(\R))}$ are both isomorphisms.
  Moreover,  since $ \beta\in L_p(\R)$, Lemma~\ref{L:MP0} implies that~$\bA_2^n(f)[\beta]\in L_p(\R)$. 
Once we have shown that~${\bA_2^n(f)[\beta]\in L_2(\R)}$, relation~\eqref{equivform}  together with the isomorphism property of the operator~${\lambda-\bA_1^n(f)\in \kL(L_2(\R))}$  yields $\beta\in L_2(\R)$. 
  The assertion therefore follows from the case~$p=2$, see~\cite[Theorem 3.5]{MBV18}. 
  
  In the final part of the proof we show that indeed $\bA_2^n(f)[\beta]\in L_2(\R)$.
  To this end we decompose  
  \[
 \bA_2^n(f)[\beta]=\bA_2^n(f)[\pi_0^{n^2}\beta]+\bA_2^n(f)[(1-\pi_0^{n^2})\beta] 
  \]
  and note that, since $p>2$, we have $(1-\pi_0^{n^2})\beta\in L_2(\R)\cap L_p(\R)$.
  Thus, invoking Lemma~\ref{L:MP0}, we get~${\bA_2^n(f)[(1-\pi_0^{n^2})\beta]\in L_2(\R)}$. 
  It thus remains to prove  that~${\bA_2^n(f)[\pi_0^{n^2}\beta]\in L_2(\R)}$.
  To this end, we infer from~\eqref{OpA}, using the facts that~$(1-\pi_0^n)\pi_0^{n^2}=0$, $\pi_0^{n^2}(x-y)=0$ for~${|x-y|\leq n^2}$, and~$(1-\pi_0^{n})(x)=0$   for~${|x|\geq n+1}$,  that  $\bA_2^n(f)[\pi_0^{n^2}\beta](x)=0$ for $|x|\geq n+1$ and
  \begin{align*}
  	|\bA_2^n(f)[\pi_0^{n^2}\beta](x)|&\leq \int_{\{|y|>1\}}\Big|\frac{ y ((1-\pi_0^n)f)'(x)-((1-\pi_0^n)f)(x) }{ y^2+(\delta_{[x,y]}f)^2 }(\pi_0^{n^2}\beta)(x-y)\Big|\, {\rm d}y\\
  	&\leq C\int_{\{|y|>1\}}\frac{|\beta|(x-y)}{|y|}\, {\rm d}y\leq C\|\beta\|_p,\qquad |x|\leq n+1.
  \end{align*}
Thus~${\bA_2^n(f)[\pi_0^{n^2}\beta]\in L_2(\R)}$, and the proof is complete.
 	\end{proof}

We are now  in a position to establish the proof of Theorem~\ref{T:B1}. 
The arguments follow along the lines of \cite[Theorem 3, Step 2]{AM22}.
\begin{proof}[Proof of Theorem~\ref{T:B1}] 
	We argue by contradiction and assume  that  estimate~\eqref{E:TB1} does not hold. 
	Then there exist sequences~$(\lambda_k)_k\subset\R\setminus(-1,1)$ and $(\beta_k)_k\subset L_p(\R)$ such  that
\begin{equation}\label{pcc}
\|\beta_k\|_p=1,\quad k\in\N,\qquad\text{and} \qquad \varphi_k:=(\lambda_k-\bA(f))[\beta_k]\to0\quad\text{in $L_p(\R)$}.	
\end{equation}
It is straightforward to see that  $(\lambda_k)_k$ is  bounded. 
Since~$L_p(\R)$ is reflexive,  passing to a subsequence if necessary, we may assume that there exist $\lambda\in \R\setminus(-1,1)$ and 
$\beta\in L_p(\R)$ such that
		\begin{equation}\label{conv}
	\lambda_k\to \lambda\quad\text{in $\R$}\qquad\text{and} \qquad  \beta_k\rightharpoonup \beta \quad\text{in $L_p(\R)$}.	
	\end{equation}
We infer from \cite[Lemma 3.8]{MBV18}  that the $L_2$-adjoint $\bA(f)^*$ of $\bA(f)$  satisfies
	\[
	\bA(f)^*:=\sfB_{1,1}(f)-\sfB_{0,1}(f)[f'\,\cdot]\in \kL(L_q(\R)), \qquad q\in(1,\infty),
	\]
	by Lemma~\ref{L:MP0}. 
	Therefore, given $h\in L_{p'}(\R)$, where $p'=p/(p-1)$, it follows from Lemma~\ref{L:MP0} and~\eqref{pcc}-\eqref{conv}
	via a standard density argument, that
	\begin{align*}
	0&=\lim_{k\to\infty}\langle (\lambda_k-\bA(f))[\beta_k]|h\rangle_2=\lim_{k\to\infty}\langle\beta_k | (\lambda_k-\bA(f)^*)[h]\rangle_2=\langle\beta  | (\lambda-\bA(f)^*)[h]\rangle_2\\
	&= \langle (\lambda-\bA(f))[\beta]|h\rangle_2.
	\end{align*}   
	Hence, $(\lambda-\bA(f))[\beta]=0$ in $L_p(\R)$, and we conclude by Proposition~\ref{P:B3} that~$\beta=0$.
	
	Recalling Lemma~\ref{L:B2}, we may fix $n\geq 2$ with $\|\chi_j^n\bA(f)\chi_j^n\|_{\kL(L_p(\R))}<1$ 
	for~${0\leq j\leq {\sf{p}}(n)}$. 
	Therefore,  $\mu-\chi_j^n\bA(f)\chi_j^n \in\kL(L_p(\R))$ is an  isomorphisms for all~$0\leq j\leq {\sf{p}}(n)$ and~$|\mu|\geq1$.
	Noticing for $k\in\N$ that 
	\[
	1=\|\beta_k\|_p\leq\sum_{j=0}^{{\sf{p}}(n)} \|\pi_j^n\beta_k\|_p,
	\]
	we may assume, passing to a subsequence if necessary, that there is an integer~$0\leq j_*\leq {\sf{p}}(n)$ such that $\|\pi_{j_*}^n\beta_k\|_p\geq (1+{\sf{p}}(n))^{-1}$ for all $k\in\N$.
	Multiplying~\eqref{pcc} by  $\pi_{j_*}^n$ and using the identity~$\chi_{j_*}^n\pi_{j_*}^n=\pi_{j_*}^n$, we arrive at the identity
	\begin{equation}\label{identpcc}
		\pi_{j_*}^n\beta_k=(\lambda_k-\chi_{j_*}^n\bA(f)\chi_{j_*}^n)^{-1}[K_{j_*}^n[\beta_k]]+ (\lambda_k-\chi_{j_*}^n\bA(f)\chi_{j_*}^n)^{-1}[\pi_{j_*}^n\varphi_k].
	\end{equation}
	Since $K_{j_*}^n$ is compact by Lemma~\ref{L:B1} and $\beta_k\rightharpoonup 0$ in $L_p(\R)$, we get~${K_{j_*}^n[\beta_k]\to 0}$ in~$L_p(\R)$.
	Hence, in view of \eqref{pcc} and~\eqref{conv}, we conclude that the right-hand side of~\eqref{identpcc} converges to $0$ in~$L_p(\R)$. 
		This contradicts the estimate $\|\pi_{j_*}^n\beta_k\|_p\geq (1+{\sf{p}}(n))^{-1}$, $k\in\N$, and the proof is complete.
 \end{proof}

\bibliographystyle{siam}
\bibliography{Literature_Besov}
\end{document}